\documentclass[11pt,reqno]{amsart}
\usepackage[a4paper,margin=1.1in]{geometry}
\usepackage{amsmath,amssymb,amsthm,mathtools,amscd}
\usepackage{mathrsfs}
\usepackage[T1]{fontenc}
\usepackage{lmodern,microtype}
\usepackage{booktabs,longtable,array}
\usepackage{xcolor}
\usepackage{hyperref}
\hypersetup{colorlinks,	linkcolor={red!50!black},citecolor={blue!50!black},urlcolor={blue!75!black}}
\hypersetup{pdftitle={Quantum Cluster R-Matrices and Affine Coenergy},pdfauthor={JiaRui Fei and Tian Liu}}
\hypersetup{bookmarksdepth=2}
\numberwithin{equation}{section}
\allowdisplaybreaks

\DeclareMathOperator{\End}{End}
\DeclareMathOperator{\Hom}{Hom}
\DeclareMathOperator{\Id}{Id}
\newcommand{\wt}{\operatorname{wt}}

\newtheorem{theorem}{Theorem}[section]
\newtheorem{lemma}[theorem]{Lemma}
\newtheorem{corollary}[theorem]{Corollary}
\newtheorem{proposition}[theorem]{Proposition}

\theoremstyle{definition}
\newtheorem{example}[theorem]{Example}

\theoremstyle{plain}
\newtheorem*{introA}{Theorem A}
\newtheorem*{introB}{Theorem B}
\newtheorem*{introC}{Theorem C}
\newtheorem*{introD}{Theorem D}

\DeclareMathSizes{8.5}{8}{6}{5}
\begin{document}
\raggedbottom
\title[Quantum cluster $R$-matrices and affine coenergy]{Quantum Cluster $R$-Matrices and Affine Coenergy}
\author{JiaRui Fei}
\address[JiaRui Fei]{School of Mathematical Sciences, Shanghai Jiao Tong University, China}
\email{jiarui@sjtu.edu.cn}
\author{Tian Liu}
\address[Tian Liu]{School of Mathematical Sciences, Shanghai Jiao Tong University, China}
\email{tian.liu@sjtu.edu.cn}
\thanks{The authors were supported in part by the National Natural Science Foundation of China (No. 12571038).}

\date{}
\dedicatory{}

\begin{abstract}
We lift cluster $R$-matrices to isomorphisms of quantum modules with upper global bases. In finite boundary type the lifts satisfy the braid relation with the induced permutation of colors. For a simply connected semisimple group $G$ we characterize the lift on $\mathcal O_q(G)^{\otimes 2}$ by relative matrix coefficients and determine the fixed algebra of each nonzero power. In affine type we recover local coenergy by reducing the normalized $R$-matrix on the crystal lattice. For full affine gluings we construct the rational $R$-matrix on finite-dimensional homogeneous components by keeping one auxiliary coefficient. It reverses every dominant extremal tensor and specializes to the cluster exchange at equal parameters. In each weight the degree of the reduced denominator of its determinant equals the sum of the local coenergies. We also characterize submodularity of the coenergy sums for shuffles. For good modules with independent spectral parameters, the submodule generated by the tensor of dominant extremal vectors consists of the tensors with Laurent polynomial coefficients before and after reversal. The product of the pairwise denominators generates the annihilator of the quotient, proving Kashiwara's Conjecture~10.5 for two factors. We determine when the intersection formula survives specialization and show how it can fail on three factors even when reversal specializes to the identity.
\end{abstract}
\maketitle
\setcounter{tocdepth}{1}
\tableofcontents

\section*{Introduction}

A cluster $R$-matrix exchanges two factors in a tensor product of crystals. What does this exchange determine on the quantum modules? In finite boundary type it prescribes the image of every upper global basis element. We determine when the lift preserves multiplication. In affine type we identify the exchange at equal parameters and recover \emph{local coenergy} by varying their ratio. We relate coenergy to the poles of the quantum $R$-matrix and study the cyclic submodule at singular parameters.

In each factor select frozen vertices indexed by a common set $J$ of colors of finite Cartan type. The \emph{$\tau$-amalgamation} makes the selected vertices of the first seed mutable and leaves their counterparts in the second seed frozen. Under the hypotheses of Section~\ref{group:upper-global-section}, quantum factorization~\cite{QuantumTensor} takes the \emph{global cluster basis} of the amalgamation~\cite{FeiLiu} to the upper global basis of the ordered tensor product. On crystals it induces the tropical factorization of~\cite{Tensor}.

\subsection*{The lift to the upper global basis}

The subscripts in $\Sigma_{12},\Sigma_{21}$ record the order of the factors in the two $\tau$-amalgamations. A direct cluster isomorphism $\Sigma_{12}\to\Sigma_{21}$ respecting the selected boundary data has a unique lift that permutes the upper global bases according to the crystal map (Proposition~\ref{groupR:based-exchange}). The lift exists on the intrinsic quantum modules even when quantization requires auxiliary coefficients. For an algebra isomorphism the prescribed compatible forms must correspond under mutation.

For full $\tau$-amalgamation, reddening of the factors implies reddening of the gluing~\cite[Theorem~6.2]{Tensor}. By~\cite[Theorem~1.1]{ThetaR} we have two cluster isomorphisms $R_{12},R_{21}^{-1}:\Sigma_{12}\to\Sigma_{21}$. They need not agree. Keeping track of the partner permutations gives the braid relation and two identities for exchanging a factor with a product (Theorem~\ref{groupR:reindexed-braid}). For a connected, simply connected complex semisimple group $G$, we use $R_{21}^{-1}$. The standard seed of the double Bruhat cell $G^{w_0,w_0}$, where $w_0$ is the longest Weyl group element, realizes the two regular actions. Restoring the colors on both factors in order $21$ gives the following operator $V$ on functions.
\[ (Vf)(g,h)=f(h,hg^{-1}h). \]
Thus $V=(F^{-1})^*$ for the point map $F(g,h)=(gh^{-1}g,g)$. With the same color correction, $R_{12}$ induces $F^{-1}$ on points. The operator $V$ sends $a(g)$ to $a(h)$ and fixes every function of $g^{-1}h$ or of $hg^{-1}$. The quantum analogues of these identities characterize its lift $\mathcal V$.

Write $v$ for the quantum parameter and take $q=v^2$ for the quantized coordinate ring. Let $E$ be the matrix of mutable exchange rows of the amalgamation, with mutable columns first. We consider rational alternating forms $\Lambda$ satisfying $E\Lambda=-(D\mid0)$ for the prescribed diagonal matrix $D$ of symmetrizing integers. After adjoining a common root of $v$ if necessary, each such form gives a multiplication on the tensor product by quantum factorization.

\begin{introA}[Theorems~\ref{group:standard-based}, \ref{group:form-preserved} and~\ref{group:relative-quantum-characterization}]
On $\mathcal O_q(G)\otimes\mathcal O_q(G)$ the operator $\mathcal V$ permutes the upper global basis of the tensor product with coefficient one. It preserves every multiplication obtained in this way. For each of these multiplications, $\mathcal V$ is the unique unital algebra endomorphism sending $a\otimes1$ to $1\otimes a$ and fixing the quantum matrix coefficients of $g^{-1}h$. The coefficients of $hg^{-1}$ give the same characterization.
\end{introA}

The relative coefficients of the fundamental representations, taken from both families, generate the fixed algebra of every nonzero power of $\mathcal V$. Let $B_{\rm L},B_{\rm R}$ be the subalgebras of invariants for the diagonal left and right actions and let $B_0=B_{\rm L}\cap B_{\rm R}$. By Theorem~\ref{group:fixed-generation}, $B_{\rm L}$ is free as a right $B_0$-module and $B_{\rm R}$ is free as a left $B_0$-module. Ordered multiplication gives a vector space isomorphism
\[ B_{\rm L}\otimes_{B_0}B_{\rm R} \ \xrightarrow{\ \sim\ }\ (\mathcal O_q(G)^{\otimes2})^{\mathcal V^m}\qquad(m\ne0). \]
At $q=1$ the fixed algebra is the coordinate ring of the fiber product of two copies of $G$ over the adjoint quotient. We lift a basis of this ring through the Peter--Weyl filtration in the second variable.

The braid relation does not characterize $\mathcal V$. On $1\otimes H_\lambda$, where $H_\lambda$ is the principal minor of dominant weight $\lambda$, the usual braiding interchanges the factors. The image under $\mathcal V$ has tensor rank $(\dim V_\lambda)^2$ for the simple module $V_\lambda$ (Proposition~\ref{group:universal-unit}). We also compare the exchange with the crystal commutor. For any nonempty set of selected colors of finite Cartan type, we show that the commutor on the coupled basis cannot be induced by an algebra homomorphism, even after adjoining auxiliary coefficients (Section~\ref{group:comparisons}).

\subsection*{Spectral parameters and the crystal lattice}

Let $0$ be the affine color and $J$ the remaining colors. We amalgamate only along $J$, leaving both affine vertices frozen. We prescribe the affine actions on the factors and use quantum factorization to transport their coproduct. This allows independent spectral parameters on the two factors. The spectral results below also apply to modules given independently of a cluster realization.

Let $V,W$ be finite-dimensional integrable type-one modules of level zero with upper crystal bases at $u=0$, where $u=v^{-1}$. Write $B,C$ for their crystals. The \emph{spectral twist} $W(Z)$ multiplies the actions of $E_0,F_0$ by $Z,Z^{-1}$, respectively. We seek an isomorphism of quantum affine modules
\[ \check R(Z): V(1)\otimes W(Z)\longrightarrow W(Z)\otimes V(1) \]
rational in $Z$ and sending $v_*\otimes w_*$ to $w_*\otimes v_*$ for fixed lattice vectors $v_*,w_*$ with crystal residues $b_*,c_*$. Assume for the next theorem that both tensor crystals are connected. For \emph{good modules} Kashiwara takes dominant extremal vectors~\cite[Sections~8--9]{KashiwaraLevelZero}.

\begin{introB}[Theorems~\ref{quantum:spectral-specialization}, \ref{quantum:exact-degree} and Corollary~\ref{quantum:sharpness}]
If $v_*,w_*$ are weight vectors whose total weight has multiplicity one, the normalized intertwiner exists. Whenever it exists, it identifies the crystal lattices over the localization defined in Section~\ref{quantum:spectral}. Its reduction sends $x$ to $Z^{H(x)}\sigma(x)$, where $\sigma$ is the combinatorial $R$-matrix and $H$ is the local coenergy normalized to vanish on $b_*\otimes c_*$. Let $d$ be the least monic polynomial denominator of $\check R$ and let $n$ be the total pole order of $\check R$ on $\mathbb P^1$, counting at each geometric point the largest pole order among the entries of $\check R$. The polynomial matrix $d\check R$ has degree $n$. Its coefficient maps are linearly independent, and
\[ \max H-\min H\ \le\ n\ \le\ h_J-r, \]
where $h_J=\sum_\lambda m_\lambda^2$ for the finite-type multiplicities $m_\lambda$, and $r$ is the rank of evaluation at the normalizing tensor on the space of finite-type intertwiners between the two orders. If some $m_\lambda=1$, then $\check R$ and its inverse are regular at zero and infinity, so $n=\deg d$.
\end{introB}

A weight of multiplicity one fixes the normalization of the formal intertwiner. A simple finite-type summand of multiplicity one suffices for absolute simplicity over $\mathbb Q(v,Z)$ and at every ratio with finite nonzero residue at $u=0$. We prove this by lifting matrix units. For general modules connectedness alone fails even in type $A_1^{(1)}$. For finite-dimensional homogeneous boundary modules, connectedness of the factor crystals suffices~\cite[Corollary~10.6]{QuantumTensor}.

If $\max H-\min H=h_J-1$, the finite-type decomposition is multiplicity-free. The affine generators $E_0,F_0$ connect distinct simple summands precisely when their coenergies differ by one, and both directions occur (Theorem~\ref{quantum:coenergy-path}). The eigenvalue ratios of $\check R(1)^{-1}\check R(Z)$ on neighboring summands determine the poles of every exterior power and the filtration at a singular spectral ratio (Corollaries~\ref{quantum:extreme-minors} and~\ref{specialization:tails}). With compatible factor bars the zero and pole of each successive ratio are conjugate under $v\mapsto v^{-1}$ (Corollary~\ref{quantum:bar-ratios}).

For finite-dimensional homogeneous pieces of full affine gluings we construct the rational intertwiner without assuming connectedness or multiplicity one (Theorem~\ref{quantum:full-comparison}). One auxiliary coefficient in the multiplication maps $m_{12},m_{21}$ of~\cite[Theorem~10.5]{QuantumTensor} supplies the parameter. The intertwiner reverses every dominant extremal tensor. At equal parameters the based lift $\widehat{\mathscr U}_{XY}$ of the unit-normalized exchange gives
\[ \check R(1)=m_{21}^{-1}\widehat{\mathscr U}_{XY}m_{12}. \]
A single principal $F$-polynomial computes the coenergy without an additive correction. For skew-symmetric seeds this amounts to maximizing a linear functional over quotients of a projective module. We prove regularity at zero and infinity, the braid relation and the compatibility of the affine bar with the full gluing.

In weight $\mu$ the determinant of the reversed multiplication gives the reduced denominator of $\det\check R(Z)_\mu$, normalized at zero. Its degree is the sum of the local coenergies in that weight and is unchanged at $v=1$ (Theorem~\ref{quantum:determinant}). The orders of the null root in the exchange grading groups restrict the powers of $Z$ in this denominator. The rational determinant itself specializes to a constant.

Move a subset of factors to the front, preserving the order in each part. Use ratio $Z$ at every crossing and undo the shuffle at ratio one. The resulting operator reduces to a diagonal matrix. For a common full gluing the canonical exponents are nonnegative and submodular in the subset. For other compatible normalizations, submodularity for all tensors holds exactly when each chosen pair minimizes local coenergy (Corollary~\ref{quantum:shuffle-gain}). Generic cyclicity gives the second difference formula even without a cluster realization (Section~\ref{quantum:cyclic-section}).

Singletons give the interaction coenergy (Theorem~\ref{quantum:interaction}). Adding intrinsic coenergies gives the leftward and rightward totals of~\cite[Section~6.1]{ThetaR} with explicit normalization shifts. We use traces modulo $u$ to impose bounds on string lengths and to compute affine multiplicities (Propositions~\ref{quantum:boundary-trace} and~\ref{quantum:path-degree}).

\subsection*{Reversal of the factors and specialization}

Let $V_1,\ldots,V_m$ be good modules over Kashiwara's ground field $\mathbb Q(q_s)$ or an extension $K$, where $q_s=q^{1/d}$ as in~\cite[(2.4)]{KashiwaraLevelZero}. Twist the factors at a common node by independent parameters $z_1,\ldots,z_m$. In their tensor product $M$ over $S=K[z_1^{\pm1},\ldots,z_m^{\pm1}]$, let $N$ be the submodule generated by the tensor of dominant extremal vectors. The normalized $R$-matrix for reversal maps $N$ isomorphically onto its counterpart in the reverse order, but can have poles on $M$. Which vectors belong to $N$?

\begin{introC}[Theorem~\ref{quantum:laurent-intersection} and Corollary~\ref{quantum:good-denominator}]
Write $M_w$ for the tensor product in reverse order, $R$ for the normalized $R$-matrix reversing the factors and $D$ for the product of the least pairwise denominators in the original order. Then $N$ is locally free of full rank and
\[ N=M\cap R^{-1}M_w,\qquad \operatorname{Ann}_S(M/N)=(D). \]
\end{introC}

For two factors at Kashiwara's distinguished node, the inclusion $DM\subseteq N$ is Kashiwara's Conjecture~10.5~\cite[p.~39]{KashiwaraLevelZero}. Theorem~C gives the entire ideal carrying $M$ into $N$. Kashiwara's cyclicity theorem supplies a generating order at each point of the parameter torus. At the generic point of a prime divisor, at most one unordered pair can have a pole in either order. We can reach the generating order from one of the two opposite orders without crossing that pair.

Does the intersection formula survive specialization along a curve? Take a formal curve over $A=k[[s]]$, with $k$ an algebraically closed extension of the ground field. Assume its generic point avoids all pairwise poles in both orders. Write $M_A,M_{w,A}$ for the two tensor products and $N_A$ for the submodule generated by the extremal tensor in $M_A$.

\begin{introD}[Theorem~\ref{specialization:criterion}]
At the special point choose an order in which the extremal tensor generates the fiber. Let $P,Q$ be the specializations of the normalized maps from this order to the original and reversed orders. Then
\[ N_A=M_A\cap R(s)^{-1}M_{w,A} \quad\Longleftrightarrow\quad \ker P\cap\ker Q=0. \]
\end{introD}

For two factors the equality always holds. In general, failure is detected by a module supported in codimension at least two on the parameter torus (Proposition~\ref{specialization:dual}). The bound is sharp. Suppose the normalized exchange of two good modules $V,W$ has a simple pole at $\zeta\ne0$ with residue of rank $p$. On $V,W,V$ let $a,b$ be the orders of contact with $z_2/z_1=\zeta$ and $z_2/z_3=\zeta$ at $(1,\zeta,1)$. Then Theorem~\ref{specialization:triple} gives
\[ \bigl(M_A\cap R(s)^{-1}M_{w,A}\bigr)/N_A\simeq\bigl(A/(s^{\min(a,b)})\bigr)^{p\dim V}. \]
When $z_1=z_3$, reversal is the identity in positional coordinates. The singular pairwise maps still leave a proper cyclic submodule.

Leading terms of minors determine the Jantzen filtration of the reversal. Together with the valuations of pairwise determinants, they give the length of the quotient. For a general tangent direction the filtration depends only on that direction, and each layer has constant composition multiplicities (Theorem~\ref{specialization:flags}).

\section{Quantum lifts of cluster \texorpdfstring{$R$}{R}-matrices}
\label{group:upper-global-section}

\subsection{Comparison of the two orders}\label{groupR:global}

We follow~\cite[Sections~1--4]{QuantumTensor}. A \emph{chart} of a seed $\Sigma$ is any seed obtained from it by mutation, including $\Sigma$ itself. Write $B$ for the skew-symmetrizable matrix of the chart, with positive integers $d_i$ satisfying $B_{ij}d_j=-B_{ji}d_i$. Mutation at a mutable vertex $k$ uses the row $B_{k,*}$. We leave the original frozen variables uninverted. In each factor $\Sigma_a$, $a=1,2$, we assume that the mutable matrix admits a \emph{reddening sequence}, after which all principal $c$-vectors are entrywise nonpositive. We also assume that every frozen vertex is a source in some chart.

An \emph{exchange grading} assigns degrees in an abelian group to the chart variables so that each mutable exchange row has degree zero. A Laurent polynomial has \emph{pointed degree} $g$ if its leading monomial has exponent $g$ and coefficient one, and every other exponent is obtained by subtracting a nonzero nonnegative integral combination of mutable rows. We use principal coefficients to distinguish these combinations when the rows are dependent.

In each factor we select frozen vertices indexed by a set $J$
of \emph{boundary colors}. For a frozen vertex $i$ the
\emph{boundary monomial} in a sink chart ($B_{ik}\le0$ for all mutable $k$) is
$M_i=\prod_{k}x_k^{-B_{ik}}$, with $k$ ranging over the mutable
vertices. In a source chart ($B_{ik}\ge0$) it is $M_i^\star=\prod_k x_k^{B_{ik}}$.
Each selected $i$ must have a sink chart $t$ and an
\emph{exact source partner} $p_a(i)$. This means that the pointed
degree of $M_{p_a(i)}^\star$ in $t$ is $e_i+e_{p_a(i)}-m_i$,
where $e_j$ is the coordinate vector at $j$ and $m_i$ is the
exponent vector of $M_i$. The numbers $\varepsilon_i,\varphi_i$ of possible raises and lowerings in color $i$ give the coroot weight $\wt_i=\varphi_i-\varepsilon_i$, an exchange grading. The \emph{boundary Cartan matrix} has entries $\wt_i(m_j-e_j)$, where we compute the \emph{raising shift} $m_j-e_j$ in a $j$-sink chart. We assume that the matrices and symmetrizing integers agree on $J$ and that the common matrix has finite type. Let $\mathfrak g_J$ be its semisimple Lie algebra.

For each order $ab\in\{12,21\}$, write $\Sigma_{ab}^J=\Sigma_a*_J\Sigma_b$ for the $\tau$-amalgamation along $J$, abbreviated to $\Sigma_{ab}$ for fixed $J$. The selected vertices of factor $a$ become mutable and those of factor $b$ remain frozen. The \emph{regular tropical points} index the finite theta functions regular along the original frozen divisors. The tropical factorizations $\Phi_{ab}$ identify these points with the elements of the corresponding tensor product crystals~\cite[Theorem~2.3 and Proposition~2.8]{Tensor}. Mutating only within the two factors gives a \emph{paired chart}. There $\Phi_{ab}$ acts on exponents by the integral shear of~\cite[\S1.1]{QuantumTensor}.

For a seed $\Sigma$ choose a compatible extension by invertible frozen variables. The integral bar-invariant lifts of the residue basis of the common crystal lattice form the global cluster basis after localization. Each original frozen vertex admits a source chart, so the regular lifts form the global cluster basis with these variables kept polynomial~\cite[Theorem~1.1 and Corollary~3.4]{FeiLiu}.

The \emph{intrinsic quantum module} $Q(\Sigma)$ identifies lifts that differ by normalized translation in the auxiliary exponents. Their images $L^\Sigma_\delta$, one for each regular tropical point $\delta$, form its upper global basis for $U_v(\mathfrak g_J)$. The module and basis are independent of the extension and compatible form~\cite[Theorem~8.1]{FeiLiu}, \cite[Proposition~2.1]{QuantumTensor}. Write $Q_a=Q(\Sigma_a)$, $Q_{ab}=Q(\Sigma_{ab})$ and $L^{ab}_\delta=L^{\Sigma_{ab}}_\delta$. The normalized factorizations over $\mathbb Q(v)$ are
\[ T_{12}:Q_{12}\longrightarrow Q_1\otimes Q_2,\qquad T_{21}:Q_{21}\longrightarrow Q_2\otimes Q_1 . \]
We take the coproduct
\[ \Delta(E_i)=E_i\otimes K_i^{-1}+1\otimes E_i,\qquad \Delta(F_i)=F_i\otimes1+K_i\otimes F_i,\qquad \Delta(K_i)=K_i\otimes K_i . \]
We omit the superscript on $L^\Sigma_\delta$ when the seed is clear.
Write $\mathbf B_{x\otimes y}$ for the tensor product upper global
basis element with residue $[L_x]\otimes[L_y]$ at $v^{-1}=0$.
If $\Phi_{12}(\delta)=(x,y)$, then
$T_{12} L^{12}_\delta=\mathbf B_{x\otimes y}$, and similarly in the
other order~\cite[Theorems~3.4 and~4.1]{QuantumTensor}.

A linear isomorphism is \emph{based} if it takes one specified basis
bijectively onto the other. A \emph{direct cluster isomorphism}
$W:\Sigma_{12}\to \Sigma_{21}$ identifies two charts by a relabeling that preserves the
entries of the exchange matrix with at least one mutable index, the symmetrizing
integers and the set of noninvertible frozen variables. We require
$W$ to carry the selected boundary vertices and their exact partners
to their counterparts under a permutation $\rho$ of $J$.
Denote its tropicalization by $W^{\rm trop}$ and its action in tensor
coordinates by $w_{\rm cr}=\Phi_{21} W^{\rm trop}\Phi_{12}^{-1}$.

\begin{proposition}\label{groupR:based-exchange}
There is a unique based lift $W^q:Q_{12}\to Q_{21}$ inducing $W^{\rm trop}$ on the crystals. It intertwines the Chevalley generators up to $\rho$, and
\[ W^q L^{12}_\delta=L^{21}_{W^{\rm trop}\delta},\qquad (T_{21}W^qT_{12}^{-1})\mathbf B_{x\otimes y}=\mathbf B_{w_{\rm cr}(x,y)} . \]
The same assertions hold when the two factors of the target are reindexed by diagram automorphisms preserving the symmetrizers, provided $W$ matches the resulting boundary data. These lifts respect composition. Once the colors are identified, every braid relation on the tensor crystals holds for the corresponding lifts.
\end{proposition}
\begin{proof}
In each of the two charts adjoin one invertible frozen variable
per mutable vertex, with the corresponding unit column. Choose
matching integral compatible forms on the extended exchange matrices
\cite[Proposition~1.3]{QuantumTensor}. The resulting relabeling preserves the integral form and bar and identifies the common lattices and their residue bases. By uniqueness of the lifts it identifies the localized global cluster bases~\cite[Theorem~1.1]{FeiLiu}. It also preserves the frozen orders, hence regularity. In an $i$-sink chart the raising operator sends
the based monomial $X^b$ to $[b_i]_{v^{d_i}} X^{b+m_i-e_i}$, where
$[n]_z=(z^n-z^{-n})/(z-z^{-1})$. Hence the isomorphism intertwines
the raising operators and the coroot gradings, with colors permuted by
$\rho$. Integrability for each simple root then gives the same
conclusion for the lowering operators.

The isomorphism commutes with normalized translations of the
auxiliary exponents. Identifying each basis element with its translates
gives the first formula by~\cite[Proposition~2.1]{QuantumTensor}.
Only the matching of boundary vertices, partners and symmetrizers enters the argument, so it also applies to the reindexed target. The formula proves uniqueness, independence of all choices and
compatibility with composition. Applying $T_{12},T_{21}$ gives the second
formula. After identifying the colors, tensoring a based isomorphism
with the identity induces the corresponding permutation of the tensor
product upper global basis~\cite[Lemma~8.4 and Theorem~8.5]{QuantumTensor}.
Thus the two braid composites agree on that basis whenever they agree
on the crystal.
\end{proof}

In a \emph{full $\tau$-amalgamation} we select all frozen vertices in both factors. Write $p_a$ for the partner permutation of factor $a$ and $\Psi_a$ for its relative Donaldson--Thomas square. The normalized reddening sequence and relabeling of~\cite[Theorem~1.1]{ThetaR} give a direct isomorphism $R_{12}:\Sigma_{12}\to\Sigma_{21}$ with color permutation $p_2^{-1}$. Let $r_{12}=\Phi_{21}R_{12}^{\rm trop}\Phi_{12}^{-1}$ and $\psi_2=(\Psi_2^{-1})^{\rm trop}$. For a regular point $y$ let $\nu_i(y)$ be the order of its theta function at the frozen variable of color $i$. By~\cite[Corollary~3.4]{FeiLiu}, this is also the order of any representative of $L_y$ in the global cluster basis and of its specialization at $v=1$. Write $\wt(x)$ for the vector of coroot weights. Addition of a vector to a point means translation of its frozen coordinates. By~\cite[Theorem~1.4]{ThetaR} we have
\[ \nu_{p_2(i)}(y)\ge\varepsilon_i(x)\quad(i\in J)\quad\Longrightarrow\quad T_{21}R_{12}^qT_{12}^{-1}\mathbf B_{x\otimes y} =\mathbf B_{(\psi_2(y)+\wt(x))\otimes x}. \]
The image of this region consists of all regular pairs $(z,x)$ with $\nu_i(z)\ge\varphi_i(x)$ for every $i\in J$~\cite[Theorem~1.4]{ThetaR}. This also characterizes the image before applying $T_{21}$. In a reversed paired chart, apply the inverse shear linearly to the based Laurent monomials of $L_z\otimes L_x$. By~\cite[Proposition~2.5]{QuantumTensor} the result equals the entire lift in the reversed gluing precisely on this region. For fixed clusters in the two factors, pairs of based cluster monomials satisfying the original inequalities correspond to the based cluster monomials of one glued cluster, modulo normalized auxiliary translations~\cite[Theorem~1.4]{ThetaR}, \cite[Corollary~7.4]{QuantumTensor}.

For frozen monomials of exponents $u,z$ this gives the exponents $w,u$ in the reversed order with $w_i=z_{p_2(i)}-u_i+u_{p_1(i)}$ whenever $u_i\le z_{p_2(i)}$. The composition law of~\cite[Theorem~1.1]{ThetaR} lifts to $R_{21}^q R_{12}^q=(\Psi_{12}^{-1})^q$, where $\Psi_{12}$ is the relative square of the amalgamation. For partial gluing Proposition~\ref{groupR:based-exchange} requires a direct isomorphism before any frozen variables are specialized to one.

\subsection{Exchanging adjacent factors}

Let $A,B,C$ be seeds with the same finite boundary Cartan matrix and symmetrizers, with exact partners at all frozen vertices. Assume that each factor admits reddening. We write $A*B$ for full gluing. If $p=p_A$, let \({}^p B\) denote $B$ with color $i$ acting as the original color $p(i)$. Permutations compose from right to left. In crystal tensor coordinates define
\[ s_{A,B}(x,y)=\bigl({}^p y',(\Psi_A^{-1})^{\rm trop}x'\bigr), \qquad (y',x')=r_{BA}^{-1}(x,y). \]
This is the color-preserving map of~\cite[Section~1.5]{ThetaR}. Indeed, $r_{BA}^{-1}$ permutes colors by $p$, and both the reindexing of $B$ and $\Psi_A^{-1}$ undo this permutation. The partner $p$ preserves the Cartan matrix and symmetrizers, so reindexing the Chevalley generators respects the coproduct. With $q=p_B$, the partner of \({}^p B\) is $p^{-1}qp$. Hence the partner of the target gluing is $p(p^{-1}qp)=qp$, as in the source. The direct isomorphism of~\cite[Section~1.5]{ThetaR} therefore satisfies the boundary conditions of Proposition~\ref{groupR:based-exchange}. Let $\mathcal S_{A,B}$ be the based lift of $s_{A,B}$ in tensor coordinates, from $Q(A)\otimes Q(B)$ to $Q({}^p B)\otimes Q(A)$. We identify the quantum module of a product with the tensor product by the normalized factorization.

\begin{theorem}\label{groupR:reindexed-braid}
The words $121$ and $212$ in adjacent $\mathcal S$'s, using the current colors at each step, give the same based isomorphism
\[ Q(A)\otimes Q(B)\otimes Q(C)\longrightarrow Q({}^{p_Bp_A}C)\otimes Q({}^{p_A}B)\otimes Q(A). \]
Moreover, writing $q=p_B$, we have
\[
\begin{aligned}
 \mathcal S_{A,B*C}&=(\Id\otimes\mathcal S_{A,C})(\mathcal S_{A,B}\otimes\Id),\\
 \mathcal S_{A*B,C}&=(\mathcal S_{A,{}^q C}\otimes\Id)(\Id\otimes\mathcal S_{B,C}).
\end{aligned}
\]
\end{theorem}
\begin{proof}
Theorem~5.3 of~\cite{Tensor} gives the common crystal factorization. Reindexing both the joining and the exterior vertices identifies \({}^p(B*C)\) with \(({}^pB)*({}^pC)\). Its normalized factorization is the reindexed factorization of $B*C$, as is seen on the upper global basis. In the word $121$ the final color indexing of $C$ is \({}^{p^{-1}qp}({}^p C)={}^{qp}C\), and in $212$ it is \({}^p({}^q C)={}^{qp}C\). This also gives the indexing in the second product identity since $p_{A*B}=qp$.

By~\cite[Lemma~1.7 and Theorem~1.8]{ThetaR}, the adjacent crystal maps act on the indicated pairs and satisfy all three identities. Each adjacent based lift tensored with the identity acts on the iterated upper global basis by the corresponding crystal map, with coefficient one~\cite[Lemma~8.4 and Theorem~8.5]{QuantumTensor}. The two sides of each identity therefore agree on every basis element.
\end{proof}

For skew-symmetric $A,B$ we can compute the permutation of the basis by presentations. Choose the nondegenerate realizations over $\mathbb C$ of~\cite[Theorem~3.4]{QPAmalgamation}. Negation identifies regular degrees with \emph{$\mu$-supported projective weights}, the differences $[P_0]-[P_1]$ for which a general presentation $P_1\to P_0$ has cokernel supported on the mutable vertices~\cite[Lemma~3.2 and the subsequent comparison]{QPAmalgamation}. Glue the weights by the inverse projective shear of~\cite[Theorem~1.8]{QPAmalgamation}. Convert the result to an injective weight, apply the injective shear, reverse the factors and convert back. By~\cite[Theorems~2.9 and~2.11]{ThetaR}, this switch, with the new first factor reindexed by $p$, is $s_{A,B}$ under negation. Thus it computes $\mathcal S_{A,B}$ on every basis element.
One can instead choose a direct automorphism $d_{B,A}$ of $B$ inducing $p_A^{-1}$ for each ordered pair, when these automorphisms exist. Replace \({}^p y'\) by $d_{B,A}^{\rm trop}y'$ above. With the original colors the based lifts satisfy the braid relation precisely when $d_{C,B}$ and $d_{C,A}$ commute on $C$~\cite[Corollary~1.9]{ThetaR}. Indeed equality of the lifts is equivalent to equality on the crystal, which detects a direct map by its values on the degrees of chart variables.

\subsection{Compatible forms and ordered multiplication}\label{group:ordered-multiplication}

Let $E$ consist of the mutable rows of $B$, with the mutable
columns first. A \emph{compatible form} is an alternating matrix
$\Lambda$ satisfying $E\Lambda=-(D\mid0)$, where
$D=\operatorname{diag}(d_i)$ on the mutable vertices. The based
monomials of the quantum torus multiply by
$X^a X^b=v^{\Lambda(a,b)}X^{a+b}$. For rational forms we extend
scalars to $\mathbb Q(v^{1/N})$, where $N\Lambda$ is integral.

\begin{lemma}\label{thetaR:quantum-word}
Suppose a sequence of mutations followed by a relabeling identifies two classical seeds. It identifies their prescribed quantum seeds if and only if it transports the first form to the second. Mutation at $k$ takes the current form $\Lambda$ to $A_k^{\mathsf T}\Lambda A_k$, where
\[ A_ke_j=e_j\quad(j\ne k),\qquad A_ke_k=-e_k+\sum_j[B_{kj}]_+e_j,\qquad [a]_+=\max(a,0). \]
For a direct isomorphism as above, the resulting isomorphism of quantum upper cluster algebras realizes $W^q$.
\end{lemma}
\begin{proof}
The mutation formula is~\cite[(3.2), (3.4) and Proposition~4.7]{BZ} in the row convention. Equality of forms after the final permutation is necessary by the commutation factors and sufficient by the multiplication formula. The identification respects all subsequent mutations and the polynomial frozen variables, hence the intersections of the chart rings. The proof of Proposition~\ref{groupR:based-exchange} now applies without auxiliary coefficients.
\end{proof}

Write $S_{12}=T_{12}^{-1}$, $j_1(a)=S_{12}(a\otimes1)$ and
$j_2(b)=S_{12}(1\otimes b)$. In the coordinates of the tropical shear
of~\cite[Section~1]{QuantumTensor}, $\Lambda$ restricts to a
compatible form on each factor. Its mixed pairing $\kappa(A_1,A_2)$
depends only on the \emph{exchange degrees} $A_1,A_2$, the classes of
the exponents modulo the lattices spanned by the mutable rows of the respective exchange matrices. For homogeneous
$a,b$ of these degrees we have~\cite[Proposition~4.4 and Lemma~4.5]{QuantumTensor}
\[ v^{-\kappa(A_1,A_2)}j_1(a)j_2(b)=S_{12}(a\otimes b),\qquad v^{\kappa(A_1,A_2)}j_2(b)j_1(a)=S_{12}\bigl(\Theta_J(a\otimes b)\bigr). \]
Here $\Theta_J$ is Lusztig's quasi-$R$-matrix defining the tensor
product bar involution. Each nonconstant term raises the first weight
and lowers the second. Thus the two products differ by a scalar if
$a$ is highest or $b$ is lowest. Both normalized identities descend
to the quotient by auxiliary translations. These formulas compare two orders
of multiplication in a single amalgamation. The based lift $W^q$ maps $Q_{12}$ to $Q_{21}$.

\section{The quantum \texorpdfstring{$R$}{R}-matrix for \texorpdfstring{$G\times G$}{G x G}}
\label{group:standard-basis}

Let $G$ be a connected, simply connected complex semisimple group
with a pinning, and let $\mathfrak g=\operatorname{Lie}(G)$.
Write $A=\mathcal O(G)$ over $\mathbb C$ and
$A_q=\mathcal O_q(G)$ over $\mathbb C(v)$, where $q=v^2$.
We identify the factors in the two orders by position. The based lift
of the seed map chosen below then acts on $A_q\otimes A_q$.
We determine which multiplications it preserves, characterize it by
its action on matrix coefficients and describe its fixed algebra.

\subsection{The two regular actions and the choice of orientation}

We use the double Bruhat seed for $(w_0,w_0)$ in the
Berenstein--Zelevinsky orientation~\cite[Section~8]{BZ},
where $w_0$ is the longest Weyl group element.
Write $C_G$ for the Cartan matrix of $G$.
For a simple root $\alpha_i$, define $i^*$ by
$w_0\alpha_i=-\alpha_{i^*}$. The boundary Cartan matrix for the
two regular actions is $C_G\oplus C_G$. The partner involution
interchanges $L_i$ and $R_{i^*}$, where the frozen variables
are the generalized minors
\[ L_i=\Delta_{\omega_i,w_0\omega_i},\qquad R_i=\Delta_{w_0\omega_i,\omega_i}. \]
Here $\omega_i$ is the $i$-th fundamental weight. We use all
boundary colors in the amalgamation. For the identification with the
quantized coordinate ring and the boundary actions we refer to
\cite[Section~9]{QuantumTensor}.

Let $\tau$ be Chevalley transposition followed by the pinned
diagram automorphism $i\mapsto i^*$. Applying $\tau$ to both
factors of $\Sigma_{21}$ cancels the color permutation of $R_{21}^{-1}$.
Write $W=(\tau\times\tau)R_{21}^{-1}:\Sigma_{12}\to\Sigma_{21}$
for the resulting direct cluster isomorphism. In tensor coordinates
let $v_{\rm cr}=\Phi_{21}W^{\rm trop}\Phi_{12}^{-1}$ be its map on crystals
and $V$ its action on functions.
By~\cite[Lemma~2.3 and Theorem~2.5]{ThetaR},
\[ v_{\rm cr}(x,1)=(1,x),\qquad (Vf)(g,h)=f(h,hg^{-1}h). \]
Here $1$ is the crystal element of the constant function. Thus
$V=(F^{-1})^*$ for the point map $F(g,h)=(gh^{-1}g,g)$ of~\cite{ThetaR}.

Let $U=U_q(\mathfrak g)$. For a finite-dimensional type-one
$U$-module, a vector $w$ and a covector $\xi$, the matrix
coefficient $c(z)=\xi(zw)$ has \emph{biweight} $(\gamma,\delta)$
if $w$ has weight $\delta$ and $\xi$ vanishes outside the
weight space of $\gamma$. The two raising operators act by
\[ (E_i^{\rm L}c)(z)=c(F_i z),\qquad (E_i^{\rm R}c)(z)=c(z E_i). \]
They raise $\gamma$ and $\delta$, respectively. Their boundary
colors are $R_{i^*}$ and $L_{i^*}$.
In particular the principal minor $H_\lambda=\Delta_{\lambda,\lambda}$
of any dominant weight $\lambda$ is highest for both actions.

The calculations in~\cite[Section~2]{ThetaR} use the opposite
orientation, in which $H_\lambda$ is simultaneously lowest.
To translate the notation for minors, let $K$ be the group automorphism
interchanging the pinned root subgroups $x_i(a)$ and $y_{i^*}(a)$
and acting by $w_0$ on the torus. Normalize its intertwiner on
each fundamental representation by sending the highest vector to
the pinned lowest vector. It interchanges opposite divided powers
along every extremal string, so it sends the normalized extremal
vectors to one another with coefficient one. Thus
$K^*\Delta_{\gamma,\delta}=\Delta_{w_0\gamma,w_0\delta}$.
At a cut in a double word, let $u$ be the negative prefix and $w$ the positive suffix read backwards, viewed as Weyl group elements. Reversing the word without changing signs replaces them by $w_0u,w_0w$ at the reflected cut. Indeed, if the negative word factors as $uv=w_0$, the new prefix is $v^{-1}=w_0u$, and the same calculation applies to the positive suffix. Reflection interchanges the strings to the left and right of each node. By the rule in~\cite[pp.~19--20]{GroupSW}, this negates each local contribution to the exchange matrix. This identifies the two orientations. Applying $K$ to both factors commutes with
the substitution $(g,h)\mapsto(h,hg^{-1}h)$.

\paragraph{Normalization of the tensor basis.}
Normalize the invariant form by
$(\alpha_i,\alpha_i)=2d_i^\circ$, with the $d_i^\circ$
relatively prime on each simple component. The symmetrizing integer
on the compatibility diagonal at a vertex of type $i$ is
$2d_i^\circ$. Write $G^{\rm up}(b)$ for the element of
Kashiwara's upper global basis indexed by $b$. On the biweight
space of $(\gamma,\delta)$ we use the normalization
\[ d(\gamma,\delta)=\frac{(\delta,\delta)-(\gamma,\gamma)}4,\qquad D_G(c)=q^{d(\gamma,\delta)}c,\qquad D_G(L_x)=G^{\rm up}(b_x). \]
The first two identities define $d$ and $D_G$. The third is the
identification of the global cluster basis with Kashiwara's upper global basis
\cite[Theorem~11.1 and Proposition~11.2]{FeiLiu}, with $b_x$
the crystal residue of $D_G(L_x)$.
For $\eta=\delta-\gamma$ we have
$2d(\gamma,\delta)=(\gamma,\eta)+(\eta,\eta)/2\in\mathbb Z$,
since $\eta$ belongs to the root lattice. Hence $D_G$ rescales
by integral powers of $v$.

\begin{theorem}\label{group:standard-based}
The operator
\[ \mathcal V=(D_G\otimes D_G)T_{21} W^q T_{12}^{-1}(D_G\otimes D_G)^{-1} \]
commutes with both diagonal regular actions on $A_q\otimes A_q$.
If $v_{\rm cr}(x,y)=(y',x')$, then
\[ \mathcal V G^{\rm up}(b_x\otimes b_y) =G^{\rm up}(b_{y'}\otimes b_{x'}). \]
At $v=1$ it specializes to $V$ on $\mathcal O(G\times G)$.
\end{theorem}
\begin{proof}
Since $W$ fixes every color, its based lift intertwines both
actions and permutes the lifts according to
$W^{\rm trop}$ by Proposition~\ref{groupR:based-exchange}.
For either order, the factorization followed by $D_G\otimes D_G$
intertwines the boundary actions with the diagonal regular actions
and identifies the two bases~\cite[Section~9.1 and Theorem~9.2]{QuantumTensor}.
These maps specialize at $v=1$ to the classical factorizations.
Transport the compatible form of that theorem along $W$.
By Lemma~\ref{thetaR:quantum-word}, $W^q$ is then realized by
quantum mutations and relabeling. These specialize to $W$, so
$\mathcal V$ specializes to $V$.
\end{proof}

Thus $V$ acts on the specialized upper global basis by the same permutation as on the coupled theta basis. The rescaling $D_G\otimes D_G$ acts separately on each term of a tensor expansion, since the individual biweights can vary within one upper global basis element.
The adjacent copies of $\mathcal V$ on $A_q^{\otimes m}$ therefore give a based action of the braid group. Indeed, the braid relation on crystals~\cite[Corollary~2.6]{ThetaR} lifts by Proposition~\ref{groupR:based-exchange} and conjugation by $D_G^{\otimes m}$.

\subsection{Invariance of the compatible form}

Fix a rational compatible form $\Lambda$ on the full amalgamation
with the prescribed diagonal. Choose a positive integer $N$ with
$N\Lambda$ integral and extend scalars to $\mathbb K=\mathbb C(s)$,
where $s=v^{1/N}$. Write $\star_\Lambda$ for the multiplication
transported to $A_q\otimes A_q$ by $(D_G\otimes D_G)T_{12}$.

\begin{theorem}\label{group:form-preserved}
After identifying the two orders by position, the mutation sequence
and relabeling defining $W$ preserve every such form $\Lambda$.
Consequently $\mathcal V$ is an algebra automorphism for
$\star_\Lambda$.
\end{theorem}
\begin{proof}
We first show that the restriction of a compatible form to either
factor in shear coordinates determines the form. The difference
of two such forms annihilates the exchange rows, so it descends
to the rational exchange grading. By~\cite[Proposition~1.2 and
Section~9]{QuantumTensor} this grading is the direct sum of the two
factor gradings modulo the
differences of corresponding raising degrees. Those degrees form
a basis in each factor. Thus either factor maps isomorphically onto
the quotient, which proves the assertion. Moreover, every compatible
form on a single group factor extends to the amalgamation with
that form on both factors~\cite[Corollary~9.1]{QuantumTensor}.
Applying uniqueness to this extension shows that the two
restrictions of $\Lambda$ coincide.

Let $\Lambda'$ be the form on $\Sigma_{21}$ obtained by transporting
$\Lambda$ along the mutations and relabeling defining $W$.
Before rescaling by $D_G$, the map of quantum
seeds sends $j_1(L_x)$ to $j_2(L_x)$ for every $x$.
Indeed, an upper global basis element with a unit factor is a pure
tensor by~\cite[Corollary~7.3]{QuantumTensor}, and $v_{\rm cr}(x,1)=(1,x)$. The embeddings $j_1,j_2$
are algebra homomorphisms for the restricted forms
\cite[Propositions~3.1 and~5.5]{QuantumTensor}. Apply the map to
pairs of chamber minors in a single chart of the first factor.
Their commutation factors determine the entries of the restricted
form. Thus the second restriction of $\Lambda'$ equals the first
restriction of $\Lambda$, whence $\Lambda'=\Lambda$.
Lemma~\ref{thetaR:quantum-word} gives the algebra assertion.
\end{proof}

Over $\mathbb Q$ the exchange degree of a factor is its biweight
and that of the amalgamation is the sum of the two biweights. For homogeneous
$a,b\in A_q$ of biweights $A_1=(\gamma,\delta)$ and
$A_2=(\gamma',\delta')$ the ordered product formula gives
\begin{equation}\label{group:q-ordered}
 a\otimes b=v^{-\kappa(A_1,A_2)}(a\otimes1)\star_\Lambda(1\otimes b).
\end{equation}
Indeed $D_G$ preserves each biweight space, so the two individual
rescalings cancel. For the extension of the standard factor forms
we have $\kappa(A_1,A_2)=-(\gamma,\gamma')-(\delta,\delta')$.
For this extension the least positive $N$ with $N\Lambda$
integral is $m_G/\gcd(m_G,2)$, where $m_G$ is the exponent of
the weight lattice modulo the root
lattice~\cite[Theorem~9.2 and Proposition~9.3]{QuantumTensor}.

\subsection{Relative matrix coefficients}\label{group:relative-quantum-section}

Classically the substitution $(g,h)\mapsto(h,hg^{-1}h)$ fixes
$g^{-1}h$ and $hg^{-1}$. Their matrix coefficients are the
invariants for simultaneous left and right translation, respectively.
We construct their quantum analogues using these two actions.

Equip $U$ with the coproduct $\Delta_U$ of
Section~\ref{groupR:global} and write $S_U$ for its antipode.
The two actions on $A_q$ are
\[ (u\cdot_{\rm L} f)(x)=f(\phi(u)x),\qquad (u\cdot_{\rm R} f)(x)=f(xu), \]
where $\phi$ is the algebra anti-involution exchanging $E_i,F_i$
and fixing $K_i$~\cite[Section~11.1]{FeiLiu}.
The ordinary multiplication on $A_q$ is dual to a second coproduct
\cite[arXiv version, (1.1)--(1.2) and Section~8.1]{KKKOMonoidal},
\[ \Delta_+(E_i)=E_i\otimes1+K_i\otimes E_i,\qquad \Delta_+(F_i)=F_i\otimes K_i^{-1}+1\otimes F_i. \]
We have $S_+=\phi S_U^{-1}\phi^{-1}$ for its antipode, since
$S_+(E_i)=-K_i^{-1}E_i$, $S_+(F_i)=-F_iK_i$ and
$S_+(K_i)=K_i^{-1}$. Thus $S_{A_q}(f)=f\circ S_+$, while
$\Delta_{A_q}$ is dual to multiplication in $U$.

We define two maps, the \emph{relative coproducts}, by
\[ J_q(f)(x,y)=f(S_+(x)y),\qquad J_q^{\rm r}(f)(x,y)=f(yS_U^{-1}(x))\qquad(x,y\in U). \]
In particular $J_q=(S_{A_q}\otimes\Id)\Delta_{A_q}$.
For the ordinary multiplication $J_q$ is an algebra map into
$A_q^{\rm op}\otimes A_q$.

For a dominant weight $\lambda$, write $\lambda^*=-w_0\lambda$
and let $V_\lambda=V(\lambda)$ denote the simple module of highest
weight $\lambda$ in either setting. Write $C_\lambda\subset A$ and
$C_{\lambda,q}\subset A_q$ for its classical and quantum matrix
coefficient spaces. By duality both relative coproducts send
$C_{\lambda,q}$ into $C_{\lambda^*,q}\otimes C_{\lambda,q}$.

\begin{lemma}\label{group:relative-quantum-invariants}
The maps $J_q,J_q^{\rm r}$ identify $A_q$ linearly with the
invariant subspaces of the diagonal left and right actions,
respectively. Both inverses are induced by
$\epsilon_{A_q}\otimes\Id$, where $\epsilon$ denotes the counit.
For either action, the elements of the tensor product upper global
basis of weight zero with $\varepsilon_i=0$ for every color of
that action form a basis of the invariant subspace. Here
$\varepsilon_i$ counts the possible raises in color $i$. In any fixed chart of the amalgamation, the corresponding pointed degrees are the integral points of a rational polyhedral cone. The map $(D_G\otimes D_G)T_{12}$ takes the quantum theta functions of these degrees to a basis of the same invariant subspace.
\end{lemma}
\begin{proof}
Write $\Delta_U(u)=\sum u_{(1)}\otimes u_{(2)}$.
For the diagonal right action on $J_q^{\rm r}(f)$, the factor inserted
between $y$ and $S_U^{-1}(x)$ is
$\sum u_{(2)}S_U^{-1}(u_{(1)})=\epsilon_U(u)1$.
For the left action on $J_q(f)$, the factor between $S_+(x)$ and $y$
is the image of this sum under $\phi$, since $S_+\phi=\phi S_U^{-1}$.
Thus both images are invariant, and evaluation at $x=1$ recovers $f$.

By the Peter--Weyl decomposition~\cite[Section~9.3]{QuantumTensor}
and Schur's lemma, the invariants of either diagonal action on
$C_{\lambda,q}\otimes C_{\mu,q}$ vanish unless $\lambda=\mu^*$.
In that case the two free matrix indices give
$(\dim V_\mu)^2=\dim C_{\mu,q}$ copies of the invariant line in
$V_{\mu^*}\otimes V_\mu$. Thus each image is the full invariant
space for its action.

For the chosen action, invariance is equivalent to having weight
zero and being killed by all its simple raising operators.
On the amalgamation, use the integral form $N\Lambda$ with parameter $s=v^{1/N}$ and symmetrizing integers $Nd_i$. By~\cite[Propositions~4.13 and~4.15]{FeiLiu}, the joint kernel of the selected raising operators has two bases, one consisting of elements of the global cluster basis and the other of quantum theta functions. Both are indexed by the integral points of the same rational polyhedral cone. The coroot weights are linear in the pointed degree for either basis, so imposing weight zero cuts this cone by rational hyperplanes. The map $(D_G\otimes D_G)T_{12}$ intertwines the actions and takes the first basis on this slice to the indicated tensor product upper global basis elements by~\cite[Theorem~9.2]{QuantumTensor}.
\end{proof}

\paragraph{Specialization at $s=1$.}
We use the local ring $\mathcal O=\mathbb C[s^{\pm1}]_{(s-1)}$
in the proofs of uniqueness and generation below. The
$\mathcal O$-span of the tensor product upper global basis
is an algebra for $\star_\Lambda$ with special fiber $A\otimes A$.
Indeed the amalgamated upper cluster algebra has a Laurent integral
form, the factorization identifies it with the tensor product of
the factor lattices, and $D_G$ rescales by units
\cite[Proposition~2.3 and Theorems~3.4, 4.1 and~9.2]{QuantumTensor}.

The two regular actions generate
$C_{\lambda,q}$ from $H_\lambda$. By~\cite[Lemma~2.4 and
Section~9.3]{QuantumTensor} the resulting simple summands split
the factor lattice over $\mathcal O$. In each simple module take
a weight basis of its divided-power form over $\mathcal O$ and
the dual basis of covectors. The corresponding matrix coefficients
give a basis of the local summand. Indeed the divided powers acting
on the two indices of $H_\lambda$ span these coefficient spaces
at $s=1$, so the changes of basis are invertible over $\mathcal O$.
The formulas for the two antipodes preserve the divided-power forms.
Consequently both relative coproducts are regular on these lattices
and specialize to $f(g^{-1}h)$ and $f(hg^{-1})$, respectively.

\begin{theorem}\label{group:relative-quantum-characterization}
For all $a,f\in A_q$,
\begin{equation}\label{group:relative-quantum-fixed}
 \mathcal V(a\otimes1)=1\otimes a,\qquad
 \mathcal V J_q(f)=J_q(f),\qquad
 \mathcal V J_q^{\rm r}(f)=J_q^{\rm r}(f).
\end{equation}
For each $\Lambda$ in Theorem~\ref{group:form-preserved}, the
first identity together with either of the other two characterizes
$\mathcal V$ among unital $\mathbb K$-algebra endomorphisms of
$(A_q\otimes A_q,\star_\Lambda)$.
\end{theorem}
\begin{proof}
The first identity follows from $v_{\rm cr}(x,1)=(1,x)$ and
Theorem~\ref{group:standard-based}. For either action, take an
invariant basis vector from Lemma~\ref{group:relative-quantum-invariants}.
At $s=1$ the Chevalley generators $E_i,F_i$ of that action
still annihilate the vector. Hence its specialization is invariant
under the corresponding simultaneous translations. Such a function depends only on
$g^{-1}h$ or $hg^{-1}$, and $V$ fixes both relative elements.
The specializations of distinct basis elements are linearly
independent. Since $\mathcal V$ permutes the basis, it fixes
the original vector.

For uniqueness let $P,Q$ be two endomorphisms satisfying the
first identity and fixing $J_q(A_q)$ pointwise. Write $t_{ij}$
for the coefficients of a simple module in a weight basis as above.
Fix $j$ and set $z_k=(P-Q)(1\otimes t_{kj})$.
Apply $P-Q$ to $J_q(t_{ij})=\sum_k S_{A_q}(t_{ik})\otimes t_{kj}$.
Using~\eqref{group:q-ordered} and the fact that both maps send
$a\otimes1$ to $1\otimes a$, we obtain
\begin{equation}\label{group:relative-coefficient-system}
 \sum_k c_{ikj}\bigl(1\otimes S_{A_q}(t_{ik})\bigr)
                \star_\Lambda z_k=0\qquad\text{for every }i,
\end{equation}
where the $c_{ikj}$ are the powers of $s$ in~\eqref{group:q-ordered}.
At $s=1$ the coefficient matrix is $(t_{ik}(h^{-1}))_{ik}$,
with inverse $(t_{ik}(h))_{ik}$ over $A\otimes A$.

Neither map need preserve the local form. If some $z_k$ were
nonzero, we could scale the tuple by a common power of $s-1$
so that every entry belonged to the local form and at least one
had nonzero residue. Indeed only finitely many basis elements
occur in the tuple. Reduction of~\eqref{group:relative-coefficient-system}
would then give a nonzero vector in the kernel of the invertible
classical matrix. Thus $z_k=0$ for every $k$.

If the maps fix $J_q^{\rm r}(A_q)$, use instead
$J_q^{\rm r}(t_{ij})=\sum_k(t_{kj}\circ S_U^{-1})\otimes t_{ik}$.
Fix $i$. In equation $j$ the coefficient of
$(P-Q)(1\otimes t_{ik})$ specializes to $t_{kj}(h^{-1})$.
Thus the classical matrix is the transpose of the preceding one.
The same argument proves agreement on all
second-factor coefficients. In either case these span the second
copy of $A_q$, and~\eqref{group:q-ordered} gives $P=Q$.
\end{proof}

\subsection{Fixed vectors and the Peter--Weyl filtration}

\begin{corollary}\label{group:fixed-quantum}
For each nonzero integer $m$, the upper global basis elements
indexed by fixed points of $v_{\rm cr}$ form a basis of the fixed
algebra of $\mathcal V^m$ for $\star_\Lambda$. The local form of
this algebra at $s=1$ specializes to $A\otimes_{A^G}A$, where
$A^G$ is the algebra of regular class functions.
\end{corollary}
\begin{proof}
If a basis element is periodic, its specialization is fixed by a
nonzero power of $V$, hence by $V$ itself
\cite[Theorem~2.7]{ThetaR}. Independence after specialization
then implies that the original basis element is fixed by
$\mathcal V$. Thus every finite orbit is a singleton.
A vector fixed by $\mathcal V^m$ has finite support and constant
coefficients along each $\mathcal V^m$-orbit, so its support
consists of these singletons. The same permutation acts on the
specialized basis, which proves that the fixed algebra specializes
onto the full classical fixed algebra. The two relative coordinates
identify the latter with $A\otimes_{A^G}A$ by the cited theorem.
\end{proof}

Let $B(\mu)$ be the crystal of $V_\mu$ for a dominant weight $\mu$.
We write $P_\mu=B(\mu)\times B(\mu)$
for the \emph{coefficient crystal} of $V_\mu$. It is the crystal of
the Peter--Weyl subquotient of $A_q$ indexed by $\mu$, with the two
regular actions on separate factors~\cite[Section~9.3]{QuantumTensor}.
An upper global basis element of $A_q$ indexed by $y\in P_\mu$
may have components in $C_{\nu,q}$ for $\nu<\mu$.

\begin{lemma}\label{group:pw-transport}
For every dominant weight $\mu$ we have
\[ \mathcal V(A_q\otimes C_{\mu,q})=C_{\mu^*,q}\otimes A_q. \]
If $v_{\rm cr}(x,y)=(y',x')$ and $y\in P_\mu$, then $y'\in P_{\mu^*}$.
\end{lemma}
\begin{proof}
For $a\in A_q$, left multiplication by $1\otimes a$ for
$\star_\Lambda$ preserves each $C_{\nu,q}\otimes A_q$.
Indeed, write a homogeneous pure tensor as an ordered product
using~\eqref{group:q-ordered}. To move $1\otimes a$ past its first
factor, we apply the quasi-$R$-matrix and weight scalars as in
Section~\ref{group:ordered-multiplication}. Each term preserves
the first coefficient space, as does $D_G$.

Take matrix coefficients $t_{ij}$ of $V_\mu$ and fix $j$.
Apply $\mathcal V$ to $J_q(t_{ij})$ as in the proof of
Theorem~\ref{group:relative-quantum-characterization}. For
$z_k=\mathcal V(1\otimes t_{kj})$ we obtain the system
\eqref{group:relative-coefficient-system} with right side
$J_q(t_{ij})\in C_{\mu^*,q}\otimes C_{\mu,q}$.
Projecting onto the sum over $\nu\ne\mu^*$ in the first factor
gives the homogeneous system, whose only solution is zero.
Thus every $z_k$ lies in $C_{\mu^*,q}\otimes A_q$.
Since $\mathcal V(a\otimes1)=1\otimes a$, the ordered product
formula gives the inclusion for all of $A_q\otimes C_{\mu,q}$.
It is an equality for each $\mu$ because $\mathcal V$ is surjective
and the two families of spaces are direct sum decompositions.

Duality preserves the dominance order. Hence $\mathcal V$ carries
the Peter--Weyl filtration in the second factor to that in the
first, sending the step indexed by $\mu$ to the one indexed by
$\mu^*$. Each step and its strict lower part are spanned by
subsets of the upper global basis
\cite[Section~2.1 and Theorem~2.3]{BaoSongPW},
\cite[Section~9.3]{QuantumTensor}. This remains true on tensoring,
since the inclusion and quotient maps of based modules commute
with the tensor bar~\cite[Chapter~27]{LusztigBar}.
Passing to the corresponding subquotients gives the crystal assertion.
\end{proof}

\subsection{Generators of the fixed algebra}

Over $\mathbb K$ write
\[ B_{\rm L}=J_q(A_q),\qquad B_{\rm R}=J_q^{\rm r}(A_q),\qquad B_0=B_{\rm L}\cap B_{\rm R}. \]
By Lemma~\ref{group:relative-quantum-invariants} these spaces consist
of the invariants for the left, right and both diagonal actions,
respectively. They are subalgebras for $\star_\Lambda$. Indeed
each decomposes by total biweight, which determines the rational
exchange degree. On homogeneous vectors the product rule for a
raising operator is a sum of the two Leibniz terms with scalar
factors~\cite[Section~4.1]{QuantumTensor}. Products therefore remain
in the required kernels and have weight zero for the relevant actions.

\begin{theorem}\label{group:fixed-generation}
For each $m\ne0$, multiplication in the indicated order gives
a vector space isomorphism
\[ B_{\rm L}\otimes_{B_0}B_{\rm R} \ \xrightarrow{\ \sim\ }\ (A_q\otimes A_q)^{\mathcal V^m}, \qquad a\otimes b\longmapsto a\star_\Lambda b. \]
The first factor is free as a right $B_0$-module and the second
is free as a left $B_0$-module. The fixed algebra is generated
by the relative matrix coefficients of the fundamental
representations, using both relative coproducts.
\end{theorem}

We filter the second factor by $\ell(\lambda)=\langle\lambda,2\rho^\vee\rangle$, where $2\rho^\vee$ is the sum of the positive coroots. The filtration $F_d A=\bigoplus_{\ell(\lambda)\le d}C_\lambda$ is multiplicative with finite-dimensional steps. Only the Cartan component of a product survives in the associated graded algebra, since $\ell$ is strictly increasing in the dominance order. The following lemma controls cancellation of leading terms after the two relative substitutions.
\begin{lemma}\label{group:strict-relative}
Set $x=g^{-1}h$, $y=hg^{-1}$, and let $\chi_i$ be the
character of $V_{\omega_i}$. Write
$\chi^{\mathbf n}=\prod_i\chi_i^{n_i}$ for $n_i\ge0$.
There are sets $\mathcal H_\lambda\subset C_\lambda$ such that
the products $a\chi^{\mathbf n}$, with $a\in\mathcal H_\lambda$,
form a basis of $A$ adapted to the filtration.
The classical fixed algebra has basis
\begin{equation}\label{group:relative-monomials}
 a(x)\chi^{\mathbf n}(x)b(y),\qquad
 a\in\mathcal H_\lambda,\quad b\in\mathcal H_\mu.
\end{equation}
This basis is adapted to the filtration in $h$, with degrees
$\ell(\lambda+\mu+\sum_i n_i\omega_i)$.
\end{lemma}

\begin{proof}[Proof of Theorem~\ref{group:fixed-generation}]
Filter the second factor by $F_d A_q=\bigoplus_{\ell(\lambda)\le d}C_{\lambda,q}$. For the standard forms this filtration is multiplicative by~\cite[Proposition~8.1]{QuantumTensor}. Indeed, the quasi-$R$-matrix preserves each pair of coefficient spaces, $D_G$ acts by scalars on biweight spaces, and ordinary multiplication respects the filtration by highest weight theory. Changing the compatible form only rescales homogeneous products, since the difference of the forms annihilates the exchange rows.

We compare dimensions in each step before and after specialization. The weights with $\ell(\mu)\le d$ form a finite ideal in the dominance order. Thus the step is spanned by a subset of the tensor product upper global basis. By Corollary~\ref{group:fixed-quantum} its fixed part has the same basis indices in both fibers. These indices lie in the finite union of $P_{\mu^*}\otimes P_\mu$ for $\ell(\mu)\le d$ by Lemma~\ref{group:pw-transport}. For $B_{\rm L},B_{\rm R},B_0$ the dimensions with second factor in $C_{\lambda,q}$ are $(\dim V_\lambda)^2,(\dim V_\lambda)^2,1$ in both fibers. Indeed, the relative coproducts embed $C_{\lambda,q}$ in $C_{\lambda^*,q}\otimes C_{\lambda,q}$, with left inverse given by evaluation at $1$ in the first variable. Schur's lemma gives the intersection line~\cite[Corollary~9.4]{QuantumTensor}.

Lift each $a\in\mathcal H_\lambda$ to an element $\widetilde a\in C_{\lambda,q}$ regular at $s=1$. Write $a_{\rm L}=J_q(\widetilde a)$ and $a_{\rm R}=J_q^{\rm r}(\widetilde a)$. For each $i$ choose a generator $z_i$ of the simultaneous invariant line in $C_{\omega_i^*,q}\otimes C_{\omega_i,q}$. Scale it in local coefficient bases to have nonzero reduction. This reduction spans the classical invariant line, so a constant rescaling makes it $\chi_i(x)=\chi_i(y)$.

Let $z^{\mathbf n}$ be the product of the powers $z_i^{n_i}$ in a fixed order for $\star_\Lambda$. Consider the four families
\[ a_{\rm L}\star_\Lambda z^{\mathbf n}\star_\Lambda b_{\rm R},\qquad a_{\rm L}\star_\Lambda z^{\mathbf n},\qquad z^{\mathbf n}\star_\Lambda b_{\rm R},\qquad z^{\mathbf n}. \]
They lie in the fixed algebra, $B_{\rm L},B_{\rm R},B_0$, respectively, by~\eqref{group:relative-quantum-fixed}. Multiplicativity places each product in the step given by the sum of the degrees of its factors. In each step the products of at most that degree specialize to bases by Lemma~\ref{group:strict-relative}. The dimension equalities therefore make them bases over $\mathbb K$. This gives both freeness assertions and identifies the resulting basis of the balanced tensor product with the first family.

Finally, $V_\lambda$ occurs in the tensor product of fundamental representations prescribed by $\lambda=\sum_i n_i\omega_i$. Thus products of fundamental coefficients of total degree at most $d$ span $F_d A$. Their relative images lift to spanning families in the two quantum subalgebras by the same dimension comparison, proving generation.
\end{proof}

\begin{proof}[Proof of Lemma~\ref{group:strict-relative}]
Write $C=\operatorname{gr}A$ and denote the symbol of $f\in C_\lambda$
by $\bar f$. Since only the Cartan product survives, $C$ is the
Peter--Weyl graded algebra with multidegrees $\lambda$ grouped by
$\ell(\lambda)$. In multidegree $\lambda=\sum_i n_i\omega_i$
the conjugation invariants form a line by Schur's lemma.
The product $\prod_i\bar\chi_i^{n_i}$ spans this line because the
Cartan summand occurs once. Thus $C^G$ is polynomial in the $\bar\chi_i$.

For each simple $G$-module $D$, the multiplicity space
$\Hom_G(D,C)=(C\otimes D^*)^G$ has a homogeneous free basis over
$C^G$ by~\cite[arXiv version, Lemma~3.2.1(4) and Proposition~4.3.5]{XiaoZhu},
since $G$ is simply connected and semisimple and $D^*$ has a good
filtration in characteristic zero. With $\sigma=\Id$ and $\xi=0$,
every dominant weight satisfies $\sigma(\lambda)-\lambda=\xi$.
Choosing a basis of each $D$ in
$C=\bigoplus_D D\otimes\Hom_G(D,C)$ now gives a homogeneous free
basis of $C$ over $C^G$. Lifting this basis in each multidegree
$\lambda$ to a set $\mathcal H_\lambda\subset C_\lambda$ gives
the asserted filtered basis of $A$. Since the $\chi_i$
freely generate $A^G$ by~\cite[Theorem~6.1(b)]{SteinbergRegular},
the identification with $A\otimes_{A^G}A$ in~\cite[Theorem~2.7]{ThetaR}
gives the basis~\eqref{group:relative-monomials}.

It remains to check the degrees in $h$. Let $p_\lambda$ project onto
the highest weight line along the other weight spaces of $V_\lambda$.
View $f\in C_\lambda$ as a linear functional on $\End(V_\lambda)$
and write $\bar f(a_0,b_0)=f(a_0 p_\lambda b_0^{-1})$ for $a_0,b_0\in G$.
These evaluations respect the Cartan product, since
$p_\lambda\otimes p_\mu$ restricts to $p_{\lambda+\mu}$ on the
Cartan summand and vanishes on the other summands.

Restriction to the diagonal is injective in each multidegree.
The operators $a_0 p_\lambda b_0^{-1}$ span $\End(V_\lambda)$
by irreducibility. For generic $a_0,b_0$ write
$a_0^{-1}b_0=b_+b_-^{-1}$ with $b_\pm$ in the opposite Borel
subgroups of the pinning. They stabilize the highest line and
its complementary hyperplane, respectively. For
$c=a_0 b_+=b_0 b_-$ it follows that $c p_\lambda c^{-1}$
is a nonzero multiple of $a_0 p_\lambda b_0^{-1}$, proving injectivity.

The functions $c\mapsto\bar f(c,c)$ for
$f\in\bigcup_\lambda\mathcal H_\lambda$ are linearly independent.
Indeed, $\bar\chi_i(c,c)=\operatorname{tr}(p_{\omega_i})=1$.
In any finite relation, take the coordinatewise maximum of the
weights in the fundamental weight basis. Multiplying each term by
the monomial in the $\bar\chi_i$ that brings it to this multidegree
leaves its restriction unchanged. Injectivity and freeness then force
all coefficients to vanish.

Fix $\eta=\lambda+\mu+\sum_i n_i\omega_i$. For $a\in\mathcal H_\lambda$
and $b\in\mathcal H_\mu$, evaluate the degree-$\eta$ symbol in $h$
of~\eqref{group:relative-monomials} at $(b_0,a_0)$ with $g=b_0a_0^{-1}$.
Since $g^{-1}b_0=a_0$ and $ga_0=b_0$, the result is
$\bar a(a_0,a_0)\bar b(b_0,b_0)$. These products are linearly
independent as $a_0,b_0$ vary freely and $\eta,a,b$ determine
$\mathbf n$. Distinct multidegrees lie in
distinct summands of $C$, even when their $\ell$-degrees agree.
This proves the assertion about the filtration.
\end{proof}

\section{Comparison with the braiding and the crystal commutor}\label{group:comparisons}

The braid relation alone leaves open which basis and multiplication an exchange preserves. We distinguish the group exchange from the usual braiding on a tensor with one constant factor. We then give an obstruction to multiplicativity of the commutor that applies to arbitrary boundary seeds.

\subsection{Comparison with the universal \texorpdfstring{$R$}{R}-matrix}\label{group:universal-r}

After adjoining the necessary fractional powers of $q$, the universal
$R$-matrix of $U_q(\mathfrak g\oplus\mathfrak g)$ followed by the
flip gives the \emph{braiding} on finite-dimensional type-one modules
\cite{LusztigBar,KamnitzerTingley}. Naturality extends it to locally
finite modules by restriction to finite-dimensional submodules.
We compare the two maps on the principal minors $H_\lambda$.

\begin{proposition}\label{group:universal-unit}
For every dominant weight $\lambda$, the upper global basis element
$\mathcal V(1\otimes H_\lambda)$ has tensor rank $(\dim V_\lambda)^2$.
The braiding sends $1\otimes H_\lambda$ to $H_\lambda\otimes1$.
\end{proposition}
\begin{proof}
The nonconstant terms of the quasi-$R$-matrix annihilate
$1\otimes H_\lambda$, so this tensor belongs to the upper global
basis. Its image under $\mathcal V$ does too, by
Theorem~\ref{group:standard-based}. The assertion about the braiding
follows by naturality for the inclusion of the constants.

By Lemma~\ref{group:pw-transport} the image belongs to
$C_{\lambda^*,q}\otimes A_q$, so the rank is
at most $\dim C_{\lambda^*,q}=(\dim V_\lambda)^2$.

For the reverse inequality specialize at $s=1$. Let $u$ be a highest
weight vector and $\xi$ the covector equal to one on $u$ and zero
on the other weight spaces. The specialized function is
\[ H_\lambda(hg^{-1}h)=(\xi h)g^{-1}(hu). \]
Take $h=n_-n_+$ with $n_-$ and $n_+$ in the negative and positive
maximal unipotent subgroups. Then $hu=n_-u$ and $\xi h=\xi n_+$
vary independently and span $V_\lambda$ and $V_\lambda^*$,
respectively, by highest weight theory. Thus the functions of $g$
obtained by varying $h$ span $C_{\lambda^*}$. Specialization cannot
increase tensor rank, since the minors of the coefficient matrix
in the local bases specialize. This gives the claimed equality.
\end{proof}

\paragraph{Why the multiplication matters.}
An endomorphism for the ordinary tensor product multiplication regular at $v=1$ would specialize to a Poisson map for the bracket obtained by dividing the commutator by $q-1$. To test $V$, restrict to the pinned $\mathrm{SL}_2$ of any simple root $i$. Restriction is Poisson and surjective since the root generators form a quantum Hopf subalgebra and the coefficients of $V(\omega_i)$ restrict onto the four defining entries. It commutes with the group substitution defining $V$. For the upper-left, upper-right and lower-left entries $a,b,c$ we have $\{a,b\}=d_i^\circ ab$ and $\{b,c\}=0$. The functions $b(g),a(h)$ Poisson commute, whereas their images satisfy
\[ \{b(h),a(hg^{-1}h)\}\big|_{g=1}=\{b,a^2+bc\}(h)=-2d_i^\circ a(h)^2 b(h). \]
Thus even in rank one the ordinary product cannot give the algebra lift of Theorem~\ref{group:form-preserved}.

\subsection{The crystal commutor}\label{group:commutor-matrix}

On each connected component of a normal finite-type crystal let
$\xi$ denote the \emph{Sch\"utzenberger involution}. It exchanges
the highest and lowest vertices and conjugates $\widetilde e_i$
to $\widetilde f_{i^*}$. The \emph{crystal commutor} of Henriques
and Kamnitzer~\cite{HeK} is
\[ \sigma_{B_1,B_2}(b_1\otimes b_2)= \xi_{B_2\otimes B_1} \bigl(\xi_{B_2}(b_2)\otimes\xi_{B_1}(b_1)\bigr). \]
This natural isomorphism is inverse to the commutor in the opposite
order. It is \emph{strict}, meaning that it preserves all crystal
operators, including their null values. Two strict morphisms that
are isomorphisms onto their images agree on a component as soon as
they agree on its highest vertex, since lowering generates the
component. In particular, agreement follows if both images lie in a
subcrystal where the given highest weight has multiplicity one.

Let $\lambda,\mu$ be dominant weights. Each connected component of
$P_\lambda\otimes P_\mu$ has a highest weight $(\gamma,\delta)$
for the two diagonal actions.
The number of such components is the product of the multiplicities
of $V_\gamma$ and $V_\delta$ in $V_\lambda\otimes V_\mu$
\cite[Corollary~9.4]{QuantumTensor}.

\begin{proposition}
\label{group:commutor-coefficients}
For $x\in P_\lambda$ and $y\in P_\mu$, the first entries of
$v_{\rm cr}(x,y)$ and $\sigma(x,y)$ lie in $P_{\mu^*}$ and $P_\mu$,
respectively. Thus the maps disagree at every vertex if
$\mu\ne\mu^*$. More generally, we have the following comparisons.
\begin{enumerate}
\item The maps agree on $P_\lambda\otimes P_0$. For $\mu\ne0$
they disagree on the Cartan component generated by the tensor of
the two factor highest vertices.
\item On a component with $\gamma=0$ or $\delta=0$ we have
$\mu=\lambda^*$, and $v_{\rm cr}$ fixes the component pointwise.
If $\lambda=\lambda^*$, the maps agree on every such component of
multiplicity one.
\item The component of weight $(0,0)$ exists exactly when
$\mu=\lambda^*$. It is then unique, and the maps agree on it
exactly when $\lambda=\lambda^*$.
\end{enumerate}

\end{proposition}
\begin{proof}
Lemma~\ref{group:pw-transport} gives the assertion for $v_{\rm cr}$.
Naturality of the commutor for the inclusions of the coefficient
crystals gives $\sigma(P_\lambda\otimes P_\mu)=P_\mu\otimes P_\lambda$.
Both maps send $x\otimes1$ to $1\otimes x$.

The simultaneous highest vertex of $P_\lambda$ is represented
by $H_\lambda$, normalized by $H_\lambda(1)=1$
\cite[Section~9.3]{QuantumTensor}. The tensor of the two highest
vectors is a tensor product upper global basis element because
the correction terms in the tensor bar raise the first weight.
The commutor reverses the two highest vertices. By
Theorem~\ref{group:standard-based}, agreement there would give,
after specialization,
\[ H_\lambda(h) H_\mu(hg^{-1}h)=H_\mu(g) H_\lambda(h). \]
Taking $g=1$ and $h=t$ in the maximal torus forces
$\mu(t)^2=1$ for every $t$, hence $\mu=0$.

If $\gamma=0$ or $\delta=0$, the corresponding diagonal action
is trivial on the component. By Schur's lemma this requires
$\mu=\lambda^*$, and the trivial representation occurs once for
that action. Lemma~\ref{group:relative-quantum-invariants} makes
the corresponding upper global basis elements invariant, so
Theorem~\ref{group:relative-quantum-characterization} implies that
$\mathcal V$ fixes them pointwise. If $\lambda=\lambda^*$, then
$\mu=\lambda$ and the commutor preserves $P_\lambda^{\otimes 2}$.
It fixes the highest vertex of each such component of multiplicity
one, hence the whole component. If $\gamma=\delta=0$, Schur's lemma
for the two actions gives a single vertex. The commutor sends it
to the unique one-vertex component of
$P_\mu\otimes P_\lambda$. These vertices coincide exactly when
$\lambda=\mu$, or equivalently $\lambda=\lambda^*$.
\end{proof}

\paragraph{The obstruction for general seeds.}
For the coupled basis we return to the two seeds of Section~\ref{group:upper-global-section} with $J\ne\varnothing$. This includes the group case for nontrivial $G$. No fixed mutation sequence followed by a seed isomorphism induces the commutor on all regular points, and no algebra homomorphism carries every regular theta function to a nonzero multiple of the prescribed one~\cite[Proposition~5.10]{Tensor}.

The same obstruction holds on any compatible coefficient extensions of the two orders. No algebra homomorphism between the corresponding quantum upper cluster algebras takes every element of the global cluster basis to a nonzero multiple of a basis element whose projection is prescribed by the commutor.

To prove this, take a lowest cluster monomial of the second factor whose crystal element $y$ has $\varepsilon_i(y)>0$ for some $i$. We obtain it by maximal lowerings from a selected frozen variable as in~\cite[proof of Proposition~5.10]{Tensor}. The component is nontrivial since this variable has upper length one in its own color. Let $x$ be the point of the first factor's frozen variable at $p_1(i)$, so $\varphi_i(x)=1$ even if $p_1(i)\notin J$. In a paired chart containing the right monomial, use the left variable and the right monomial with zero auxiliary exponents to form based monomials $U,V$, respectively. Since $\varphi_j(y)=0$ for every selected $j$, the shear gives the tuples $(x,1),(1,y),(x,y)$ for $U,V$ and their based product.

The commutor takes the first two tuples to $(1,x),(y,1)$. In a paired chart of the target extension the leading exponent of the product of the two image lifts is the sum of their leading exponents by~\cite[(2.1)]{QuantumTensor}. Every other term subtracts a nontrivial nonnegative combination of mutable exchange rows. Compatibility makes these rows linearly independent. Multiplicativity therefore forces the lift prescribed for the based product to have this same leading exponent on the extension. Projecting it and applying the linear shear gives $(y,x)$. This would force the commutor to send $x\otimes y$ to $y\otimes x$, contradicting strictness since
\[ \varepsilon_i(x\otimes y)=\varepsilon_i(x)+\varepsilon_i(y) =\varepsilon_i(y\otimes x)+1. \]

\section{Spectral parameters and affine coenergy}
\label{quantum:spectral}

For an affine boundary we amalgamate along the finite colors. Quantum factorization gives cluster coordinates for the coproduct of the prescribed affine actions. We vary the two spectral parameters independently and recover local coenergy by reducing the normalized intertwiner on the upper crystal lattice. This reduction gives trace formulas for coenergy sums and affine multiplicities, as well as bounds on the total pole order.

\subsection{The spectral parameter on the crystal lattice}

Let $I=J\sqcup\{0\}$ index the simple roots of an affine
Kac--Moody algebra $\mathfrak g_I$, with $J$ of finite type.
Write $P,Q$ for its weight and root lattices and
$\delta_{\rm aff}=\sum_{i\in I}a_i\alpha_i$ for the null root.
A bar on a weight denotes its projection to the classical weight
lattice $P_{\rm cl}=P/(P\cap\mathbb Q\delta_{\rm aff})$.
Since $\delta_{\rm aff}$ is primitive in $Q$, the image of
$Q$ is $Q_{\rm cl}=Q/\mathbb Z\delta_{\rm aff}$.

Write $U'_v(\mathfrak g_I)$ for the quantum affine algebra without the degree operator. Let $V,W$ be finite-dimensional integrable type-one modules of level zero over $K=\mathbb Q(v)$, with upper crystal bases $(\mathcal L_V,B)$ and $(\mathcal L_W,C)$ at $u=0$, where $u=v^{-1}$. We use the coproduct of Section~\ref{groupR:global}.
For a crystal element, let $\varepsilon_i,\varphi_i$ denote the
numbers of possible raises and lowerings, respectively, in color $i$.
The upper Kashiwara operator $\widetilde e_i$ acts on the left of
$b\otimes c$ when $\varepsilon_i(b)>\varphi_i(c)$, and on the
right otherwise. For $\widetilde f_i$ the inequality is weak
\cite[Section~2]{QuantumTensor}.

The \emph{spectral twist} $V(a)$ multiplies the actions of
$E_0,F_0$ by $a,a^{-1}$, respectively, and leaves the other
generators unchanged. A simultaneous twist preserves all
intertwining equations, so we take the parameters to be $1,Z$,
where $Z$ is an indeterminate. Choose lattice vectors $v_*,w_*$ with crystal residues $b_*,c_*$. A \emph{normalized intertwiner} is an isomorphism of quantum affine modules over $K(Z)$
\[ \check R(Z):V(1)\otimes W(Z)\longrightarrow W(Z)\otimes V(1),\qquad v_*\otimes w_*\longmapsto w_*\otimes v_*. \]
For good modules Kashiwara takes the dominant extremal vectors and constructs the normalized intertwiner and its combinatorial counterpart~\cite[Sections~8--11]{KashiwaraLevelZero}. We use upper crystal bases and the ratio of the second parameter to the first. We assume that a normalized intertwiner is given except where we prove its existence.

Let $\mathcal A=\mathbb Q[u]_{(u)}$. In this section
$\mathcal O$ denotes the localization of $\mathcal A[Z^{\pm1}]$
at the multiplicative set of Laurent polynomials reducing modulo $u$
to nonzero scalar multiples of monomials. Then
$\mathcal O/u\mathcal O=\mathbb Q[Z^{\pm1}]$, and we can specialize
$Z$ to any unit of $\mathcal A$ throughout $\mathcal O$.

\begin{theorem}\label{quantum:spectral-specialization}
Suppose $B\otimes C$ and $C\otimes B$ are connected as affine
crystals. The normalization determines $\check R(Z)$ uniquely.
It identifies the two tensor product lattices over $\mathcal O$.
Its reduction has the form
\begin{equation}\label{quantum:energy-residue}
 [\check R(Z)]\,x=Z^{H(x)}\sigma(x)\qquad (x\in B\otimes C),
\end{equation}
where $\sigma:B\otimes C\to C\otimes B$ is the unique affine
crystal isomorphism sending $b_*\otimes c_*$ to $c_*\otimes b_*$.
The \emph{local coenergy} $H$ vanishes at $b_*\otimes c_*$.
For a defined raise $\widetilde e_i x$, let $\ell_i(x)=L$ or
$R$ according as it acts on the left or the right. Then
\[ H(\widetilde e_i x)-H(x)=\delta_{i0}\bigl(\mathbf1_{\ell_i(\sigma(x))=L}-\mathbf1_{\ell_i(x)=R}\bigr). \]

If a simple summand in the restriction of $V\otimes W$ to $J$ has multiplicity one, then $V(1)\otimes W(Z)$ is absolutely simple over $K(Z)$ and remains absolutely simple at $Z=a$ for every $a\in\mathcal A^\times$. In this case both $\check R(Z)$ and its inverse are regular at zero and infinity.

If $v_*,w_*$ are weight vectors and their total weight has multiplicity one in $V\otimes W$, the normalized intertwiner exists.
\end{theorem}

\begin{proof}
\emph{Reduction on the lattice.} Fix a color $i$. On each $i$-string in the twisted factor,
rescale the vector $j$ steps below the highest vector by
$Z^{-j\delta_{i0}}$. This conjugates the ordinary rank-one action
to the twisted action. The projections onto the individual string
positions preserve the upper lattice~\cite[Section~2]{QuantumTensor},
so the rescaling preserves its Laurent extension. Applying the same
conjugation to the twisted factor of a tensor product shows that
the upper Kashiwara operators preserve the tensor lattice over
$\mathcal A[Z^{\pm1}]$. On reduction, a raise contributes $Z$
when $i=0$ and it acts on the twisted factor, and $1$ otherwise.
The reverse arrow contributes the reciprocal.

For each $x\in B\otimes C$, choose a path of crystal arrows,
in either direction, from $b_*\otimes c_*$ to $x$. Apply the
corresponding sequence of upper Kashiwara operators to
$v_*\otimes w_*$. The resulting vectors reduce to the distinct
basis elements $x$ times powers of $Z$. Their determinant is
therefore a unit of $\mathcal O$, so they form a basis over
$\mathcal O$. On each $i$-string the affine intertwiner $\check R(Z)$
commutes with the Kashiwara operators. It therefore sends each basis
vector to the result of applying the same operators to $w_*\otimes v_*$.
These images lie in the lattice of $W(Z)\otimes V(1)$ over $\mathcal O$.
Applying the same argument to $\check R(Z)^{-1}$ shows that the images
form a basis of this lattice.

Modulo $u$, each image is an element of $C\otimes B$ times a power
of $Z$. Since these reductions form a basis, the crystal elements
define a bijection $\sigma:B\otimes C\to C\otimes B$.
This proves~\eqref{quantum:energy-residue}. Intertwining the
Kashiwara operators shows that $\sigma$ preserves the arrows and
their null values. Comparing the two exponents along a raising arrow
gives the stated increment. Connectedness and the normalization give
uniqueness of both $\sigma$ and $H$.

\emph{Absolute simplicity.}
Suppose $B\otimes C$ is connected and at least one simple
finite-type summand of $V\otimes W$ has multiplicity one.
Then $V(1)\otimes W(Z)$ is absolutely simple over $\mathbb Q(v,Z)$,
and so is $V(1)\otimes W(a)$ over $\mathbb Q(v)$ for every
$a\in\mathcal A^\times$. This argument does not require an intertwiner.
Akasaka and Kashiwara prove irreducibility for a connected crystal with a weight of multiplicity one~\cite[Proposition~1.11]{AK}. See also~\cite[Proposition~4.12]{KashiwaraLevelZero} for simple crystals.

Indeed, let $x_0$ be the unique $J$-highest crystal element
of the corresponding weight $\lambda$. Let $P_\lambda$ project
onto the finite-type weight space of weight $\lambda$. The operator
\[ P_\lambda\prod_{i\in J}(1-\widetilde f_i\widetilde e_i) \]
with the factors in any fixed order reduces to the projection onto
$x_0$. Each factor on reduction kills exactly those crystal elements
that admit a raise in its color and fixes the rest. For any $x,y$
choose paths from $x$ to $x_0$ and from $x_0$ to $y$. Insert the
operator above between the corresponding products of Kashiwara operators.
Since each crystal operator is a partial bijection, the composite reduces
to the matrix unit sending $x$ to $y$, times a power of $Z$.
These operators form a basis of the endomorphism space, since their
determinant in lattice coordinates reduces to a unit in
$\mathbb Q[Z^{\pm1}]$. The same holds at $Z=a$.
Every quantum affine submodule, even after extension of scalars,
is stable under the weight projections and the Kashiwara operators
by the rank-one string decomposition. It is therefore stable under
all linear endomorphisms.

\emph{The formal intertwiner.}
Use the pairing on level-zero weights modulo the null root with $(\alpha_i,\mu)=d_i\langle h_i,\mu\rangle$, where $h_i$ is the simple coroot. Let $\lambda=\wt(b_*)$, $\kappa=\wt(c_*)$. For weight vectors define the weighted flip
\[ \mathcal D(x_\mu\otimes y_\nu)=v^{(\lambda,\kappa)-(\mu,\nu)}y_\nu\otimes x_\mu. \]
The exponent is integral. Indeed, connectedness gives $\lambda-\mu,\kappa-\nu\in Q_{\rm cl}$ by following the changes in each factor along a crystal path.

We use the universal $R$-matrix in the convention of~\cite[(7.1)--(7.6)]{KashiwaraLevelZero}. Write $\Xi=\sum_{\beta\in Q_+}\Xi_\beta$ for the intertwiner from the coproduct to its bar conjugate, where $Q_+$ is the nonnegative span of the simple roots, $\Xi_0=1$ and $\Xi_\beta$ has degrees $(\beta,-\beta)$ in the positive and negative halves. On $V(1)\otimes W(Z)$ the term $\Xi_\beta$ acquires the factor $Z^{-\beta_0}$, where $\beta_0$ is the coefficient of $\alpha_0$. For fixed $\beta_0$ only finitely many terms act nontrivially. The weight sets are finite, and $\beta$ is determined by its image in $Q_{\rm cl}$ and $\beta_0$, since $a_0>0$. Thus the universal formula gives the formal intertwiner
\[ \mathcal R_\infty(Z)=\mathcal D\sum_{\beta\in Q_+}Z^{-\beta_0}\Xi_\beta, \]
where the operators in the sum act on the untwisted factors. The constant term of the sum is unitriangular in the first factor's $J$-weight, so $\mathcal R_\infty$ is invertible over $K[[Z^{-1}]]$.

When a simple $J$-summand occurs once, absolute simplicity makes $\mathcal R_\infty$ a scalar multiple of $\check R$ over $K((Z^{-1}))$. This scalar is a unit at infinity, since $\check R$ takes the fixed nonzero tensor to its reversal and $\mathcal R_\infty$ has invertible constant term. This proves regularity of $\check R$ and its inverse at infinity. Interchanging the factors and replacing $Z$ by $Z^{-1}$ proves regularity at zero.

Finally, suppose the normalizing tensor spans its weight space. The formal intertwiner sends it to a unit multiple of its reversal. Dividing by that unit solves the normalized intertwining equations over $K((Z^{-1}))$. These are finitely many linear equations over $K(Z)$, so they have a solution over $K(Z)$ by row reduction. The path basis constructed above uses only connectedness of the source. Hence the solution is unique even over the larger field and agrees there with the invertible formal solution. This proves existence. A weight of multiplicity one also forces a simple $J$-summand of multiplicity one, since at level zero the $J$-weight determines the full classical weight.
\end{proof}

\paragraph{Connected tensor crystals and reducibility.}
Let $U$ be the two-dimensional fundamental module of type $A_1^{(1)}$ with basis $a_1,a_2$, where $F_1a_1=E_0a_1=a_2$ and $E_1a_2=F_0a_2=a_1$. Let $P$ interchange the basis vectors $e_0,e_1$ of $K^2$. On $V=U\otimes K^2$ keep two copies of the finite-color and Cartan actions and take $E_0\otimes P,F_0\otimes P$ in color zero. Diagonalizing $P$ gives $V\simeq U(1)\oplus U(-1)$. The $\mathcal A$-span of the four basis vectors has a crystal basis $(j,r)$ given by the residues of $a_j\otimes e_r$. All nontrivial strings have length one, and only color zero changes $r$.

Take $W=U$. In both tensor orders, forgetting $r$ gives the lowering cycle
\[ 11\xrightarrow{1}12\xrightarrow{1}22\xrightarrow{0}21\xrightarrow{0}11, \]
where $ij$ records the two letters in their current order. Exactly one zero arrow acts in each position. A circuit therefore switches $r$, so both tensor crystals are connected eight-cycles. Yet $V\otimes W(Z)$ is reducible over $K(Z)$ and at every nonzero specialization. The normalized intertwiner exists for $v_*=a_1\otimes e_0$ and $w_*=a_1$. On the two eigenspaces take the fundamental intertwiners of Example~\ref{specialization:two-letters} at ratios $Z$ and $-Z$. Both fix $11$ in positional coordinates. For either value of $r$ the same paths are defined, so these paths cannot isolate a matrix unit.

\subsection{The affine intertwiner in cluster coordinates}

Let $\Sigma_1,\Sigma_2$ satisfy the hypotheses of~\cite[Section~1]{QuantumTensor} for $J$ in both orders. Choose finite-dimensional summands $V\subset Q_1$, $W\subset Q_2$ spanned by upper global basis elements, with crystals $B,C$, respectively. Assume their affine actions and crystal bases extend those for $J$.
Restrict $T_{12},T_{21}$ to the inverse images of $V\otimes W,W\otimes V$ and $\Phi_{12},\Phi_{21}$ to those of $B\otimes C,C\otimes B$, respectively. We transport the twisted affine actions to the partial amalgamations as in~\cite[Proposition~10.1]{QuantumTensor}. For example, with $a\odot b=T_{12}^{-1}(a\otimes b)$, we have
\[ \widehat E_0(a\odot b)=E_0 a\odot K_0^{-1} b+Z\,a\odot E_0 b. \]

\begin{corollary}\label{quantum:cluster-residue}
Suppose the intertwiner identifies the upper lattices over $\mathcal O$ and reduces as in~\eqref{quantum:energy-residue}. Then
the normalized intertwiner in cluster coordinates is
$\mathscr R_{12}(Z)=T_{21}^{-1}\check R(Z)T_{12}$.
For $x=\Phi_{12}(\delta)\in B\otimes C$ we have
\[ \mathscr R_{12}(Z)L^{12}_\delta\equiv Z^{H(x)} L^{21}_{\Phi_{21}^{-1}\sigma(x)}\pmod{u}. \]
The congruence is in the upper crystal lattice extended to
$\mathcal O$.
\end{corollary}

\begin{proof}
The factorizations identify the upper lattices and reduce to
$\Phi_{12},\Phi_{21}$ by~\cite[Theorems~3.4 and~4.1]{QuantumTensor}.
We check that the image of a lift with leading tensor in $V\otimes W$
belongs to this subspace. Both factor bars preserve the chosen
summands, and the quasi-$R$-matrix acts through the finite colors,
so the tensor product bar preserves $V\otimes W$. If the expansion
of this image contained a term outside this subspace, choose one of
maximal weight in the right factor. Its coefficient would be
bar-invariant, since every correction term in the tensor product bar
strictly lowers that weight. But the coefficient belongs to
$u\mathbb Z[u]$ by~\cite[Corollary~7.2]{QuantumTensor}, so it must
vanish. The lifts now form a basis by triangularity. The same holds
in the other order, and~\eqref{quantum:energy-residue} gives the
congruence.
\end{proof}

\subsubsection*{Comparison with the full affine amalgamation}

Assume now that all frozen vertices of both seeds are indexed by the same connected affine diagram $I$, with matching symmetrizers and exact partners. Each factor admits reddening. By~\cite[Theorems~2.3 and~6.2]{Tensor} both full gluings admit reddening. Write $X,Y$ for the boundary crystals of the factors and $\Phi^{\rm full}_{12},\Phi^{\rm full}_{21}$ for the two tropical factorizations. Assume that $B\subset X$ and $C\subset Y$ are strict affine subcrystals, so all arrows and string lengths agree, including the null values of the operators.

The \emph{unit-normalized exchange} $\mathscr U_{XY}$ of~\cite[Theorem~3.11]{ThetaR} is the unique direct cluster isomorphism between the full gluings whose map in tensor coordinates
\[ U_{XY}=\Phi^{\rm full}_{21}\mathscr U_{XY}^{\rm trop}(\Phi^{\rm full}_{12})^{-1} \]
sends $(x,1)$ to $(1,x)$ and $(1,y)$ to $(y,1)$. It preserves colors. Here $1$ denotes the point of the constant function, which need not belong to the chosen subcrystal.

Write $\widehat{\mathscr U}_{XY}$ for the based lift to the full affine modules, where the superscripts $12,21$ on the lifts now refer to gluing along $I$. It is the $U_v'(\mathfrak g_I)$-isomorphism
\[ Q(\Sigma_{12}^I)\longrightarrow Q(\Sigma_{21}^I),\qquad L_\delta^{12}\longmapsto L_{\mathscr U_{XY}^{\rm trop}\delta}^{21}. \]
Indeed, the first formula of Proposition~\ref{groupR:based-exchange} uses only matching boundary data and integrability in each color, so its proof applies to the full modules of~\cite[\S10.1]{QuantumTensor}. Each adjacent exchange in a longer gluing lifts in the same way~\cite[Lemma~1.7]{ThetaR}. The lifts satisfy the symmetric group relations, and exchanging two groups agrees with crossing their factors successively. Both assertions follow on the bases of lifts from~\cite[Corollary~3.12]{ThetaR}.

An \emph{invariant exchange grading} is an exchange grading that vanishes on every raising shift. Equivalently, it is constant along the crystal arrows. For the converse use the arrow from each frozen variable to its boundary monomial in a sink chart. For nonzero finite-dimensional homogeneous components $V,W$ of the boundary modules, write $m_{12},m_{21}$ for the multiplication maps to the two full gluings of~\cite[Theorem~10.5]{QuantumTensor}. The full and partial bases can differ even after restriction to $J$~\cite[Proposition~10.7]{QuantumTensor}.

Use the symmetric paired charts of~\cite[Theorem~1.1]{ThetaR} and set $k=p_2^{-1}(0)$. Let $F_k^\vee$ be the terminal principal $F$-polynomial at the joining vertex $s_k$ in the Langlands dual pattern after normalizing the terminal indexing to have $c$-matrix $-\Id$, before exchanging the two inner vertex sets. Write $z(x,y)$ for the mutable part of $(\Phi_{12}^{\rm full})^{-1}(x,y)$ in the initial chart. Define
\[ D_k(x,y)=\max_{e\in\operatorname{supp} F_k^\vee}\langle e,z(x,y)\rangle,\qquad h_{XY}(x,y)=D_k(x,1)-D_k(x,y). \]

For the full boundary modules, we call an element \emph{dominant extremal} if its finite weight is dominant and every affine Weyl translate lies at an end of each simple string. We use the finite chamber of the loop realization in~\cite[\S6.2]{Tensor}, independently of the spectral mark $0$. In the finite-dimensional homogeneous pieces under consideration, each connected crystal component has a unique dominant extremal element~\cite[\S10.2]{QuantumTensor}. A tensor is dominant extremal precisely when each entry is~\cite[Lemma~1.6]{AK}.

\begin{theorem}\label{quantum:full-comparison}
Let $V,W$ be finite-dimensional homogeneous components for invariant exchange gradings, with their boundary actions. There is a unique rational affine intertwiner
\[ \check R(Z):V(1)\otimes W(Z)\longrightarrow W(Z)\otimes V(1) \]
sending $L_x\otimes L_y$ to $L_y\otimes L_x$ for one chosen dominant extremal pair in each connected component of $B\otimes C$. It reverses every such pair and every tensor $L_x\otimes L_y$ whose total weight has multiplicity one. Both $\check R(Z)$ and its inverse are regular at zero and infinity. At equal parameters we have
\begin{equation}\label{quantum:equal-full}
 \check R(1)=m_{21}^{-1}\widehat{\mathscr U}_{XY}m_{12}.
\end{equation}
It identifies the upper crystal lattices over $\mathcal O$, with
\[ [\check R(Z)](x,y)=Z^{h_{XY}(x,y)}U_{XY}(x,y),\qquad 0\le h_{XY}(x,y)\le D_k(x,1). \]
\end{theorem}
\begin{proof}
The exchange preserves the grade of the $X$-entry and its inverse preserves the grade of the $Y$-entry by~\cite[Corollaries~3.12 and~3.17]{ThetaR}. It therefore maps $B\otimes C$ onto $C\otimes B$. In each full gluing we index the images of the global cluster basis by these pairs using the tropical factorization.

\emph{The auxiliary coefficient.}
On an integral compatible extension adjoin one invertible variable $\zeta$ with column $-\mathbf e_{s_k}$ on the mutable rows of the initial paired chart. Give it the symmetrizer of $s_k$ and extend the compatible form by zero, so $\zeta$ is central. Mutate along the exchange word and identify the terminal chart with a paired chart of the reversed gluing. The auxiliary row starts at $\mathbf e_{s_k}$ on mutable columns and ends at $-\mathbf e_{s'_0}$, where $s'_0$ is the reversed joining vertex of color $0$. Thus the reversed column is $+\mathbf e_{s'_0}$. Each of these columns stays fixed under inner mutations in its own order.

By~\cite[Theorem~3.15 and its proof]{ThetaR}, $D_k(x,y)$ is the change of the $\zeta$-coordinate of a lifted degree under the word. Moreover $\ell(x)=D_k(x,1)$ is an exchange grading of $X$ and
\[ D_k(1,y)=0,\qquad \partial_i\ell=\delta_{i0}-\delta_{ik}, \]
where $\partial_i$ evaluates a grading on the raising shift in color $i$. For a dominant extremal pair, the pointed product of the lifts of $(x,1)$ and $(1,y)$ is a single global cluster basis element before auxiliary projection by~\cite[Theorem~10.5]{QuantumTensor}. Its pointed degree is the sum of their degrees in both charts. Since the exchange reverses the two single entries, the reversed shear gives $U_{XY}(x,y)=(y,x)$. Comparing auxiliary coordinates gives $D_k(x,y)=\ell(x)$. The same argument applies at every weight of multiplicity one.

\emph{The two multiplication maps.}
Set $t=Z^{-1}$. In each order impose the linear relations $T_a L=t^{a_\zeta}L$, where $T_a$ is normalized translation by an auxiliary exponent $a$. This gives a quotient of modules since translations commute with the boundary operators. We multiply before projection. Each quotient has a basis represented by the lifts of marked coordinate zero in its own paired chart. The extended exchange transports the auxiliary variables and the compatible form, giving an affine isomorphism $\widehat{\mathscr U}_t$ between the quotients. It sends the representative of $(x,y)$ to $t^{D_k(x,y)}$ times that of $U_{XY}(x,y)$.

Use the pointed multiplication of~\cite[(10.3)]{QuantumTensor} with the individual lifts of marked coordinate zero, projecting to these quotients. Denote the resulting matrices by $A_{12}(t)$ and $A_{21}(Z)$. The choice of unmarked coordinates is immaterial by the translation calculation there. Write $V_i(t)$ for the twist at $i$. By~\cite[Lemma~11.1]{QuantumTensor}, the columns $-\mathbf e_{s_k}$ and $+\mathbf e_{s'_0}$ make the two maps intertwine the affine actions on
\[ V_k(t)\otimes W,\qquad W\otimes V_0(t), \]
respectively, with those on their corresponding quotients.

\emph{Normalization.}
The entries are Laurent polynomials. At $Z=1$ the maps specialize to the isomorphisms $m_{12},m_{21}$. Define $G_Z:V_0(t)\to V_k(t)$ by $G_ZL_x=Z^{\ell(x)}L_x$. The formula for $\partial_i\ell$ gives equivariance. Twisting both sides simultaneously by $Z$ at $0$ gives
\begin{equation}\label{quantum:marked-product}
 \check R(Z)=A_{21}(Z)^{-1}\widehat{\mathscr U}_t A_{12}(t)(G_Z\otimes1).
\end{equation}
For a dominant extremal pair or a pair whose total weight has multiplicity one, both pointed products are single lifts of marked coordinate zero. The scalar is $Z^{\ell(x)-D_k(x,y)}=1$. Specialization gives~\eqref{quantum:equal-full}.

Choose paths as in Theorem~\ref{quantum:spectral-specialization}, starting at one dominant extremal tensor in each component. Their reductions again form a basis up to Laurent monomials. The same holds in the opposite order since $U_{XY}$ is strict and reverses each starting pair. This proves uniqueness and the lattice assertion. The increments of $h_{XY}$ are those of~\eqref{quantum:energy-residue} by~\cite[Theorem~3.15]{ThetaR}, since the left indicators in the two orders are complementary to the respective right indicators. Both exponents vanish at every starting pair. This proves the reduction formula, and the bounds follow from~\cite[Corollary~3.16]{ThetaR}.

\emph{Regularity at the two ends.}
In the reversed paired chart, a displacement $n$ from the leading degree has marked exponent $-n_{s'_0}$ and contributes $Z^{n_{s'_0}}$. The same holds in the expansion in the global cluster basis by triangularity. In the forward chart the corresponding exponent is $n_{s_k}$, contributing $t^{n_{s_k}}$. Hence $A_{21}(Z)$ and $A_{12}(t)$ are polynomial in their respective arguments over $\mathbb Z[v^{\pm1}]$. At zero a surviving term has right weight decreased by $\sum_{i\ne0}n_{s'_i}\bar\alpha_i$, by~\cite[Proposition~2.9]{Tensor}. These remaining roots are independent modulo the null root.

Consider the terms with zero displacement on every joining row. In either order write $p,q$ for the two leading degrees in the order of multiplication, $E$ for the mutable rows and $\Lambda$ for the form in that chart. By~\cite[Proposition~2.5]{QuantumTensor}, the displacements $r,s$ of the two lifts in these terms are supported on the left and right inner vertices, respectively. Compatibility gives
\[ \Lambda(rE,q)=\Lambda(p,sE)=\Lambda(rE,sE)=0, \]
since each leading degree vanishes on the opposite inner vertices and there are no arrows between the two inner sets. Thus the normalized product on these terms agrees with the inverse shear of the tensor product, which is the same part of the leading lift by that proposition. Triangularity on the extension excludes any other basis element with zero joining displacement. The displacement coefficients are independent of the extension by the proof of~\cite[Theorem~10.5]{QuantumTensor}. Hence $A_{21}(0)$ is unitriangular in right weight order. The argument for $A_{12}(0)$ deletes color $k$ instead, using $a_k>0$.

Let $N(Z)=\widehat{\mathscr U}_t A_{12}(t)(G_Z\otimes1)$. Write $p,q$ for the paired degrees of the lifts over $(x,1),(1,y)$ and $p',q'$ for their transported degrees in that order. Use $\Lambda,\Lambda'$ for the two chart forms. In reverse we can use the transported lifts after resetting the marked coordinate of the first from $\ell(x)$ to zero. This variable is central, and the factor $Z^{\ell(x)}$ cancels the translation $t^{\ell(x)}$. The bar reverses products and fixes each global cluster basis element. Conjugating $v$ and fixing $Z$, we obtain the column identity
\[ N(Z)_{(x,y)}=v^{\Lambda'(p',q')-\Lambda(p,q)}\overline{A_{21}(Z)_{(y,x)}}. \]
Indeed, the normalization in the reversed product is $v^{-\Lambda'(q',p')}$ before applying the bar. Thus $N(Z)$ is also polynomial and invertible at zero. Equation~\eqref{quantum:marked-product} gives regularity of both $\check R$ and its inverse there. The reversed construction at $Z^{-1}$ gives the inverse after a common twist, by uniqueness on dominant extremal tensors. This proves regularity at infinity.
\end{proof}

\paragraph{The determinant in each weight.}
Order the bases on both sides of each multiplication by the same list of pairs, using their leading lifts on the gluing side. For a weight $\mu$ write
\[ D_\mu(v,Z)=\det A_{21}(Z)_\mu,\qquad S_\mu=\sum_{\wt x+\wt y=\mu}h_{XY}(x,y). \]
Here we normalize denominators at $Z=0$.

\begin{theorem}\label{quantum:determinant}
Under the hypotheses of Theorem~\ref{quantum:full-comparison}, the reduced denominator of $\det\check R(Z)_\mu$ is $D_\mu(v,Z)$. It belongs to $1+uZ\mathbb Z[u,Z]$, has degree $S_\mu$ and has a signed Laurent monomial in $v$ as leading coefficient. In particular its degree is unchanged at $v=1$. At each pole of the weight block its inverse is regular, and the order of $D_\mu$ is the sum of the pole orders of the local elementary divisors.
\end{theorem}

\begin{proof}
Write $P=\det N(Z)_\mu$ and $Q=D_\mu(v,Z)$ in the notation of the preceding proof. In~\eqref{quantum:marked-product} the marked exchange permutes the rows of $A_{12}(t)$ and multiplies the row indexed by $(x,y)$ by $Z^{-D_k(x,y)}$. The map $G_Z\otimes1$ multiplies the column indexed by $(x,y)$ by $Z^{\ell(x)}$. Since $\ell(x)-D_k(x,y)=h_{XY}(x,y)$, the determinant formula and the bar identity for the columns give
\[ P=\pm Z^{S_\mu}\det A_{12}(Z^{-1})_\mu =\pm v^{m_\mu}Q(v^{-1},Z). \]
Here the signs come from permutations, $m_\mu$ is the sum of the integral normalization exponents, and the bar fixes $Z$. The second expression makes $P$ polynomial. Unitriangularity at zero gives $Q(v,0)=1$ and shows that the first expression has degree $S_\mu$ with leading coefficient $\pm1$. The second now gives the degree and leading coefficient of $Q$.

We prove that $\det\check R_\mu=P/Q$ is in lowest terms. For a polynomial let its Gauss valuation be the minimum $u$-adic valuation of its coefficients. This valuation is additive on products. The localization $\mathcal O$ embeds in its valuation ring, since every inverted Laurent polynomial has nonzero monomial reduction. Taking the determinant of the crystal reduction gives
\[ \operatorname{val}(P)=\operatorname{val}(Q)=\beta,\qquad \widetilde P=\pm Z^{S_\mu}\widetilde Q, \]
where the tildes denote reduction of $u^{-\beta}P,u^{-\beta}Q$ modulo $u$. Both reductions are nonzero. The degree bound on $P$ forces $\widetilde Q$ to be constant and $\widetilde P$ to have full degree. Since $Q(v,0)=1$, we get $\beta=0$ and $\widetilde Q=1$.

If $F\in\mathbb Q(v)[Z]$ divides both polynomials, scale each factor in the factorizations of $P,Q$ separately to Gauss valuation zero. The reduction of the scaled $F$ divides $1$. It also retains its degree, since the degrees of the factors of $P$ add both before and after reduction and none can increase. Thus $F$ is constant. In particular $Q$ is the reduced denominator and
\[ Q\in 1+uZ\mathbb Z[u,Z],\qquad P\bmod u=\pm Z^{S_\mu}. \]
At a root of $Q$ the matrix $N_\mu$ is invertible over the local ring. Hence $\check R_\mu^{-1}=N_\mu^{-1}A_{21,\mu}$ is regular there. All local Smith exponents of $\check R_\mu$ there are nonpositive, so the order of $Q$ is the sum of their negatives.
\end{proof}

In any valued algebraic closure the roots of $Q$ have strictly negative $u$-adic valuation and those of $P$ strictly positive valuation. Indeed, $Q$ has residue one, and $P$ has unit leading coefficient with all lower coefficients divisible by $u$.

The denominator of the determinant can be larger than the least common denominator of the entries. Write $h_1\le\cdots\le h_\ell$ for the coenergies at weight $\mu$ and $d_j$ for the common denominator of least degree, normalized at zero, of the entries of the $j$th exterior power of this weight block. Then
\[ \sum_{a=\ell-j+1}^\ell h_a\ \le\ \deg d_j\ \le\ S_\mu,\qquad d_j\mid D_\mu . \]
The Smith form gives divisibility, since a sum of any $j$ pole orders is at most their total. Every divisor of $Q$ normalized at zero also reduces to one by the Gauss argument. In $d_j\bigwedge^j\check R_\mu$ take the entry indexed by the $j$ largest coenergies and their images under $U_{XY}$. It reduces to a signed monomial of degree $\sum_{a=\ell-j+1}^\ell h_a$. Regularity of $\check R$ at infinity bounds this degree by $\deg d_j$.

\emph{Powers of the spectral parameter.}
For $A=X,Y$ let $e_A$ be the order of the image of $\delta_{\rm aff}$ in the integral exchange grading of the corresponding seed, as in~\cite[\S11.1]{QuantumTensor}. Set $b=a_0\operatorname{lcm}(e_X,e_Y)$. Then
\[ D_\mu(v,Z)\in\mathbb Z[u,Z^b],\qquad d_j\in K[Z^b],\qquad b\mid S_\mu . \]
Indeed, after extending scalars choose $\zeta_A^{a_0 e_A}=1$ and let $T_A$ be the diagonal isomorphism of~\cite[\S11.1]{QuantumTensor} for the twist at $0$. With $\eta=\zeta_Y/\zeta_X$, a common twist and uniqueness in Theorem~\ref{quantum:full-comparison} give
\[ \check R(\eta Z)(T_X\otimes T_Y)=(T_Y\otimes T_X)\check R(Z). \]
Both sides reverse each dominant extremal tensor with the same scalar. No connectedness assumption is needed. The two diagonal maps have equal determinants in weight $\mu$. On each exterior power, the matrices at $\eta Z$ and $Z$ differ by constant invertible factors on the left and right. Thus the reduced determinant denominator and all the $d_j$ are invariant under $Z\mapsto\eta Z$, since their constant terms are one. The ratios $\eta$ run through all $b$th roots of unity. The degree formula now gives the divisibility.

\emph{Classical specialization.}

Suppose the factor crystals are connected and take $0$ to be the node of loop degree one in~\cite[\S6.2]{Tensor}. Let $V_{\rm cl},W_{\rm cl}$ be the classical fibers. Let $r$ be the order of the diagram automorphism in the loop realization. By~\cite[Corollary~11.3]{QuantumTensor}, the roots of $D_\mu(1,Z)$, taken over all weights, are precisely the $z$ such that
\[ \operatorname{Supp} W_{\rm cl}\cap z^{-r}\operatorname{Supp} V_{\rm cl}\ne\varnothing . \]
For each weight we therefore have
\[ S_\mu=\sum_{z\in\mathbb C^\times}\operatorname{ord}_{Z=z} D_\mu(1,Z) =\sum_{z\in\mathbb C^\times}\operatorname{length}_{\mathcal O_z}(T_z/C_z)_\mu . \]
Here $T_z$ is the tensor of the loop duals of $W_{\rm cl},V_{\rm cl}(Z^{-1})$ in the convention of~\cite[\S11]{QuantumTensor} over the local ring at $z$, and $C_z$ is generated by the tensor of their top functionals. Specializing the bar identity makes $N$ equal to the reversed multiplication after the flip. Thus the quotient $P/Q$ specializes to a constant even when $D_\mu(1,Z)$ has positive degree.

\paragraph{Composition length and absolute simplicity.}
Take a finite list of nonzero finite-dimensional homogeneous boundary modules as in Theorem~\ref{quantum:full-comparison}. For independent twists or twists by units of $\mathcal A$, the composition length of their tensor product over an algebraic closure is at most the number of connected components of its crystal before twisting. Indeed, each crystal component is simple by~\cite[Corollary~10.6]{QuantumTensor}. With independent twists $z_j$, extend the tensor lattice over $\mathbb Q(z_1,\ldots,z_m)[u]_{(u)}$. With unit twists use $\mathcal A$. The rank-one conjugations in the proof of Theorem~\ref{quantum:spectral-specialization} multiply each nonzero arrow on reduction by a unit. On the span of each component, paths through the unique dominant extremal vertex, with projection onto its weight between the paths, therefore give all matrix units up to nonzero scalars. As in~\cite[Proposition~10.5]{FeiLiu}, any finite chain of submodules descends to a finite extension. Intersecting with the lattice over a discrete valuation ring above $u=0$ and reducing preserves strict inclusions by saturation. The reduced chain is stable under the arrows and weight projections, so its length is bounded by the number of component spans. In particular, connected factor crystals imply absolute simplicity.

\paragraph{Other normalizations.}
For strict subcrystals as above, suppose instead that the intertwiner of Theorem~\ref{quantum:spectral-specialization} is given and $U_{XY}(b_*,c_*)=(c_*,b_*)$. Strictness and connectedness identify the crystal maps. Comparing increments gives
\[ \sigma=U_{XY}|_{B\otimes C},\qquad H(x,y)=h_{XY}(x,y)-h_{XY}(b_*,c_*). \]
For homogeneous boundary modules with connected tensor crystal, if the weight of $(b_*,c_*)$ occurs once, this intertwiner agrees with the canonical one even when $v_*,w_*$ are not weight vectors. Projection to that weight line gives the same nonzero coefficient in both orders, the product of the individual coordinates. Uniqueness on $L_{b_*}\otimes L_{c_*}$ gives the assertion.
\paragraph{Computation by projectives.}
Suppose the mutable matrix in this chart has a nondegenerate Jacobi-finite realization by a quiver with potential over $\mathbb C$. This is automatic when both factor seeds are skew-symmetric. Every frozen vertex has an exact partner, so we may choose the nondegenerate potentials of~\cite[Theorem~3.4]{QPAmalgamation} in the paired charts and delete the surviving frozen vertices. Let $\mathcal J$ be the mutable Jacobian algebra and $P=e_{s_k}\mathcal J$ its right projective at $s_k$. For $z=z(x,y)$ we have
\[ D_k(x,y)=\max_{P\twoheadrightarrow Q}\langle\dim Q,z\rangle =\langle\dim P,z\rangle-\min_{U\subseteq P}\langle\dim U,z\rangle, \]
where $\dim$ denotes the dimension vector. Indeed the skew-symmetric mutable pattern is self-dual, and $F_k^\vee$ is the quotient $F$-polynomial of $P$ by~\cite[Theorem~3.9]{ThetaR}. Its coefficients are Euler characteristics of quotient Grassmannians. To see that a maximizing dimension occurs in the support, perturb $z$ slightly so that a unique submodule dimension minimizes the perturbed functional and still minimizes the original one. This is possible since the set of dimensions is finite. The sum and intersection of two minimizing submodules also minimize the perturbed functional, by additivity of dimension. Uniqueness of the dimension forces the two submodules to coincide. The corresponding quotient Grassmannian is a point and has Euler characteristic one.

\subsection{Shuffles and interaction coenergy}

Let $M=V_1\otimes\cdots\otimes V_m$ have crystal $B=B_1\otimes\cdots\otimes B_m$. For each pair $i<j$ take an intertwiner as in Theorem~\ref{quantum:spectral-specialization} or the canonical intertwiner of Theorem~\ref{quantum:full-comparison}. Write $H_{ij}$ for its local coenergy. In the latter case $H_{ij}=h_{X_iX_j}$, where $X_i$ denotes the full boundary crystal of the $i$th factor.

For $S\subseteq E=\{1,\ldots,m\}$ move the factors in $S$ to the front, preserving the order both in $S$ and in its complement. In a shortest sequence of adjacent exchanges, the pairs that cross are exactly
\[ \mathcal P(S)=\{(i,j):i<j,\ i\notin S,\ j\in S\}. \]
Give the factors in $S$ parameter $Z$ and the others parameter one. Each crossing then uses the checked intertwiner $\check R_{ij}(Z)$ at ratio $Z$. Denote their composite by $A_S(Z)$ and the corresponding crystal map by $\sigma_S$. For $x\in B$ let $x_{ij}^S$ be the adjacent pair just before $i,j$ cross. Define
\[ D_S(x)=\sum_{(i,j)\in\mathcal P(S)}H_{ij}(x_{ij}^S),\qquad C_S(Z)=A_S(1)^{-1}A_S(Z). \]
For a finite family $\mathcal F$ of subsets of $E$, allowing repetitions, take the product $C_{\mathcal F}(Z)$ of the $C_S(Z)$ in any fixed order. Write $D_{\mathcal F}(x)=\sum_{S\in\mathcal F}D_S(x)$ and, for each ordered pair $i\ne j$, let $n_{ij}$ count the sets containing $j$ and omitting $i$, with multiplicities. For $S=\{j\}$ write $A_j,C_j,D_j$. The family of singletons gives the \emph{interaction coenergy} and its operator
\[ D(x)=\sum_{j=2}^m D_j(x),\qquad C^{[m]}(Z)=C_m(Z)\cdots C_2(Z),\qquad C^{[1]}(Z)=\Id. \]
Each move starts afresh at $x$, as in~\cite[Section~5.3]{ThetaR}.

\begin{theorem}\label{quantum:interaction}
The maps $A_S(Z)$ and functions $D_S$ are independent of the shortest sequence. Every $C_{\mathcal F}(Z)$ is a $U_v(\mathfrak g_J)$-linear automorphism preserving the upper lattice over $\mathcal O$ in both directions. We have
\[ [A_S(Z)]x=Z^{D_S(x)}\sigma_S(x),\qquad [C_{\mathcal F}(Z)]x=Z^{D_{\mathcal F}(x)}x. \]
For based summands as in Corollary~\ref{quantum:cluster-residue}, let $T,\Phi$ be the quantum and crystal factorizations of an iterated partial $\tau$-amalgamation along $J$. Then $\mathscr D_{\mathcal F}(Z)=T^{-1}C_{\mathcal F}(Z)T$ is independent of parenthesization and
\[ \mathscr D_{\mathcal F}(Z)L_\delta\equiv Z^{D_{\mathcal F}(\Phi(\delta))}L_\delta\pmod u. \]
\end{theorem}
\begin{proof}
For fixed $j\in S$ the crossings occur in decreasing order of $i$, and for fixed $i\notin S$ in increasing order of $j$. To match a second shortest sequence, move its first crossing to the beginning of the first sequence. All preceding crossings are disjoint from it by these two order constraints. Thus they commute with it and leave the two letters at that crossing unchanged. Repeating on the remaining crossings proves independence.

Twisting fixes the finite generators. Theorems~\ref{quantum:spectral-specialization} and~\ref{quantum:full-comparison} give lattice isomorphisms at both $Z$ and $1$. Their composite along the shuffle contributes one power of $Z$ for each crossing, with exponent $H_{ij}(x_{ij}^S)$. The inverse at one undoes the crystal permutation. The reductions of all the $C_S(Z)$ are therefore diagonal, so multiplication adds their exponents at the original tensor $x$. At each binary cut the argument of Corollary~\ref{quantum:cluster-residue} shows that the selected tensor subspace is spanned by precisely the basis elements indexed by its subcrystal. Induction therefore allows us to restrict the iterated factorization to these summands. Finally $T$ identifies the upper lattices, reduces to $\Phi$ and is independent of parenthesization by~\cite[Theorem~8.5]{QuantumTensor}.
\end{proof}

For these based summands the trace of $C_{\mathcal F}(Z)$ on the space of $J$-highest vectors of a fixed weight reduces to the sum of $Z^{D_{\mathcal F}(x)}$ over the highest elements of that weight. Indeed the intersection of this space with the lattice reduces to their span by~\cite[(2.3), Corollary~7.2 and Theorem~8.5]{QuantumTensor}.

\paragraph{The braid relation and equal parameters.}
Suppose the factors admit a common full gluing and take the canonical intertwiners of Theorem~\ref{quantum:full-comparison}. Give the factors independent parameters $z_i$ and carry each parameter with its factor. Any two sequences of crossings with the same permutation give the same rational map. Indeed, each component contains a tensor of dominant extremal entries by~\cite[\S10.2]{QuantumTensor}. At each crossing the intertwiner at the corresponding ratio reverses these two entries exactly. The composites therefore agree on all these tensors. Extend the crystal lattices to $\mathbb Q(z_1,\ldots,z_m)[u]_{(u)}$. As in Theorem~\ref{quantum:spectral-specialization}, paths from one such tensor in each component give vectors whose residues are the crystal basis elements times Laurent monomials in the parameters. They form a basis over $K(z_1,\ldots,z_m)$. This proves both the braid relation and cancellation of opposite crossings.

Let $e$ be the original order and $\pi$ the order after a shuffle $S$. Write $m_e,m_\pi$ for iterated full multiplication and $\widehat{\mathscr U}_S$ for the based exchange. Then
\[ A_S(1)=m_\pi^{-1}\widehat{\mathscr U}_S m_e. \]
By~\cite[Theorem~10.5]{QuantumTensor}, each iterated multiplication sends a tensor of dominant extremal entries to the lift indexed by that tuple. In full tensor coordinates each adjacent exchange acts on the corresponding pair by~\cite[Lemma~1.7]{ThetaR}. Thus the based exchange permutes these lifts in the same way as the crossings. The path argument at equal parameters gives the identity.

\begin{corollary}\label{quantum:shuffle-gain}
Suppose the factors admit a common full affine gluing. At each crossing use the canonical intertwiner of Theorem~\ref{quantum:full-comparison} and set $\beta_{ij}=0$, or use Theorem~\ref{quantum:spectral-specialization} with a normalizing pair reversed by $U_{X_iX_j}$ and let $\beta_{ij}$ be the value of $h_{X_iX_j}$ there. For every $x\in B$ the function
\[ G_x(S)=D_S(x)+\sum_{(i,j)\in\mathcal P(S)}\beta_{ij} \]
is nonnegative and submodular, so $G_x(S)+G_x(T)\ge G_x(S\cup T)+G_x(S\cap T)$ for all $S,T\subseteq E$. If $S$ is a nonempty proper suffix and $P,Q$ are the fully glued prefix and suffix, then $G_x(S)=h_{P,Q}(x)$ and $\sigma_S(x)=U_{P,Q}(x)$ in grouped tensor coordinates.

The function $S\mapsto D_S(x)$ is submodular for every $x\in B$ if and only if each normalizing pair minimizes $h_{X_iX_j}$ on $B_i\otimes B_j$. In this case all $D_S(x)$ are nonnegative.
\end{corollary}
\begin{proof}
By Theorem~\ref{quantum:full-comparison} and the comparison of normalizations following it, each crossing acts by the unit-normalized exchange and contributes $H_{ij}+\beta_{ij}=h_{X_iX_j}$ to $G_x(S)$. The first assertions follow from~\cite[Corollary~3.12, Theorem~5.2 and Corollary~5.3]{ThetaR}.

For $i<j$ outside $S$, write $Si=S\cup\{i\}$ and similarly for $Sj,Sij$. Move $S$ to the front, then move $i,j$ in this order to the next two positions, preserving the order of the other factors. Let $z$ be the resulting adjacent pair in $B_i\otimes B_j$. By~\cite[(5.5)]{ThetaR}, the difference $G_x(Si)+G_x(Sj)-G_x(S)-G_x(Sij)$ equals $h_{X_iX_j}(z)$. In the correction sum only the term indexed by $(i,j)$ contributes to this difference, with value $\beta_{ij}$. Hence
\begin{equation}\label{quantum:shuffle-defect}
 D_{Si}(x)+D_{Sj}(x)-D_S(x)-D_{Sij}(x)=H_{ij}(z).
\end{equation}
Submodularity is equivalent to nonnegativity of all these differences, by adjoining one element at a time. Every $z$ occurs as $x$ varies, since the preparatory exchanges are bijections. Thus submodularity for every $x$ is equivalent to $H_{ij}\ge0$ on every pair, which is the stated minimum condition. It also makes every shuffle sum nonnegative. More generally, adding $c_{ij}$ at each crossing gives submodularity for every $x$ exactly when $c_{ij}\ge-\min H_{ij}$ for every pair.
\end{proof}

\paragraph{Polynomial formulas for shuffle exponents.}
Under the hypotheses of Corollary~\ref{quantum:shuffle-gain}, let $U_{\mathcal F}(g)$ be the sum of the unit-normalized gains on the full crystal for the shuffles in $\mathcal F$. If $g$ is the full degree of $x\in B$, summing the corrections gives
\[ D_{\mathcal F}(x)=U_{\mathcal F}(g)-\beta_{\mathcal F},\qquad \beta_{\mathcal F}=\sum_{i<j}n_{ij}\beta_{ij}. \]
For the canonical intertwiners the shift is zero, even for disconnected tensor crystals. It also vanishes for normalizing pairs of multiplicity-one weight in the homogeneous components of Theorem~\ref{quantum:full-comparison}.

Start in a paired chart $c$. If each index occurs equally often in $\mathcal F$, we may start in \emph{any} chart $c$ and use a common path to a paired chart. For each $S$ continue to a paired chart with $S$ first by the unit-normalized shuffle. Multiply the terminal Langlands dual principal $F$-polynomials at the joining vertices of color zero after $|S|$ factors, all based at $c$. Include the common path even for stationary shuffles and use $1$ at the exterior cuts. For the product $P(Y)$ set $\alpha_j=\deg_{Y_j}P$. Then
\[ U_{\mathcal F}(g)=\sum_j g_j U_{\mathcal F}(e_j)+\operatorname{Trop}_{\min}\bigl(Y^\alpha P(Y^{-1})\bigr)(g_{\rm mut}). \]
Here $e_j$ runs over all chart generators, and minimum tropicalization takes the minimum pairing with the exponents in the support. For a paired chart, sum the formulas of~\cite[Theorem~5.5]{ThetaR} over $S$. The reflected polynomials have constant term one, so evaluation at $e_j$ gives the linear coefficient. The general chart assertion is~\cite[Theorem~5.4]{ThetaR}. We evaluate $U_{\mathcal F}(e_j)$ in the full crystal, since $B$ may omit chart generators.
\subsection{Upper string bounds and affine multiplicities}
\label{quantum:graded-multiplicities}

We can include intrinsic coenergy at either end of the tensor product. For $\diamond\in\{\leftarrow,\rightarrow\}$ let $I_j^\diamond$ be an integer-valued function on $B_j$ constant on each classical component. For example, given a local coenergy $H_{jj}$ on two copies of $B_j$, take
\[ I_j^\leftarrow(b)=H_{jj}(v_j^\leftarrow,b)+c_j^\leftarrow,\qquad I_j^\rightarrow(b)=H_{jj}(b,v_j^\rightarrow)+c_j^\rightarrow. \]
Here $\varepsilon_i(v_j^\leftarrow)=\varphi_i(v_j^\rightarrow)=0$ for $i\in J$, whenever such references exist. A defined classical raise of $b$ then acts on its own position in either pair, giving constancy by the local rule. For Kirillov--Reshetikhin crystals the usual right reference minimizes $\sum_i a_i^\vee\varphi_i$ and satisfies the stated vanishing, where $a_i^\vee$ are the comarks. When this reference exists, normalize at the maximal-weight element as in~\cite[Section~7.1]{ThetaR}.

Take $S_j^\leftarrow=\{j\}$ and $S_j^\rightarrow=E\setminus\{j\}$. The second shuffle moves $j$ to the last position. Equivalently, twist just factor $j$ by $Z^{-1}$, since a simultaneous twist leaves all ratios unchanged. Write $x_j^\diamond$ for the letter of factor $j$ at the end of its move. Starting from $x$ for each move gives the two \emph{total coenergies} for the chosen spectral and intrinsic normalizations,
\[ D_\diamond(x)=\sum_{j=1}^m\bigl(D_{S_j^\diamond}(x)+I_j^\diamond(x_j^\diamond)\bigr). \]
Under the hypotheses of Corollary~\ref{quantum:shuffle-gain} set $\beta=\sum_{i<j}\beta_{ij}$. Each pair $i<j$ crosses once in each sum, when $j$ moves to the front or $i$ moves to the back. Keeping the intrinsic terms fixed, the unit normalization therefore gives $D_\diamond+\beta$ in either direction and $D+\beta$ for the interaction alone. In particular the canonical intertwiners give both totals with $\beta=0$. Adding constants $c_j^\diamond$ to the intrinsic terms adds $\sum_j c_j^\diamond$ to the shift.

We call an expression $\langle c,g\rangle+\operatorname{Trop}_{\min} P(g_{\rm mut})$ a \emph{shifted polynomial formula} if its linear part is integral and its polynomial has nonnegative integral coefficients and constant term one. Suppose each $I_j^\diamond$ extends to the full factor as in~\cite[(6.1)]{ThetaR}. Thus one uses the unit-normalized self-pairing with a reference of the same invariant grade on the left for $\leftarrow$ and on the right for $\rightarrow$, adds a rational invariant grading and a constant depending on the grade, and requires integral values and value zero at the unit. On all regular degrees the resulting extension of $D_\diamond+\beta$ admits a shifted polynomial formula in every chart if and only if each extended intrinsic term does so in every factor chart~\cite[Theorem~6.7]{ThetaR}. For $m\ge2$, if each term is linear in one chart at all grades, the product in~\cite[(6.3)]{ThetaR} has nonnegative powers and gives the formula by Theorem~6.9 there. Restricting to $B$ and subtracting $\beta$ gives the spectral exponents.
With the unit normalization, combining leftward transport with the right intrinsic term of~\cite[Section~6.1]{ThetaR} gives the statistic $D_{\rm front}$. In type $G_2^{(1)}$ it can fail to be a minimum of finitely many affine functions of the full degree in any chart, even at classical weight zero~\cite[Proposition~7.3]{ThetaR}.

The two totals can differ even with zero intrinsic terms. Consider three copies of the two-letter crystal of type $A_1^{(1)}$ with $\widetilde f_1(1)=2$ and $\widetilde f_0(2)=1$. The tensor square is connected, so the self-exchange fixing $1\otimes1$ is the identity on positions. With $H(1,1)=0$ the local rule gives $H(2,1)=1$ and zero on the other three pairs. On $2\otimes1\otimes1$ the three moves to the front contribute $0,1,1$, respectively, and the moves to the back contribute $1,0,0$. Thus $D_\leftarrow=2$ and $D_\rightarrow=1$ on this tensor.

Choose a weight basis lifting each crystal basis. Let $\mathcal I_j^\diamond(Z)$ multiply the lift of $b$ by $Z^{I_j^\diamond(b)}$ on the first factor for $\diamond=\leftarrow$ and on the last for $\diamond=\rightarrow$, and act trivially on the others. For $S=S_j^\diamond$ define
\[ C_j^\diamond(Z)=A_S(1)^{-1}\mathcal I_j^\diamond(Z) A_S(Z),\qquad C^\diamond(Z)=C_m^\diamond(Z)\cdots C_1^\diamond(Z). \]
These operators preserve weights and the extended lattice.

For a dominant affine weight $\Lambda$ or its class in $P_{\rm cl}$
write $\Lambda(i)=\langle h_i,\Lambda\rangle$, where $h_i$ is
the simple coroot. Use the upper
Kashiwara operators on $M$ and choose any order of the colors in the product
\[ P_\Lambda=\prod_{i\in I}\bigl(\Id-\widetilde f_i^{\,\Lambda(i)+1}\widetilde e_i^{\,\Lambda(i)+1}\bigr). \]
Each factor projects onto the first $\Lambda(i)+1$ positions of
each $i$-string, or the entire string if it is shorter. Projections
for different colors need not commute.

\begin{proposition}\label{quantum:boundary-trace}
Let $\Lambda,\Lambda'$ be dominant affine weights of the same level
and set $\gamma=\bar\Lambda'-\bar\Lambda\in P_{\rm cl}$.
Write $B_\gamma$ for the crystal elements of weight $\gamma$.
For an indeterminate $t$ we have on $M_\gamma$
\[ \det\bigl(\Id-tP_\Lambda C^\diamond(Z)\bigr) \equiv \prod_{\substack{x\in B_\gamma\\ \varepsilon_i(x)\le\Lambda(i)\ (i\in I)}}(1-tZ^{D_\diamond(x)})\pmod u. \]
In particular the trace of $P_\Lambda C^\diamond(Z)$ on $M_\gamma$ reduces to the sum of $Z^{D_\diamond(x)}$ over the same elements. Both reductions are independent of the lifts and the order of the colors. For the partial amalgamations of Theorem~\ref{quantum:interaction}, conjugation by $T$ gives the formulas in cluster coordinates.

The same conclusions hold for $C_{\mathcal F}(Z)$ with exponent $D_{\mathcal F}(x)$, independently of the order of multiplication. Under the hypotheses of Corollary~\ref{quantum:shuffle-gain}, if each index occurs equally often in $\mathcal F$, reordering the factors preserves the reduced determinants and traces. This invariance also holds for $C^\diamond(Z)$. We carry the subsets and intrinsic functions with their indices and reverse each normalizing pair when its order changes.
\end{proposition}
\begin{proof}
By Theorem~\ref{quantum:interaction}, for $S=S_j^\diamond$ the reduction of $A_S(Z)$ contributes $Z^{D_S(x)}$. Before $A_S(1)^{-1}$ returns the shuffled tensor to $x$, the diagonal operator contributes $Z^{I_j^\diamond(x_j^\diamond)}$. Hence $C^\diamond(Z)$ reduces to the diagonal matrix with entries $Z^{D_\diamond(x)}$.

On a crystal string, $\widetilde f_i^r\widetilde e_i^r$ fixes $x$ if $\varepsilon_i(x)\ge r$ and kills it otherwise. The reduction of $P_\Lambda$ therefore selects exactly the $x$ for which $x\otimes u_\Lambda$ is highest, where $u_\Lambda$ is the highest element of $B(\Lambda)$. Multiplication of the diagonal entries proves both determinant formulas. The linear coefficient in $t$ is the negative of the trace.

For the reverse order use $\check R_{ji}(Z)=\check R_{ij}(Z^{-1})^{-1}$, which has the required normalization after a simultaneous twist. Reciprocity gives $\beta_{ji}=\beta_{ij}$ by~\cite[Theorem~5.2]{ThetaR}. For the reordering assertion, equal occurrence counts give $n_{ij}=n_{ji}$ by subtracting the number of sets containing both indices. Hence $\beta_{\mathcal F}$ is unchanged under reordering, as is $\beta$. The full gain sum is invariant by~\cite[Theorem~5.4]{ThetaR}. The singleton family and the family of complements of singletons give the two interaction sums. In either direction the final letter of each moving factor is unchanged, since permuting the remaining factors leaves that letter fixed~\cite[proof of Proposition~6.1]{ThetaR}. This proves invariance for arbitrary intrinsic functions as above. The exchanges are strict, so they also preserve the weight and every upper string bound.
\end{proof}

\paragraph{Degrees of perfect crystal paths.}
We use a finite trace to compute multiplicities in a tensor
product of affine highest-weight modules. Only the interaction
coenergy is needed. Let $\mu$ be dominant and let $V$ have a
perfect Kirillov--Reshetikhin crystal $B_0$ realizing $B(\mu)$
by paths. Assume that $(V,V)$ satisfies the hypotheses of
Theorem~\ref{quantum:spectral-specialization} with the same normalizing vector in both factors. Use this same intertwiner at every crossing. We use the perfect crystal path model of~\cite{KRPerfectPaths} in our tensor order. Denote the ground path
by $g=(g_1,g_2,\ldots)$, with the first letter on the left. Let
$D^{[r]}(p)$ be the interaction coenergy of the first $r$ letters
of a path $p$. For $N\ge1$ we use the operator on
$V^{\otimes(N+1)}$.
\[ Q_N(Z)=\big(C^{[N]}(Z)\otimes\Id\big)^{N+1}\big(C^{[N+1]}(Z)\big)^{-N}. \]
By Theorem~\ref{quantum:interaction}, $Q_N(Z)$ has diagonal reduction with entry
$q_N(p)=Z^{(N+1)D^{[N]}(p)-ND^{[N+1]}(p)}$ on the prefix of length $N+1$.

Choose a weight basis lifting $B_0$ and let $w$ be the lift of
$g_{N+1}$, with dual covector $w^*$. Taking the matrix coefficient
in the last factor and dividing by the ground path contribution gives
the following operator on $V^{\otimes N}$.
\[ \widehat Q_N(Z)=q_N(g)^{-1}(\Id\otimes w^*)Q_N(Z)(\Id\otimes w). \]
The highest tail after the first $N$ ground letters has classical
weight $\Gamma_N=\bar\mu-\sum_{j=1}^N\mathrm{wt}(g_j)\in P_{\rm cl}$.

\begin{proposition}\label{quantum:path-degree}
In this path model for $B(\mu)$, let $\nu,\lambda$
be dominant affine weights with
$\mu+\nu-\lambda=\sum_i n_i\alpha_i$, $n_i\in\mathbb Z_{\ge0}$.
Choose $N\ge\max(1,\sum_i n_i)$ and set $\gamma=\bar\lambda-\bar\nu-\Gamma_N$.
Write $V(\xi)$ for the integrable highest-weight module with
the degree operator included and $[Z^j]$ for coefficient extraction.
Then
\[ [V(\mu)\otimes V(\nu):V(\lambda)] =[Z^{n_0}]\left(\operatorname{Tr}_{(V^{\otimes N})_\gamma} \big(P_{\bar\nu+\Gamma_N}\widehat Q_N(Z)\big)\bmod u\right). \]
\end{proposition}
\begin{proof}
Complete a prefix of length $N$ by the ground tail to obtain $p$. The self-exchange fixes the normalizing pair and hence is the identity on the connected tensor square. Moving the $a$th factor to the front therefore contributes $\sum_{j<a} H(p_j,p_{j+1})$. Thus
\[ D^{[r]}(p)=\sum_{j<r}(r-j)H(p_j,p_{j+1}),\qquad \frac{q_N(p)}{q_N(g)}=Z^{\sum_{j\ge1}j\bigl(H(g_j,g_{j+1})-H(p_j,p_{j+1})\bigr)}. \]
The coefficient of each local value at position $j\le N$ before ground normalization is $(N+1)(N-j)-N(N+1-j)=-j$. Subtracting the ground contribution cancels any constant in the local coenergy. The exponent is a finite sum. The last possible contribution uses $p_{N+1}=g_{N+1}$, which explains the extra factor in $Q_N$.

This exponent equals the coefficient $n_0(p)$ of $\alpha_0$ in $\mu-\mathrm{wt}(p)$. Indeed, if $\widetilde f_i$ acts at position $k$, the tensor rule makes it act on the right of the pair at $k-1$ when $k>1$ and on the left of the pair at $k$. By Theorem~\ref{quantum:spectral-specialization} the corresponding changes of $H$ are $\delta_{i0}$ and $-\delta_{i0}$. The exponent increases by $(k-(k-1))\delta_{i0}$, and it vanishes on the ground path. Every path is obtained from the ground path by lowerings, which proves the claim.

The tail tensored with the highest element of
$B(\nu)$ is highest of classical weight $\Gamma_N+\bar\nu$.
Thus $P_{\bar\nu+\Gamma_N}$ selects precisely the prefixes giving a
highest tensor, by the string rule in Proposition~\ref{quantum:boundary-trace}.

The weight space condition gives $\mathrm{wt}(p)+\nu-\lambda\in
\mathbb Q\delta_{\rm aff}$. This difference belongs to $Q$, since
$\mu-\mathrm{wt}(p)$ and $\mu+\nu-\lambda$ do. It is therefore an
integral multiple of $\delta_{\rm aff}$. Extracting $Z^{n_0}$
forces its $\alpha_0$-coefficient to vanish, so the multiple is zero.

Finally a path of the required weight is obtained by $\sum_i n_i$ lowerings from the ground path. Write $\Gamma_0=\bar\mu$. In the perfect crystal decomposition the highest tail after $j-1$ letters is $g_j$ tensored with the next highest tail, with $\varepsilon_i(g_j)=\Gamma_j(i)$ and $\varphi_i(g_j)=\Gamma_{j-1}(i)$. Thus if a lowering reaches an unchanged tail it acts on its first letter, since equality in the lowering rule selects the left entry. Each lowering extends the changed prefix by at most one. The choice of $N$ therefore counts every highest tensor of weight $\lambda$ exactly once.
\end{proof}

\subsection{Pole orders and coefficient maps}\label{quantum:degree-section}

In this section take either a normalized intertwiner as in Theorem~\ref{quantum:spectral-specialization} or the canonical one of Theorem~\ref{quantum:full-comparison}. In the second case use $H=h_{XY}$ and $\sigma=U_{XY}$ on the given fibers.
For a nonzero rational matrix $X(Z)$ over $K$, let $d_X$
be the least monic common denominator of its entries. At each point
of $\mathbb P^1$ over an algebraic closure of $K$, take the largest
pole order among the entries, with order zero at a regular point.
The sum of these orders is
\[ n(X)=\max\{\deg d_X,\deg(d_X X)\}, \]
where the degree of a polynomial matrix is the largest degree of an
entry. Indeed, the finite poles contribute $\deg d_X$, and the pole
order at infinity is $\max\{0,\deg(d_X X)-\deg d_X\}$.
Changes of bases independent of $Z$ preserve all pole orders.
In particular we may pass to cluster coordinates by the finite-type
factorizations.

\begin{proposition}\label{quantum:energy-poles}
Let $d=d_{\check R}$ and $n=n(\check R)$. Multiply $d$ by a power
of $u$ to obtain $d_0\in\mathcal A[Z]$ with nonzero reduction.
Then $d_0\bmod u=cZ^e$ for some $c\in\mathbb Q^\times$, and
\[ -e\le H(x)\le n-e\qquad(x\in B\otimes C). \]
In particular $\max H-\min H\le n$, where $n=\deg d$ if
$\check R$ is regular at infinity.
\end{proposition}

\begin{proof}
In both cases the lattice isomorphism over $\mathcal O$ gives a common
polynomial denominator whose reduction is a nonzero monomial.
The polynomial $d$ divides it over $\mathbb Q(v)$. By Gauss's
lemma the minimum coefficient valuation is additive on products.
Thus after scaling both factors to have minimum valuation zero,
their reductions multiply to a monomial. Each is therefore a monomial.

Choose lattice bases lifting the crystal bases, independently of $Z$. The entries of
$d_0\check R$ are polynomials of degree at most $n$ with coefficients
in $\mathcal A$. Indeed, each belongs to $\mathcal O\cap K[Z]=\mathcal A[Z]$,
where the equality follows from the same valuation argument.
By~\eqref{quantum:energy-residue} the nonzero entries after reduction
are $cZ^{e+H(x)}$, proving the bounds.
\end{proof}

\begin{corollary}\label{quantum:minor-poles}
List the coenergies with multiplicity as $h_1\le\cdots\le h_N$,
where $N=\dim V\dim W$. For $1\le r\le N$ write
$d_r=d_{\wedge^r\check R}$ and $n_r=n(\bigwedge^r\check R)$. Then
\[ n_r\ge\sum_{j=1}^r(h_{N+1-j}-h_j). \]
If $\check R$ is regular at infinity, $n_r=\deg d_r$.
\end{corollary}
\begin{proof}
The matrix of the $r$-th exterior power of $\check R(Z)$
has these minors as entries. Its reduction permutes the exterior
basis up to signs and powers $Z^{\sum_{x\in S}H(x)}$, where
$S$ runs over the $r$-element subsets of the tensor crystal.
The proof of Proposition~\ref{quantum:energy-poles} applies to
this matrix. The largest and smallest exponents are the sums of
the last and first $r$ entries of the list.
\end{proof}

If $H$ is nonconstant and $\check R$ is regular at zero and infinity,
it must have a pole at a finite nonzero parameter. Invertible Laurent
polynomial changes of bases preserve its order, since both
they and their inverses are regular there.

For an arbitrary family $\mathcal F$ the same proof gives
\[ \max D_{\mathcal F}-\min D_{\mathcal F}\le n(C_{\mathcal F})\le\sum_{i<j}n_{ij}n(\check R_{ij}),\qquad d_{C_{\mathcal F}}\mid\prod_{i<j}d_{ij}^{n_{ij}}, \]
where $d_{ij}$ is the least monic denominator of $\check R_{ij}$. Indeed, the pole orders are subadditive under multiplication, and each constant invertible $A_S(1)^{-1}$ leaves the orders of $A_S(Z)$ unchanged. Regularity at infinity gives $n(C_{\mathcal F})=\deg d_{C_{\mathcal F}}$. The bounds also hold for $\mathscr D_{\mathcal F}$ when defined, and on a space of $J$-highest vectors of fixed weight with the extrema restricted to its highest crystal elements. An additive shift of all exponents leaves their difference unchanged.
\paragraph{The space of coefficient maps.}
We obtained the lower bound from coenergy. For the upper bound we
use the space of finite-type intertwiners and the linear dependence
of the affine intertwining equations on $Z$ after clearing $Z^{-1}$.
Dahiya and Mukhin bound the degrees of individual scalars in a
multiplicity-free decomposition by solving a linear system
\cite[Proposition~3.3]{DM}. Working with the common denominator
gives a dimension formula even in the presence of multiplicities.

Let $U_J=U_v(\mathfrak g_J)$ and write
\[ \mathcal H=\Hom_{U_J}(V\otimes W,W\otimes V),\qquad h_J=\dim_K\mathcal H. \]
Choose a \emph{normalizing family} $(x_a)_a$ in $V\otimes W$. In Theorem~\ref{quantum:spectral-specialization} take just $v_*\otimes w_*$. In Theorem~\ref{quantum:full-comparison} take one tensor $L_x\otimes L_y$ of dominant extremal vectors per component. Write $y_a$ for the reversal of $x_a$ and $r$ for the rank of the evaluation map $\operatorname{ev}:T\mapsto(Tx_a)_a$ on $\mathcal H$.
The two tensor orders have the same finite-type character, so
$h_J=\sum_\lambda m_\lambda^2$, where $m_\lambda$ is the
multiplicity of the simple $U_J$-module of highest weight
$\lambda$ in $V\otimes W$.

\begin{theorem}\label{quantum:exact-degree}
With either choice of normalizing family, let $\check R$ be the corresponding intertwiner.
Write $d=d_{\check R}$ and $n=n(\check R)$. Then
$P(Z)=d(Z)\check R(Z)$ has degree $n$, and its coefficient maps
$P_0,\ldots,P_n$ in increasing order of degree are linearly independent
in $\mathcal H$. In particular
\[ \deg d\le n=\dim_K\operatorname{span}\{P_0,\ldots,P_n\}-1\le h_J-r. \]
The values of $\check R$ at any $n+1$ distinct regular parameters
in $K^\times$ form a basis of this span. If $\check R$ is regular
at infinity, then $\deg d=n$.
\end{theorem}
\begin{proof}
Since $P(Z)x_a=d(Z)y_a$ for all $a$, we have $\deg P\ge\deg d$ and hence $\deg P=n$. We impose a common scalar on the whole family. The subspace
\[ \mathcal H_0=\operatorname{ev}^{-1}\bigl(K\cdot(y_a)_a\bigr) \]
has dimension $h_J-r+1$, since $\operatorname{ev}(\check R(1))=(y_a)_a$.

On $\mathcal H_0$ the intertwining equations for $K_0,E_0,ZF_0$ form a matrix pencil $A+ZB$. Over $K(Z)$ its kernel is spanned by $\check R(Z)$. Indeed, the path bases in the proofs of Theorems~\ref{quantum:spectral-specialization} and~\ref{quantum:full-comparison} determine any intertwiner by its values on the family. If $f\check R$ is polynomial, evaluation at any $x_a$ gives $f\in K[Z]$, so $d\mid f$. Hence every polynomial solution is a polynomial multiple of $P$.

For coefficient independence we give a direct argument with maximal minors, cf.~\cite[Theorem~3]{Turnbull}. Let $U$ be the span of $P_0,\ldots,P_n$ over $K$ and set $k=\dim_K U$. The restriction of the pencil to $U$ still has a one-dimensional kernel over $K(Z)$, since it annihilates $P$. Choose $k-1$ independent rows of the restriction. Their signed maximal minors form a nonzero polynomial kernel vector of degree at most $k-1$, with the empty minor equal to one for $k=1$. The chosen rows span the row space of the restriction over $K(Z)$, so this vector solves the full system. Minimality of $P$ gives $n\le k-1$. Since $k\le n+1$, the coefficient maps are independent and $n+1=k\le\dim_K\mathcal H_0$.
The assertion on evaluations follows from the Vandermonde determinant
after dividing each value of $P$ by the corresponding value of $d$.
Regularity at infinity gives $\deg P\le\deg d$, hence equality.
\end{proof}

\begin{corollary}\label{quantum:sharpness}
Under the hypotheses of Theorem~\ref{quantum:exact-degree},
\[ \max H-\min H\ \le\ n(\check R)\ \le\ \sum_\lambda m_\lambda^2-r. \]
The coefficients of $d_0\check R$ remain linearly independent
modulo $u$ if and only if the lower bound is attained.
If $\max H-\min H=h_J-1$, the finite-type tensor product is
multiplicity-free and $H$
takes distinct values on distinct classical components.
\end{corollary}
\begin{proof}
For $d_0\bmod u=cZ^e$, the coefficient of $Z^j$ in $d_0\check R$ reduces to the map
\[ x\longmapsto \begin{cases}
 c\,\sigma(x)& H(x)=j-e,\\
 0&\text{otherwise}.
 \end{cases} \]
The nonzero reductions have disjoint supports. On each affine component the increment rule gives an interval of integers containing zero, the value at its normalizing tensor. Thus $H$ takes every integer value between its extremes. Hence precisely $1+\max H-\min H$ coefficient
maps survive. As $H$ is constant on each classical component, the
number of its values is at most $\sum_\lambda m_\lambda\le h_J$.
If it equals $h_J$, each multiplicity is zero or one and each
component has a different coenergy.
\end{proof}

For the partial amalgamation of Corollary~\ref{quantum:cluster-residue},
$m_\lambda$ counts the tropical points in the chosen tensor
crystal of weight $\lambda$ killed by every finite raising operator.
For a single normalizing tensor spanning a finite-type highest weight space, $r=1$ because the corresponding highest weight space in $W\otimes V$ is also one-dimensional. In Theorem~\ref{quantum:full-comparison} the lower bound is $\max h_{XY}$ on $B\otimes C$. Changing the normalization by an additive constant leaves the range unchanged. When the bounds agree, the two seeds determine the total pole order.

\subsection{When coenergy separates the classical components}\label{quantum:ordered-levels}

When the tensor product is multiplicity-free, the \emph{tensor
product graph method} determines the scalars on simple summands from
ratios along edges of a graph~\cite[(8)--(11)]{GZ}. We give a crystal
criterion ensuring that the graph of nonzero transitions is a path.
This also determines the order in which the summands occur in the
filtration at a singular parameter (Corollary~\ref{specialization:tails}).

Assume the hypotheses of Corollary~\ref{quantum:sharpness} and suppose that
$\max H-\min H=h_J-1$.
Write $l=\min H$ and $b=\max H$. Each integer $j\in[l,b]$
is then the coenergy of exactly one classical component. In particular the tensor crystal is connected, since each affine component has a vertex of coenergy zero. The map $\check R(1)$ identifies the two tensor orders as finite-type modules. Define
$A(Z)=\check R(1)^{-1}\check R(Z)$.

\begin{theorem}\label{quantum:coenergy-path}
We can index the simple finite-type summands of $V\otimes W$
by $U_l,\ldots,U_b$ so that projection onto $U_j$ reduces to
projection onto the span of the crystal elements of coenergy $j$.
Write $A(Z)|_{U_j}=\rho_j(Z)\Id$. Then $\rho_0=1$ and each
$\rho_j$ reduces to $Z^j$.

The quantum affine module $V(1)\otimes W(Z)$ is absolutely simple over $K(Z)$.
Between distinct summands, $E_0,F_0$ have nonzero components only
between neighbors. Each neighboring pair is connected in both
directions by these operators, possibly by different operators in
the two directions. For $l\le j<b$ we have
\[ \frac{\rho_{j+1}(Z)}{\rho_j(Z)}=\frac{a_j(Z)}{b_j(Z)},\qquad \deg a_j,\deg b_j\le1,\qquad a_j\bmod u=Z,\quad b_j\bmod u=1, \]
with $a_j,b_j\in\mathcal A[Z]$. The least denominator of $\check R$ is, up to a nonzero scalar,
$\prod_{j<0}a_j\prod_{j\ge0}b_j$, with both products over $l\le j<b$.
\end{theorem}
\begin{proof}
By Corollary~\ref{quantum:sharpness} every summand occurs once.
Thus $A(Z)$ acts by a scalar on each summand. Work first over
the valuation ring $\mathbb Q(Z)[u]_{(u)}$. Both $A(Z)$ and
its inverse preserve the extended lattice, so each eigenvalue is
a unit. The characteristic polynomial reduces to that of the
diagonal operator $x\mapsto Z^{H(x)}x$. There are $h_J$
distinct reduced eigenvalues and exactly $h_J$ summands. This
gives the indexing and the reductions of the scalars.

The projector onto $U_j$ is
$\prod_{k\ne j}(A(Z)-\rho_k\Id)/(\rho_j-\rho_k)$.
All denominators are units, so it reduces to the stated diagonal
projection. Since the projector is independent of $Z$, it preserves
the original lattice over $\mathcal A$. The normalizing tensor
is fixed by $A(Z)$, so it belongs to $U_0$ and $\rho_0=1$.

Use $\check R(1)$ to transport the action on $W(Z)\otimes V(1)$
to $V\otimes W$. For $E_0$ or $ZF_0$, write $X_{ji}(Z),Y_{ji}(Z)$ for
the components from $U_i$ to $U_j$ in the original and transported
actions, respectively. Both have degree at most one in $Z$, and
$\rho_j X_{ji}=\rho_i Y_{ji}$.
If $X_{ji}\ne0$, comparing a nonzero entry expresses
$\rho_j/\rho_i$ as a quotient of polynomials of degree at most one.
Their minimum coefficient valuations agree, since the quotient is a
unit for the $u$-valuation. After a common rescaling their reductions
have quotient $Z^{j-i}$. Hence $|j-i|\le1$. For neighbors, take
the ratio in order of increasing coenergy. The reduced numerator and
denominator must be the same nonzero scalar times $Z$ and $1$,
respectively, giving the required normalization.

The absolute simplicity argument in the proof of
Theorem~\ref{quantum:spectral-specialization} applies since each
finite-type summand has multiplicity one. If either direction between $U_j$ and $U_{j+1}$ were missing, the
sum of the summands on one side of this pair would be a proper
submodule, since the finite weights determine $K_0$ at level zero.
Thus both directions occur. Finally, let $D$ be the product in the
statement. Multiplying the ratios from $0$ to each index shows that
$D\rho_i$ is a product of one factor $a_j$ or $b_j$ for each edge.
Hence $D\check R$ is polynomial of degree at most $b-l$.
Since $d\mid D$ and $\deg(d\check R)=n(\check R)\ge b-l$,
the quotient $D/d$ is constant.
\end{proof}

Under the affine comparison hypotheses we need only check the
classical highest vertices. If their highest weights are distinct
and the values of $h_{XY}$ in Theorem~\ref{quantum:full-comparison} are distinct, these values are consecutive by the interval argument above. Thus
$\max H-\min H=h_J-1$.

We can now determine the poles of all minors from two scalar
functions for each size. List the $\rho_j$ in increasing order
of $j$, repeating each $\dim U_j$ times. Let $p_r^-$ and $p_r^+$
be the products of the first and last $r$ entries, respectively.

\begin{corollary}\label{quantum:extreme-minors}
Under the hypotheses of Theorem~\ref{quantum:coenergy-path}, the
pole order of $\bigwedge^r\check R$ at any point of $\mathbb P^1$
is the larger of the pole orders of $p_r^-$ and $p_r^+$.
Thus $d_r$ is the least common multiple of the reduced monic
denominators of these two products. If $\min H=0$, then, up to a
nonzero constant,
\[ d_r=\prod_{j=0}^{b-1}b_j^{\min(r,N_j)},\qquad N_j=\sum_{k>j}\dim U_k,\qquad n_r=\sum_{i=1}^r h_{N+1-i}. \]
\end{corollary}
\begin{proof}
At a finite point, the orders of the $\rho_j$ form a monotone
sequence. Indeed, every root of an $a_j$ is zero or has positive
$u$-valuation, whereas every root of a $b_j$ has negative
$u$-valuation. This follows from their reductions and the degree
bounds in Theorem~\ref{quantum:coenergy-path}. Thus the orders of
the successive ratios at a fixed point are either all nonnegative
or all nonpositive. At infinity they are nonpositive since
$\deg a_j=1$. In a basis independent of $Z$ diagonalizing $A(Z)$, the diagonal entries
of its exterior power are all products of $r$ entries
of the list. The least order occurs at one end of the list.
Multiplication by the constant isomorphism $\check R(1)$
does not change the pole order.

If $l=0$, then $\rho_0=1$ and every pole of the exterior power
occurs with its full order in $p_r^+$. In this product the ratio
$a_j/b_j$ occurs $\min(r,N_j)$ times. No numerator and denominator
have a common root, so this gives $d_r$. The numerator degree is
$\sum_j\min(r,N_j)$, which also counts the sum of the $r$ largest
coenergies, with multiplicity. The denominator has no larger
degree, so the numerator degree equals $n_r$.
\end{proof}

\section{Cyclic submodules over the Laurent polynomial ring}\label{quantum:cyclic-section}

Over the Laurent polynomial ring, the tensor of the chosen vectors
need not generate the whole tensor product. We show that for good
modules a vector belongs to the cyclic submodule exactly when
its image under reversal has Laurent polynomial coefficients.
More generally, it suffices that at each point of the parameter
torus the chosen tensor generate in some order of the factors.

\subsection{Independent spectral parameters}

Let $K$ be a field of definition for the quantum affine algebra and the modules below, for instance $\mathbb Q(v)$ or an extension. Set
\[ S=K[z_1^{\pm1},\ldots,z_m^{\pm1}],\qquad L=\operatorname{Frac}S. \]
Let $V_i$ be finite-dimensional quantum affine modules over $K$, with nonzero vectors $w_i$. Write $U'_v=U'_v(\mathfrak g_I)$ for the quantum affine algebra without the degree operator. For each order $\pi=(\pi_1,\ldots,\pi_m)$ of the factors, extend each twist to $S$ and define
\[ M_\pi=V_{\pi_1}(z_{\pi_1})\otimes_S\cdots\otimes_S V_{\pi_m}(z_{\pi_m}),\qquad N_\pi=S U'_v w_\pi,\qquad w_\pi=w_{\pi_1}\otimes\cdots\otimes w_{\pi_m}. \]
Here $N_\pi$ is the \emph{cyclic submodule} generated by $w_\pi$. Write $e=(1,\ldots,m)$ and $w=(m,\ldots,1)$ for the original and reversed orders, and abbreviate $M_e,N_e$ to $M,N$.

For each ordered pair assume we have an isomorphism of quantum affine modules $\check R_{ij}(z_j/z_i)$, rational in $z_j/z_i$ and normalized to send $w_i\otimes w_j$ to $w_j\otimes w_i$. We call $\pi$ a \emph{generating order} at a point of the parameter torus if the image of $w_\pi$ generates the fiber of $M_\pi$ there. Our \emph{cyclicity hypothesis} is that every closed point of $\operatorname{Spec}S$ admits a generating order.

Let $R_\pi$ be a composite of these intertwiners on adjacent factors taking order $e$ to order $\pi$. Each parameter accompanies its factor. Write $R=R_w$ for the normalized $R$-matrix associated with the longest permutation $w$, which reverses the order of the factors. For good modules see~\cite[Section~2.2, (2.2.6)]{KKK}. Let $d_{ij}$ be the least denominator of $\check R_{ij}$ over the one-variable Laurent polynomial ring and set
$D=\prod_{i<j}d_{ij}(z_j/z_i)$.
Denominators over $S$ are understood up to units. Write $M_\pi^\vee=\Hom_S(M_\pi,S)$ and use the ordinary transpose $R_\pi^*$ on rational dual spaces.

\begin{theorem}\label{quantum:laurent-intersection}
Under the cyclicity hypothesis, $R_\pi$ depends only on $\pi$ and maps $N$ onto $N_\pi$. The $S$-module $N$ is locally free of full rank. In the rational tensor product $L\otimes_S M$ and its dual we have
\[ N=\bigcap_\pi R_\pi^{-1}M_\pi,\qquad N^\vee=\sum_\pi R_\pi^* M_\pi^\vee. \]
For the intersection it suffices to test the original and reversed orders. In fact
\[ N=M\cap R^{-1}M_w,\qquad \operatorname{Ann}_S(M/N)=(D). \]
Moreover $D$ is the least denominator of $R$.
\end{theorem}
\begin{proof}
An adjacent intertwiner from order $\pi$ to order $\pi'$ sends $w_\pi$ to $w_{\pi'}$. By affine equivariance it restricts to an $S$-linear isomorphism $N_\pi\to N_{\pi'}$. We work over $L$ here, so no evaluation at a pole is needed.

At a maximal ideal $\mathfrak m$, choose a generating order $\pi$. By Nakayama's lemma applied to $M_\pi/N_\pi$ we have $(N_\pi)_{\mathfrak m}=(M_\pi)_{\mathfrak m}$. Transporting this equality back by $R_\pi$ proves that $N$ is locally free of full rank. Thus $w_e$ generates over $L$. Two composites to the same order agree on $w_e$, hence everywhere. In particular, opposite adjacent exchanges are inverse to each other.

Every $R_\pi^{-1}M_\pi$ contains $N$. Dually $R_\pi^*M_\pi^\vee\subseteq N^\vee$. At each maximal ideal both inclusions become equalities for a generating order there. This proves the intersection and sum formulas.

Fix a height-one prime $(p)$ of $S$. If $\check R_{ij}$ has a pole along this divisor, then $p$ determines the unordered pair $\{i,j\}$. Indeed, over an algebraic closure each irreducible factor of a pairwise denominator is $z_j-a z_i$ up to a Laurent unit, with $a\ne0$. Different unordered pairs give relatively prime factors.

Let $x\in M$ with $Rx\in M_w$. To reach any order $\pi$, start at $e$ or $w$, choosing the one in which the exceptional pair occurs in the same relative order as in $\pi$. If there is no exceptional pair, either order works. A reduced word to $\pi$ never interchanges the two members of that pair. Every step is an isomorphism over $S_{(p)}$, so $R_\pi x$ belongs to $(M_\pi)_{(p)}$. This holds for every $p$. Unique factorization gives $R_\pi x\in M_\pi$, proving the reversal formula.

A reduced word for reversal interchanges each pair exactly once, so $DR$ has entries in $S$. At a prime divisor $p$ of $D$, every intertwiner except the one with a pole is an isomorphism over $S_{(p)}$. Thus the pole order of $R$ is exactly the multiplicity of $p$ in $D$. Finally $aM\subseteq N$ for $a\in S$ is equivalent to $aRM\subseteq M_w$, proving the annihilator assertion.
\end{proof}

For the application we adopt Kashiwara's notation. The ground field is $\mathbb Q(q_s)$, where $q_s=q^{1/d}$ for the integer $d$ in~\cite[(2.4)]{KashiwaraLevelZero}. We write $U_q$ for the full quantum affine algebra and $U'_q$ for its derived subalgebra. A \emph{good module} is a finite-dimensional integrable $U'_q(\mathfrak g_I)$-module with a bar involution, a crystal base and a global base, such that the crystal is simple~\cite[(8.1)--(8.4)]{KashiwaraLevelZero}. We normalize the intertwiners at dominant extremal vectors $w_i$ for the distinguished node $o$ of~\cite[(4.15)]{KashiwaraLevelZero}, even if we twist at a different node.

\begin{corollary}\label{quantum:good-denominator}
Theorem~\ref{quantum:laurent-intersection} holds for good modules over $\mathbb Q(q_s)$ and their scalar extensions, with any common marked node. For two factors twisted at $o$, let $(V_i)_{\rm aff}$ denote the affinization with variable $z_i$. Write $\psi(t)\in\mathbb Q(q_s)[t]$ for the denominator of the normalized exchange in $t=z_1/z_2$, with $\psi(0)=1$. Then
\[ \psi(z_1/z_2)\bigl((V_1)_{\rm aff}\otimes(V_2)_{\rm aff}\bigr) \subseteq U_q(\mathfrak g_I)[z_1^{\pm1},z_2^{\pm1}](w_1\otimes w_2). \]
The Laurent polynomials satisfying this inclusion form the ideal $(\psi(z_1/z_2))$.
\end{corollary}
\begin{proof}
Use the twists and coproduct of~\cite[(4.16) and (7.1)]{KashiwaraLevelZero}. Section~8 there gives the normalized rational intertwiners. Over the algebraically closed Puiseux field $K_{\rm b}=\bigcup_{n\ge1}\mathbb C((q_s^{1/n}))$, order the parameters at a closed point by nonincreasing valuation. Each parameter divided by the next has nonnegative valuation. Hence the extremal tensor generates in this order by~\cite[Theorem~9.1(i) and the preceding paragraph]{KashiwaraLevelZero}.

The open sets on which $M_\pi/N_\pi$ vanishes thus cover all closed points, hence the torus over $K_{\rm b}$. By faithful flatness they cover the torus over $\mathbb Q(q_s)$ and therefore after any field extension. This gives the cyclicity hypothesis.

For two factors we use $Z=z_2/z_1$, so $d_{12}(Z)$ equals $\psi(Z^{-1})$ up to a Laurent unit. Adjoining the degree operator does not enlarge the cyclic submodule, since $w_1\otimes w_2$ is homogeneous and conjugation preserves both the derived algebra and the Laurent ring. The annihilator formula now gives the inclusion and the ideal.

For a twist at another node $j$, write the null root as $\sum_i a_i\alpha_i$, with $a_o=1$. The assignment $\ell(\bar\alpha_i)=\delta_{ij}-a_j\delta_{io}$ defines a functional on the root lattice modulo the null root. On a module of dominant extremal weight $\lambda$, multiply the space of weight $\mu$ by $z^{\ell(\mu-\lambda)}$. This change of basis fixes the extremal vector. It takes the twist with parameter $z^{a_j}$ at $o$ to the twist with parameter $z$ at $j$, since the exponent of $E_i$ becomes $a_j\delta_{io}+\ell(\bar\alpha_i)=\delta_{ij}$. The powered parameters have the same valuation order. Conservation of total weight makes the two exponents contributed by conjugation opposite, so the intertwiners remain rational in the ratio.
\end{proof}

The inclusion is Kashiwara's Conjecture~10.5~\cite[p.~39]{KashiwaraLevelZero}. Corollary~10.4 there concerns crystal lattices in the completed tensor products.

The annihilator gives the familiar criterion for cyclicity of the original order. At a point of the torus the extremal tensor generates precisely when $M/N$ vanishes locally, or equivalently when every pairwise denominator in that order is nonzero. For the implication from regularity to generation, see also~\cite[Theorem~2.2.1(ii)(a)]{KKK}. For a related use of the composition of opposite intertwiners at a simple pole on completed modules, see~\cite[proof of Proposition~5.4.1 following Lemma~5.4.3]{Naoi}.

\paragraph{Shuffle exponents without a full gluing.}
The second difference formula~\eqref{quantum:shuffle-defect} also follows from generic cyclicity. Take $K=\mathbb Q(v)$ and assume the hypotheses of Theorem~\ref{quantum:interaction}, with vectors $w_i$ such that every crossing reverses $w_i\otimes w_j$. Suppose $w_e$ generates the tensor product over $L$, as it does in Theorem~\ref{quantum:laurent-intersection}. Alternatively, suppose that the full tensor crystal in order $e$ is connected and that each $w_i$ belongs to the crystal lattice of $V_i$ and reduces to a crystal element. Then $w_e$ is cyclic. Indeed, with independent twists the path argument of Theorem~\ref{quantum:spectral-specialization} gives vectors reducing to the crystal basis times Laurent monomials in the $z_i$. These vectors belong to the cyclic submodule by rank-one decomposition and form a basis over $L$.

All reduced words from $e$ to $\pi$ give the same intertwiner, since they agree on $w_e$. Extend the lattices of Section~\ref{quantum:spectral} to $\mathbb Q(z_1,\ldots,z_m)[u]_{(u)}$. By Theorem~\ref{quantum:spectral-specialization} or Theorem~\ref{quantum:full-comparison}, the image of $x$ under the reduced map is a crystal element times a Laurent monomial in the $z_i$. At a crossing of $i<j$ with adjacent pair $b$, the monomial acquires the factor $(z_j/z_i)^{H_{ij}(b)}$. For a subset $T\subseteq\{1,\ldots,m\}$, if the first $|T|$ positions of $\pi$ contain $T$, the sum of the exponents of $z_k$ for $k\in T$ is $D_T(x)$. To see this, first shuffle $T$ to the front and then reorder within the two parts. This word is reduced, and the later crossings preserve the sum.

Now place $T$ first, followed by $i<j$ outside $T$, as in the proof of Corollary~\ref{quantum:shuffle-gain}. The exponent of $z_j$ is $D_{Tij}(x)-D_{Ti}(x)$ before their crossing and $D_{Tj}(x)-D_T(x)$ afterwards. Its increase is $H_{ij}(b)$ for the pair $b$ just before the crossing, proving~\eqref{quantum:shuffle-defect}. Thus the submodularity criteria following~\eqref{quantum:shuffle-defect} apply here as well.
\subsection{Denominators of minors}

Let $p$ be a prime element of $S$. In suitable bases over the discrete valuation ring $S_{(p)}$, an invertible matrix over $L$ is diagonal with entries $p^{a_1},\ldots,p^{a_n}$, where $a_1\le\cdots\le a_n$. To obtain this \emph{local Smith--McMillan form}, clear denominators by a power of $p$, take the Smith normal form and divide by the same power of $p$. Thus the exponents can be negative. The matrix has a pole at $p$ if $a_1<0$, and its inverse has a pole if $a_n>0$.

\begin{corollary}\label{quantum:reversal-minors}
At a prime divisor $p$ of $D$ in Theorem~\ref{quantum:laurent-intersection}, the exponents in the local Smith--McMillan form of $R$ are those of the unique pairwise $R$-matrix $\check R_{ij}$ with a pole along $p$, each repeated $\prod_{k\ne i,j}\dim V_k$ times. For the resulting ordered list $a_1,\ldots,a_n$, the exponent of $p$ in the least denominator of all minors of size $r$ is
$\max(0,-\sum_{\ell=1}^r a_\ell)$.
\end{corollary}
\begin{proof}
By the proof of Theorem~\ref{quantum:laurent-intersection}, all other intertwiners are isomorphisms over $S_{(p)}$. The map $\check R_{ij}$ acts on factors $i,j$ and is tensored with the identity on the remaining factors. In diagonal form the least valuation of a minor of size $r$ is the sum of the first $r$ exponents.
\end{proof}

This argument uses the independence of the spectral parameters. Along a curve meeting several pole divisors of the pairwise $R$-matrices in either order, the leading terms of successive intertwiners can have zero composite. We study this phenomenon in Section~\ref{specialization:section}.

\subsection{Two factors without cyclicity at special parameters}

For the two modules of Theorem~\ref{quantum:spectral-specialization},
the intersection formula can fail only where the chosen tensor
fails to generate in both orders.
Let $P=\mathbb Q(v)[Z^{\pm1}]$. Denote the ordinary tensor products
over $P$ in the two orders by $M_{12},M_{21}$, with twists
$1,Z$ following the factors. Let $N_{12},N_{21}$ be the cyclic
submodules generated by $v_*\otimes w_*,w_*\otimes v_*$, respectively.

\begin{proposition}\label{quantum:cyclic-denominator}
Under the hypotheses of Theorem~\ref{quantum:spectral-specialization},
$\check R(Z)$ identifies $N_{12}$ with $N_{21}$ over $P$.
Both have full rank. Let $a_{ij}$ generate the annihilator of
$M_{ij}/N_{ij}$ in $P$, and let $d$ be the least denominator
of $\check R(Z)$ over $P$. Then
\[ d\mid a_{12}\mid d\,a_{21}. \]
If $a_{12}$ and $a_{21}$ are relatively prime, then $d$
and $a_{12}$ agree up to a unit, and
$N_{12}=M_{12}\cap\check R(Z)^{-1}M_{21}$.
\end{proposition}
\begin{proof}
Write $R=\check R(Z)$. Equivariance and normalization give
$RN_{12}=N_{21}$. Over $\mathbb Q(v,Z)$ the inclusion of the
cyclic submodule generated by $v_*\otimes w_*$ intertwines the
upper Kashiwara operators on each simple-root string
\cite[Section~2.1]{QuantumTensor}. This submodule therefore contains
the basis constructed in the proof of
Theorem~\ref{quantum:spectral-specialization}, so both cyclic modules
have full rank.

The inclusions
$a_{12}RM_{12}\subseteq N_{21}\subseteq M_{21}$ and
$a_{21}dRM_{12}\subseteq a_{21}M_{21}\subseteq N_{21}$
give the divisibilities. The quotient
$(M_{12}\cap R^{-1}M_{21})/N_{12}$ embeds in both $M_{ij}/N_{ij}$,
so it vanishes when their annihilators are coprime.
\end{proof}

\subsection{A bar involution over the rational function field}\label{quantum:affine-bar}

The tensor product bar for the finite colors can fail to commute with the omitted generators~\cite[Proposition~10.3]{QuantumTensor}. We construct an affine bar over $K(Z)$ and compare its value at $Z=1$ with the bar on a full gluing.

Assume the hypotheses of Theorem~\ref{quantum:spectral-specialization}. Suppose $V,W$ have \emph{module bars} $\psi_V,\psi_W$ fixing the weight vectors $v_*,w_*$. These are semilinear involutions for $v\mapsto v^{-1}$, compatible with the algebra bar fixing $E_i,F_i$ and inverting $K_i$. Extend them with $Z$ fixed. Let $\psi_\otimes=\psi_V\otimes\psi_W$ and recall the weighted flip $\mathcal D$ in the proof of Theorem~\ref{quantum:spectral-specialization}.

\begin{proposition}\label{quantum:rational-bar}
The unique affine module bar fixing $v_*\otimes w_*$ over the rational function field is
$\Psi_Z=\psi_\otimes\mathcal D^{-1}\check R(Z)$. It preserves $N_{12}$.
For an irreducible Laurent polynomial $p$ in $Z$, let $\bar p$ be obtained by inverting $v$ in its coefficients. If the exponents in the local Smith--McMillan form of $\check R$ at $p$ are $a_1\le\cdots\le a_n$, then those at $\bar p$ are $-a_n,\ldots,-a_1$.
\end{proposition}
\begin{proof}
Write $\Delta'$ for the action on the reversed tensor product. Comparing the exponents of $v$ in $\mathcal D$ before and after applying each generator gives
\[ \begin{aligned}
 \mathcal D^{-1}\Delta'(E_i)\mathcal D&=E_i\otimes K_i+1\otimes E_i,\\
 \mathcal D^{-1}\Delta'(F_i)\mathcal D&=F_i\otimes1+K_i^{-1}\otimes F_i .
\end{aligned} \]
The operators on $W$ include its spectral twist. Applying $\psi_\otimes$ intertwines the right sides with the algebra bar, including in color zero. Each map in the composite preserves the chosen tensor in the corresponding order. Since this tensor generates over the rational function field by Proposition~\ref{quantum:cyclic-denominator}, it determines $\Psi_Z$ uniquely and forces $\Psi_Z^2=1$. The algebra bar preserves the Laurent form of the acting algebra, so $\Psi_Z N_{12}=N_{12}$.

Set $\mathcal C=\psi_\otimes\mathcal D^{-1}$. The identity $\Psi_Z^2=1$ gives $\check R^{-1}=\mathcal C\check R\mathcal C$. In weight bases $\mathcal C$ is coefficient conjugation followed by an invertible matrix independent of $Z$. The exponents on the right at $p$ are therefore those of $\check R$ at $\bar p$. Inversion negates the exponents and reverses their order.
\end{proof}

Since $\mathcal C$ carries $M_{21}$ onto $M_{12}$ and $\Psi_Z$ is an involution, $\Psi_Z(M_{12})=\check R^{-1}M_{21}$. Hence $M_{12}\cap\check R^{-1}M_{21}$ is the largest $\Psi_Z$-stable submodule of $M_{12}$. It equals $N_{12}$ when $a_{12}$ and $a_{21}$ are coprime, by Proposition~\ref{quantum:cyclic-denominator}. The whole lattice is stable precisely when $\check R$ maps $M_{12}$ onto $M_{21}$. If $\check R$ is regular at zero and infinity and $H$ is nonconstant, Proposition~\ref{quantum:energy-poles} rules this out.

By Theorem~\ref{quantum:spectral-specialization} we can specialize $\Psi_Z$ at $Z=1$. Extend $\Psi_1$ to $K(Z)$ by fixing $Z$. Since $\mathcal C$ is independent of $Z$, we have
\[ \Psi_Z=\Psi_1 A(Z),\qquad A(Z)=\check R(1)^{-1}\check R(Z). \]

\paragraph{The bar for a full gluing.}
For the canonical intertwiner of Theorem~\ref{quantum:full-comparison} we can drop the connectedness hypothesis. In the notation of~\eqref{quantum:marked-product} set $F(Z)=A_{12}(t)(G_Z\otimes1)$, where $t=Z^{-1}$. The bar of the full gluing descends to the quotient with parameter $t$, since normalized translations commute with the bar and $\bar t=t$. Write $\psi^{\rm full}_{12,t}$ for this bar. Then
\[ \Psi_Z=F(Z)^{-1}\psi^{\rm full}_{12,t}F(Z),\qquad \Psi_1=m_{12}^{-1}\psi^{\rm full}_{12,1}m_{12}. \]
Indeed, the common twist by $Z$ commutes with the bar. For each dominant extremal pair $(x,y)$, the image of $L_x\otimes L_y$ under $F(Z)$ is a lift times a power of $Z$. Hence $\Psi_Z$ fixes these tensors, and the path bases give uniqueness over $K(Z)$ and at $Z=1$.

The formula $\Psi_Z=\Psi_1 A(Z)$ and the reflection of the local exponents still hold. To see this, let $\kappa$ denote coefficient conjugation in the bases of lifts and let $D$ be the constant weighted flip in the column identity of Theorem~\ref{quantum:full-comparison}. With $A_{21}=A_{21}(Z)$ that identity reads
\[ \widehat{\mathscr U}_t F(Z)=\overline{A_{21}}D,\qquad \check R(Z)=A_{21}^{-1}\overline{A_{21}}D. \]
Since $\widehat{\mathscr U}_t$ commutes with $\kappa$, we get $\Psi_Z=D^{-1}\kappa\check R(Z)$. The two assertions follow as in Proposition~\ref{quantum:rational-bar}.

\begin{corollary}\label{quantum:bar-ratios}
For either bar above, if $\max H-\min H=h_J-1$, each successive ratio in Theorem~\ref{quantum:coenergy-path} has the form
\[ \frac{\rho_{j+1}(Z)}{\rho_j(Z)} =\frac{1-\bar c_j}{1-c_j}\,\frac{Z-c_j}{Z-\bar c_j}, \]
where $c_j\in\mathbb Q(v)^\times$ has positive $u$-valuation and $\bar c_j=c_j(v^{-1})$ has negative $u$-valuation.
\end{corollary}
\begin{proof}
By Corollary~\ref{quantum:sharpness}, the finite-type decomposition is multiplicity-free. The bar $\Psi_1$ preserves the highest space of each given weight and hence each simple summand. On a summand where $A(Z)$ acts by $\rho$, the identity $\Psi_Z^2=1$ gives $\bar\rho\,\rho=1$, with conjugation fixing $Z$.

The successive ratio satisfies the same identity and is nonconstant since it reduces to $Z$. Its numerator and denominator have degree at most one. Regularity of $\check R$ and its inverse at zero and infinity follows from Theorem~\ref{quantum:spectral-specialization} or Theorem~\ref{quantum:full-comparison}. Thus the ratio has a single zero $c_j$ and a single pole $\bar c_j$, both finite and nonzero. Their valuations follow from the reductions of $a_j,b_j$ in Theorem~\ref{quantum:coenergy-path}. The value at $Z=1$ fixes the scalar.
\end{proof}
\section{Reversal under specialization}\label{specialization:section}

We keep $v$ fixed and vary the spectral parameters along a formal curve. The $R$-matrix reversing the factors may have a pole, or it may be regular and lose rank at the special point. The leading terms of its minors determine a filtration of the special fiber. We use this filtration to decide when the intersection formula of Theorem~\ref{quantum:laurent-intersection} holds on the curve.

\subsection{The specialized \texorpdfstring{$R$}{R}-matrix and the Jantzen filtration}

Let $k$ be an algebraically closed extension of $\mathbb Q(v)$, let $A=k[[s]]$ and let $K=k((s))$. Write $\nu$ for the $s$-adic valuation, with $\nu(0)=+\infty$. For finite-dimensional quantum affine modules $V_i$ over $k$, choose $z_i(s)\in A^\times$ and form the two free $A$-modules
\[ M=V_1(z_1(s))\otimes\cdots\otimes V_m(z_m(s)),\qquad M'=V_m(z_m(s))\otimes\cdots\otimes V_1(z_1(s)). \]
The twists include extension of scalars to $A$. Write $M_K=M\otimes_A K$ and similarly for $M'$. Choose nonzero vectors $w_i\in V_i$ and denote their tensors in the two orders by $w,w'$. Fix a reduced word for reversal. Assume that each adjacent intertwiner is defined and invertible over $K$, and normalized to send $w_i\otimes w_j$ to $w_j\otimes w_i$ for the adjacent factors $i,j$. Their composite
$R(s):M_K\to M'_K$ sends $w$ to $w'$. If $w$ generates $M_K$, the composite is independent of the word since all such maps agree on $w$.

Let $h$ be the least integer for which $F=s^hR(s)$ maps $M$ into $M'$. Since $w'\notin sM'$, we have $h\ge0$. Thus $h$ is the pole order of $R(s)$, with $h=0$ when $R(s)$ is regular. By minimality, $F$ is \emph{primitive}, meaning that its reduction modulo $s$ is nonzero.

Write $\overline{M}=M/sM$ and $\overline{M'}=M'/sM'$ for the special fibers. We call the reduction $\bar F:\overline{M}\to\overline{M'}$ of $F$ modulo $s$ the \emph{specialized $R$-matrix}, following~\cite[Section~2.5]{FH}. Changing the uniformizer multiplies $\bar F$ by a nonzero scalar. Define the \emph{Jantzen filtration associated with $F$} by
\[ J_F^j\overline{M}=(M_j+sM)/sM,\qquad M_j=\{x\in M:F(x)\in s^jM'\}\quad(j\in\mathbb Z). \]
In particular $J_F^1\overline{M}=\ker\bar F$. We write $\operatorname{gr}_F^j \overline{M}=J_F^j\overline{M}/J_F^{j+1}\overline{M}$. This construction uses the given order and its reverse. The monoidal Jantzen filtration of Fujita and Hernandez~\cite[Definition~2.14]{FH} also involves a standard and a costandard order. We do not assume that the two filtrations agree.

Let $s^{e_1},\ldots,s^{e_N}$ be the invariant factors of $F$, with $0=e_1\le\cdots\le e_N=d$ and $N=\dim_k \overline{M}$. In bases giving the Smith normal form of $F$, the $j$th filtration step is spanned by the classes of the basis vectors of $M$ with $e_i\ge j$. In particular, $\dim_k\operatorname{gr}_F^j \overline{M}$ counts the occurrences of $j$.

\begin{proposition}\label{specialization:reflection}
The primitive normalization of $R(s)^{-1}$ is $F'=s^{d-h}R(s)^{-1}$. For each $j$, the map $s^{-j}F$ on $M_j$ induces an isomorphism of quantum affine modules
\[ \operatorname{gr}_F^j \overline{M}\xrightarrow{\sim}\operatorname{gr}_{F'}^{d-j}\overline{M'}. \]
If $w,w'$ span their respective weight spaces for the finite colors, their residue classes have filtration degrees $h,d-h$, respectively. If the residue of $w$ generates $\overline{M}$ as an affine module, then $h=0$.
\end{proposition}
\begin{proof}
Since $F=s^hR(s)$, we have $F'=s^d F^{-1}$. Its exponents are $d-e_i$, with minimum zero, so it is primitive. Since $M_j\cap sM=sM_{j-1}$, we have $\operatorname{gr}_F^j\overline M\simeq M_j/(M_{j+1}+sM_{j-1})$. Define $M'_l$ using $F'$. The identities $F'F=FF'=s^d$ on the respective lattices show that $s^{-j}F$ maps $M_j$ isomorphically onto $M'_{d-j}$, with inverse $s^{j-d}F'$. It takes $M_{j+1}$ onto $sM'_{d-j-1}$ and $sM_{j-1}$ onto $M'_{d-j+1}$. This proves the asserted isomorphism. On the one-dimensional weight spaces the restrictions are multiplication by $s^h$ and $s^{d-h}$ in the chosen bases. Finally, a nonzero reduction of $F$ cannot kill a generator.
\end{proof}

The filtration has the same description in the coordinates of a partial amalgamation. Suppose the $V_i$ are summands as in Corollary~\ref{quantum:cluster-residue}. The iterated factorizations $T,T'$ for the finite colors are independent of $s$ and of parenthesization~\cite[Theorem~8.5]{QuantumTensor}. On the inverse images of $M,M'$, the primitive map is $(T')^{-1}FT$. Its filtration is $T^{-1}J_F^\bullet$ on reduction.

To find the multiplicity of the finite-type simple module of highest weight $\lambda$ in the $j$th layer, restrict $F$ to the highest vectors of weight $\lambda$ and count the invariant factors of valuation $j$. Indeed, the finite-color actions are constant along the deformation. Decomposing the two modules over $k$ into finite-type isotypic summands and extending scalars to $A$ expresses $F$ on each summand as the identity on the simple module tensored with its map on the highest vectors.

We now specialize to the setting of Theorem~\ref{quantum:coenergy-path}. A common twist of both factors leaves the filtration unchanged, so we may fix the first spectral parameter at $1$ and vary $Z=Z(s)$.

\begin{corollary}\label{specialization:tails}
Under the hypotheses of Theorem~\ref{quantum:coenergy-path}, write $t_j=\nu(\rho_j(Z(s)))$. Then
\[ J_F^p \overline{M}=\bigoplus_{t_j-\min_i t_i\ge p} U_j \qquad (p\ge0), \]
where we extend the summands to $k$. Each nonzero step consists of all summands above or all summands below a coenergy threshold. More precisely, the successive differences $t_{j+1}-t_j$ are the orders of contact with the zeros of $a_j$ or the negatives of the orders of contact with the zeros of $b_j$. All nonzero differences have the same sign.
\end{corollary}
\begin{proof}
The decomposition and $\check R(1)$ are independent of the parameter.
On $U_j$ the scalar has valuation $t_j$, so making the map primitive
subtracts $\min_i t_i$. The ratio formula in
Theorem~\ref{quantum:coenergy-path} gives the successive differences.
Their signs agree whenever they are nonzero, by the monotonicity
proved in Corollary~\ref{quantum:extreme-minors}.
\end{proof}

\subsection{Leading terms of minors}

For $1\le r\le N$, let $b_r$ be the minimum valuation of the $r\times r$ minors of $R(s)$ in bases of the two lattices, and set $b_0=0$. Define the \emph{leading map} on the $r$th exterior power by
\[ L_r=\left.s^{-b_r}\bigwedge\nolimits^r R(s)\right|_{s=0}:\bigwedge\nolimits^r \overline{M}\longrightarrow\bigwedge\nolimits^r \overline{M'}. \]
These are ordinary exterior powers of linear maps. The operator $L_r$ need not be an affine intertwiner.

\begin{theorem}\label{specialization:flags}
The pole order $h$ of $R(s)$ and the exponents $e_r$ of $F$ are given by
\[ h=-b_1,\qquad e_r=h+b_r-b_{r-1}. \]
Whenever $e_r<e_{r+1}$, the map $L_r$ has rank one, and
\begin{equation}\label{specialization:radical}
 J_F^{e_{r+1}}\overline{M}
 =\{x\in \overline{M}:L_r(x\wedge y)=0\text{ for every }y\in\textstyle\bigwedge^{r-1}\overline{M}\}.
\end{equation}
The image of $L_r$ is the top exterior power of $J_{F'}^{d-e_r}\overline{M'}$.

Fix the special parameters $a_i=z_i(0)$ and suppose that the $R$-matrix for the reverse order is defined and invertible over the field of rational functions in the independent spectral parameters. There is a nonempty Zariski open set of directions $c\in k^m$ such that, for
$z_i(s)=a_i+c_i s+O(s^2)$, the following assertions hold.
\begin{enumerate}
\item Both filtrations as subspaces of the two fixed special fibers depend only on $c$. They vary algebraically with $c$ on this open set.
\item The pole orders of $R(s)$ and $R(s)^{-1}$ and the multiplicity of every simple affine module in each layer are constant on the open set.
\end{enumerate}
\end{theorem}
\begin{proof}
Choose bases $(u_i)$ of $M$ and $(u'_i)$ of $M'$ with $F(u_i)=s^{e_i}u'_i$. Then $b_r=\sum_{i=1}^r(e_i-h)$, which gives the first formulas. If $e_r<e_{r+1}$, only the index set $\{1,\ldots,r\}$ attains this minimum. Thus $L_r$ sends $\bar u_1\wedge\cdots\wedge\bar u_r$ to $\bar u'_1\wedge\cdots\wedge\bar u'_r$ and kills every other basis wedge. The radical in~\eqref{specialization:radical} is spanned by $\bar u_i$ with $i>r$. Since $d-e_i\ge d-e_r$ exactly for $i\le r$, the first $r$ vectors $\bar u'_i$ form a basis of $J_{F'}^{d-e_r}\overline{M'}$. Varying $r$ recovers every proper nonzero step in both filtrations.

For the assertion on directions, use local coordinates $t_i=z_i-a_i$. Choose a common denominator $p(\mathbf t)$ giving a polynomial matrix $C=pR$. For each $r$, let $\delta_r$ be the least total degree of a nonzero term among the entries of $\bigwedge^r C$. Denote the homogeneous part of this degree by $C_r^\circ$, and write $p^\circ$ for the lowest nonzero homogeneous part of $p$, of degree $\delta_p$. Exclude the zero set of $p^\circ$ and, for each $r$, the common zero set of the entries of $C_r^\circ$. The remaining open set is nonempty. On it we have
\[ b_r=\delta_r-r\delta_p,\qquad L_r=C_r^\circ(c)/p^\circ(c)^r. \]
Thus no higher coefficient of the curve enters either expression. The image line of $L_r$ also determines the reverse step, as the subspace of vectors whose wedge with this line vanishes. The kernels in~\eqref{specialization:radical} have constant dimension, so they form vector subbundles of the constant special fibers.

To see that the multiplicities are constant, let $B\subseteq\End_k(\overline{M})$ be the image of the quantum affine algebra. The action on $\overline{M}$ depends only on the $a_i$. For a simple $B$-module $S$, choose an element of $B$ mapping to a rank-one matrix idempotent in the simple summand of $B/\operatorname{rad}B$ corresponding to $S$ and to zero in the others. Its trace on a layer equals the composition multiplicity of $S$ by additivity of trace. This trace is regular on the open set, which is irreducible, and has only finitely many possible values. Hence it is constant. Proposition~\ref{specialization:reflection} gives the corresponding multiplicities in the reverse order.
\end{proof}

\subsection{Contributions of the pairwise \texorpdfstring{$R$}{R}-matrices}

For $i<j$, write $R_{ij}$ for the map in the chosen reduced word that interchanges $V_i(z_i)$ and $V_j(z_j)$. It is the normalized $R$-matrix $\check R_{ij}$ tensored with the identity on the remaining factors. Write $b_{ij,r}$ and $L_{ij,r}$ for the minimum valuation of its minors of size $r$ and the corresponding leading map. The number $b_{ij,r}$ is independent of the positions of the other factors.

\begin{proposition}\label{specialization:cancellation}
For each $r$ we have $b_r\ge\sum_{i<j}b_{ij,r}$, with equality precisely when the composite of the $L_{ij,r}$ in the chosen word is nonzero. In particular $h$ is at most the sum of the pole orders of the pairwise $R$-matrices, and
\[ \sum_{j=0}^d(j-h)\dim_k\operatorname{gr}_F^j\overline{M} =\sum_{i<j}\frac{N}{\dim V_i\dim V_j}\,\nu(\det \check R_{ij}), \]
where $\check R_{ij}$ acts on the two factors alone.
\end{proposition}
\begin{proof}
Exterior powers preserve composition. Remove the minimum valuation from each exterior power separately and reduce the product. Its reduction is the stated composite, giving the inequality and equality criterion. At $r=N$ all the leading maps are nonzero maps between lines. Each pairwise determinant is repeated once for each basis vector of the other factors. The first formula of Theorem~\ref{specialization:flags} gives the left side.
\end{proof}

The filtration is particularly simple when every pairwise $R$-matrix between distinct groups of factors is invertible over $A$.

\begin{proposition}\label{specialization:separate}
Suppose that the normalized $R$-matrices satisfy the braid and inverse relations over $K$. Partition the factors into groups so that the $R$-matrix for any two factors in distinct groups is an isomorphism over $A$. In each group $b$ keep the original order of the factors. Let $h_b$ be the pole order of the $R$-matrix reversing this order, $\overline{M}_b$ the special fiber and $J_b^\bullet$ its filtration. Then $h=\sum_b h_b$. After bringing the members of each group together by isomorphisms over $A$, we have
\[ J_F^j \overline{M}=\sum_{\sum_b j_b=j}\bigotimes_b J_b^{j_b}\overline{M}_b\qquad(j,j_b\ge0). \]
As a quantum affine module, the $j$th graded layer is the direct sum of the tensor products of the group layers over the same tuples $(j_b)_b$.
\end{proposition}
\begin{proof}
Bring each group together without changing its internal order. Reverse each group, then interleave them to obtain the full reversal. Only the middle step interchanges factors within a group, so the other two are isomorphisms over $A$. By the braid and inverse relations the composite is the prescribed reversal map. The tensor product of the primitive maps is primitive since its reduction is nonzero. Thus $h=\sum_b h_b$. Choose bases giving the Smith normal form in each group. In the tensor product bases the exponents add, proving the filtration formula. In these bases the canonical map from the direct sum of tensor products of layers to the corresponding layer of the tensor product is an isomorphism. It intertwines the coproduct action.
\end{proof}

\subsection{The cyclic module after specialization}\label{specialization:cyclic}

Assume the hypotheses of Theorem~\ref{quantum:laurent-intersection} over $k$. We call a curve \emph{admissible} if its generic point avoids all pairwise poles in both orders. On such a curve compare the submodules
\[ N_A=A U'_v w,\qquad M_h=\{x\in M:R(s)x\in M'\}. \]
For independent parameters the corresponding modules coincide by
Theorem~\ref{quantum:laurent-intersection}. Along a curve the inclusion
$N_A\subseteq M_h$ can be strict. Theorem~\ref{specialization:triple} gives such a curve for any pair of good modules whose normalized exchange has a pole in the parameter torus.

At $\mathbf a=(z_1(0),\ldots,z_m(0))$, choose a generating order
$\pi$ and write $L=M_{\pi,A}$. The normalized intertwiners
$P_\pi=R_\pi^{-1}$ and $Q_\pi=R R_\pi^{-1}$ to the original and
reversed orders are regular at $\mathbf a$. Indeed, $w_\pi$
generates over the local ring by Nakayama's lemma, and the two maps
send it to $w,w'$. On the curve we thus have $P_\pi L=N_A$ and
\[ C_\pi=\begin{pmatrix}P_\pi\\ Q_\pi\end{pmatrix}
       =\begin{pmatrix}\Id\\ R(s)\end{pmatrix}P_\pi:
       L\longrightarrow M\oplus M'. \]
The image is the graph of $R(s)$ over $N_A$. Its saturation,
the intersection of the graph over $K$ with $M\oplus M'$,
is the graph over $M_h$. Thus $M_h/N_A$ is the torsion submodule
of $\operatorname{coker}C_\pi$. We take minima over $0\le r\le N$,
with $b_{ij,0}=0$ and $L_{ij,0}=\Id_k$.

\begin{proposition}\label{specialization:cyclic-length}
The discrepancy between the two lattices has length
\begin{equation}\label{specialization:length-minors}
\begin{aligned}
 \operatorname{length}_A(M_h/N_A)
 &=\min_r b_r+\sum_{i<j}\max\{0,-\nu(\det R_{ij})\}\\
 &=\min_r b_r-\sum_{i<j}\min_r b_{ij,r}.
\end{aligned}
\end{equation}
Equality $N_A=M_h$ holds whenever the chosen tensor generates the
special fiber in the original or reversed order, in particular for two
factors. Whenever $N_A=M_h$, the residue of $w$ generates
$J_F^h \overline{M}$.
\end{proposition}
\begin{proof}
By the Smith normal form, the length of this torsion submodule is the minimum
valuation of the maximal minors of $C_\pi$. Expanding along the
rows of the identity shows that these minors are, up to sign,
$\det P_\pi$ times all square minors of $R(s)$, including the
empty minor. Thus the length is $\nu(\det P_\pi)+\min_r b_r$.

By Theorem~\ref{quantum:laurent-intersection} applied in the generating
order $\pi$, all pairwise $R$-matrices in that order are regular at
$\mathbf a$. Hence $R_{ij}$ is integral if $\pi$ preserves
the order of $i,j$, and $R_{ij}^{-1}$ is integral otherwise.
A reduced word for $P_\pi$ interchanges exactly the inverted pairs. Thus
\[ \nu(\det P_\pi)=\sum_{i<j}\max\{0,-\nu(\det R_{ij})\} =-\sum_{i<j}\min_r b_{ij,r}, \]
since for each $R_{ij}$ the exponents in its local Smith--McMillan form are all nonnegative
or all nonpositive.

If either the original or the reversed order generates, we may
choose it for $\pi$. One component of $C_\pi$ is then the identity,
so its image is saturated. This covers two factors. The last assertion
follows because the image of $M_h$ in $\overline{M}$ is $J_F^h\overline{M}$.
\end{proof}

\begin{theorem}[Criterion for specialization of the intersection formula]\label{specialization:criterion}
The following conditions are equivalent.
\begin{enumerate}
\item $N_A=M_h$.
\item $\ker P_\pi(\mathbf a)\cap\ker Q_\pi(\mathbf a)=0$ in $L/sL$.
\item There is an $r$ that minimizes $b_{ij,r}$ for every pair
$i<j$ and for which the composite of the leading maps $L_{ij,r}$
along a reduced word for reversal is nonzero.
\end{enumerate}
The equality in (1) depends only on the special point. More generally, for every $n\ge1$ there is an isomorphism
\[ \ker(C_\pi\bmod s^n)\ \xrightarrow{\ \sim\ }\ (M_h/N_A)[s^n],\qquad x\bmod s^nL\longmapsto s^{-n}P_\pi x\bmod N_A, \]
where $[s^n]$ denotes the submodule killed by $s^n$.
\end{theorem}
\begin{proof}
Since $Q_\pi=R(s)P_\pi$, the condition $C_\pi x\in s^n(M\oplus M')$ is equivalent to $P_\pi x\in s^nM_h$. The isomorphism $P_\pi:L\to N_A$ therefore identifies the kernel modulo $s^n$ with
$(N_A\cap s^nM_h)/s^n N_A$. Dividing by $s^n$ gives the asserted isomorphism. Taking $n=1$ proves the equivalence of (1) and (2), since every nonzero module of finite length over $A$ has nonzero $s$-torsion.

For any reduced word, Proposition~\ref{specialization:cancellation} gives
\[ b_r\ \ge\ \sum_{i<j} b_{ij,r}\ \ge\ \sum_{i<j}\min_t b_{ij,t}. \]
By~\eqref{specialization:length-minors}, (1) holds exactly when some
$r$ gives equality in both inequalities. The first equality means that the composite of the leading maps
is nonzero. The second means that $r$ minimizes every summand.
This proves the equivalence with (3) for every reduced word.
Since the maps in (2) are specializations of maps regular at
$\mathbf a$, the criterion is independent of the curve.
\end{proof}

Condition (3) simplifies for the partition into groups considered
above. For a group $b$ as in
Proposition~\ref{specialization:separate}, let $R_b$ reverse the factors of $b$
and let $t_{b,i}$ be the exponents in its local Smith--McMillan form.
Write $N_{b,A}$ and $M_{b,h_b}$ for the cyclic module and
the inverse image of the reversed lattice inside the original lattice
of that group.
After grouping the factors by isomorphisms over $A$, let
$M_{\rm sep}=\bigotimes_b M_{b,h_b}$.

\begin{corollary}\label{specialization:separated-criterion}
Suppose the $R$-matrix for any two factors in distinct groups is
an isomorphism over $A$. Then
\[ N_A=\bigotimes_b N_{b,A}\ \subseteq\ M_{\rm sep}\ \subseteq\ M_h. \]
As $A$-modules we have
\[ M_h/M_{\rm sep}\simeq\bigoplus_{\mathbf i} A/(s^{d_{\mathbf i}}),\qquad d_{\mathbf i}=\min\left\{\sum_b[t_{b,i_b}]_+,\ \sum_b[-t_{b,i_b}]_+\right\}, \]
where $\mathbf i$ selects one exponent, with multiplicity,
from each group and $[x]_+=\max(x,0)$.
Consequently $N_A=M_h$ if and only if $N_{b,A}=M_{b,h_b}$
in every group and there are no two distinct groups with a positive exponent
in one and a negative exponent in the other.
\end{corollary}
\begin{proof}
In both the original and generating orders, bring the groups together
in the same sequence by isomorphisms over $A$. In the generating order
the tensor product of the group cyclic modules contains the full
cyclic module by the coproduct, hence equals the whole lattice.
With the groups in this order, the map back to the original order
within each group is a tensor product of normalized intertwiners.
Each intertwiner sends the generating tensor to its counterpart,
so it maps one cyclic module onto the other.

Thus $N_A=\bigotimes_b N_{b,A}\subseteq M_{\rm sep}$, with equality exactly
when each inclusion $N_{b,A}\subseteq M_{b,h_b}$ is an equality,
by taking determinants. By the grouping argument
of Proposition~\ref{specialization:separate}, the reversal is
$\bigotimes_b R_b$ up to isomorphisms over $A$. In the resulting
tensor product bases, $M_{\rm sep}$ and $M_h$ have exponents
$\sum_b[-t_{b,i_b}]_+$ and $[-\sum_b t_{b,i_b}]_+$, respectively.
Their difference is $d_{\mathbf i}\ge0$. It vanishes for every
choice precisely under the stated sign condition.
\end{proof}

\paragraph{The locus where specialization fails.}
We can recover the quotients for all curves from one module on
the parameter torus. Return to the Laurent ring $S$ of
Theorem~\ref{quantum:laurent-intersection} over $k$, and use
$M_e,M_w,N_e$ for the modules over $S$. Define
\[ \mathcal T=N_e^\vee/(M_e^\vee+R^*M_w^\vee). \]
By that theorem the numerator is the sum over all orders.
The denominator uses only the original and reversed orders.

\begin{proposition}\label{specialization:dual}
The support of $\mathcal T$ has codimension at least two.
For every curve as in this subsection there is a natural isomorphism
\[ \mathcal T\otimes_S A\ \simeq\ \Hom_A(M_h/N_A,K/A). \]
In particular $N_A=M_h$ if and only if $\mathbf a$ lies outside
the support of $\mathcal T$.
\end{proposition}
\begin{proof}
The map $N_e\to M_e\oplus M_w$, $x\mapsto(x,Rx)$, has saturated
image by the intersection formula. At every prime of height one
it therefore splits over the local discrete valuation ring.
The cokernel of the dual map is $\mathcal T$, proving the assertion
on its support.

Near $\mathbf a$ a generating order identifies $N_e$ with $M_\pi$.
Thus after base change the graph map is $C_\pi$ and, by local
freeness, $\mathcal T\otimes_S A=\operatorname{coker} C_\pi^\vee$.
The saturated graph over $M_h$ is a direct summand of $M\oplus M'$,
so this cokernel is $N_A^\vee/M_h^\vee$, now taking duals over $A$.
Extend a functional on $N_A$ to the fraction field and reduce its
values on $M_h$ modulo $A$. The kernel is $M_h^\vee$, and every
functional to $K/A$ on the quotient arises this way by lifting its
values on a basis of $M_h$. The last assertion follows from
Nakayama's lemma at $\mathbf a$.
\end{proof}

\subsection{Failure of specialization on three factors}

For two factors the intersection formula survives every admissible specialization by Proposition~\ref{specialization:cyclic-length}. We show how a single pole forces failure on three factors and compute the quotient even when reversal acts as the identity.

\begin{theorem}\label{specialization:triple}
Let $V,W$ be good modules with a common marked node and normalize the exchanges at their dominant extremal vectors. Suppose $\check R_{VW}(Z)$ has a pole at $\zeta\in k^\times$. Write $-m_1,\ldots,-m_p$ for its negative local Smith--McMillan exponents, counted with multiplicity, and $m_*=\max_\ell m_\ell$. For the list $V,W,V$ set
\[ \mathbf a=(1,\zeta,1),\qquad x=z_2/z_1-\zeta,\qquad y=z_2/z_3-\zeta. \]
In $\operatorname{Spec}S_{\mathbf a}$ the support of $\mathcal T$ is exactly $x=y=0$. For a simple pole,
\[ \mathcal T_{\mathbf a}\simeq\bigl(S_{\mathbf a}/(x,y)\bigr)^{p\dim V}. \]

On an admissible curve through $\mathbf a$ let $r=\min\{\nu(x),\nu(y)\}$. If $\nu(x-y)\ge r m_*$, then
\[ M_h/N_A\simeq\bigoplus_{\ell=1}^p\bigl(A/(s^{r m_\ell})\bigr)^{\dim V}. \]
At a simple pole the condition holds on every such curve, since $m_*=1$. It also holds whenever $z_1=z_3$, in which case $R(s)=\Id$ after identifying the tensor positions.
\end{theorem}
\begin{proof}
By Corollary~\ref{quantum:good-denominator}, one order of $V,W$ generates at the given ratio. The pole excludes $V,W$, so $W,V$ generates. Hence
$U(t)=\check R_{WV}((\zeta+t)^{-1})=\check R_{VW}(\zeta+t)^{-1}$
is regular at $t=0$. Its positive Smith exponents are $m_1,\ldots,m_p$ and all others are zero. At equal parameters the two orders of $V,V$ coincide, so the extremal tensor generates. Normalization then gives $\check R_{VV}(1)=\Id$.

In the order $\pi=(2,1,3)$ the three pairwise exchanges are regular at $\mathbf a$, so this order generates by Theorem~\ref{quantum:laurent-intersection}. Its maps to the original and reversed orders are
\[ P_\pi=U(x)\otimes\Id_V,\qquad Q_\pi=(U(y)\otimes\Id_V)\bigl(\Id_W\otimes\check R_{VV}(z_3/z_1)\bigr). \]
Since $z_3/z_1=(\zeta+x)/(\zeta+y)$, these maps agree modulo $x-y$. If the outer parameters coincide along the curve, $Q_\pi=R(s)P_\pi$ and generic invertibility of $P_\pi$ give $R(s)=\Id$.

By the proof of Proposition~\ref{specialization:dual}, $\mathcal T_{\mathbf a}$ is the cokernel of $(P_\pi^\vee\ Q_\pi^\vee)$. Since $\check R_{VV}$ is invertible near $1$, the matrices $x^{m_*}P_\pi^{-1}$ and $y^{m_*}Q_\pi^{-1}$ are regular. Thus $(x^{m_*},y^{m_*})$ annihilates this cokernel. Modulo $(x,y)$ the two maps agree with the constant map $U(0)\otimes\Id_V$, of corank $p\dim V$. Thus the reduction of the cokernel is free of this rank over $S_{\mathbf a}/(x,y)$. This proves the support assertion and determines the module when $m_*=1$.

On the curve choose the map corresponding to the smaller valuation, say $P_\pi$ if $\nu(x)=r$. Its positive Smith exponents are $r m_\ell$, each repeated $\dim V$ times. Its transpose therefore has image containing $s^{r m_*}L^\vee$. Since $Q_\pi-P_\pi$ is divisible by $x-y$, the inequality implies $\operatorname{im} Q_\pi^\vee\subseteq\operatorname{im} P_\pi^\vee$. If $\nu(y)=r$ we may interchange the roles of the two maps. The formula follows from Proposition~\ref{specialization:dual}, as a finite torsion $A$-module and its $K/A$-dual have the same invariant factors.
\end{proof}

For a collection of good modules with a common marked node the intersection formula survives all admissible curves for all ordered lists with repetitions if and only if every ordered pairwise denominator is a Laurent unit. Indeed, if all are units, the original order generates everywhere. Conversely, for any pole $\zeta\ne0$ the curve $(1,\zeta+s,1)$ in Theorem~\ref{specialization:triple} is admissible. Its only constant pairwise ratio is that of the two copies of $V$. The quotient is nonzero, so testing triples suffices.

\begin{example}\label{specialization:two-letters}
Return to the two-letter crystal of type $A_1^{(1)}$ in Section~\ref{quantum:graded-multiplicities}. Take $V=W$ to be the level-zero fundamental module, which is good by~\cite[Section~8, after (8.4)]{KashiwaraLevelZero}. Choose a basis $v_1,v_2$ with $F_1v_1=E_0v_1=v_2$ before twisting. Write $q_1=v^{d_1}$ and abbreviate $v_i\otimes v_j$ to $ij$. On restriction to color $1$, the tensor square splits into two nonisomorphic simple modules of dimensions three and one. The exchange fixes $11$ by normalization, so it fixes the three-dimensional summand pointwise in positional coordinates.

In the quotient by this summand, $\Delta(F_1)11=21+q_1\,12$ gives $21=-q_1\,12$. For parameters $(1,Z)$ and $(Z,1)$ the actions of $E_0$ on $11$ give $q_1\,21+Z\,12$ and $q_1 Z\,21+12$, respectively. Hence the exchange acts on the quotient by
\[ \rho(Z)=\frac{1-q_1^2 Z}{Z-q_1^2}. \]
The vector $21-q_1^{-1}12$ spans the one-dimensional summand and reduces to $21$ at $u=v^{-1}=0$. There $\rho(Z)$ reduces to $Z$, in agreement with $H(2,1)=1$. Since the other summand is fixed, the simple pole of $\rho$ at $\zeta=q_1^2$ gives a residue of rank one for the exchange. In the variable $t=Z^{-1}$ of Corollary~\ref{quantum:good-denominator} the denominator is $\psi(t)=1-q_1^2t$.

For $V,V,V$ on any admissible curve through $(1,q_1^2,1)$, Theorem~\ref{specialization:triple} gives $M_h/N_A\simeq (A/(s^r))^2$, where $r$ is the smaller order of contact with the two pole divisors. On $(1,q_1^2+s^a,1)$ with $a\ge1$, reversal is the identity and the quotient has length $2a$.
\end{example}
\section*{Declaration of generative AI and AI-assisted technologies}
The authors used ChatGPT to explore proof arguments and revise the exposition. The authors take full
responsibility for the mathematical content.

\bibliographystyle{amsplain}
\renewcommand{\bibliofont}{\fontsize{8.5}{10}\selectfont}
\makeatletter
\renewcommand{\@biblabel}[1]{\textup{[#1]}\hfill}
\makeatother

\end{document}